\documentclass[11pt]{article}
\usepackage[margin=1in]{geometry}
\usepackage[T1]{fontenc}
\usepackage{lmodern}
\usepackage{amsmath,amssymb,amsthm}
\usepackage{graphicx}
\usepackage{float}
\usepackage{booktabs}
\usepackage{longtable}
\usepackage{array}
\usepackage{microtype}
\usepackage{enumitem}
\usepackage[font=small,labelfont=bf]{caption}
\usepackage[hidelinks]{hyperref}
\setlist{itemsep=2pt,topsep=4pt}
\graphicspath{{figures/}}
\makeatletter
\DeclareRobustCommand{\code}[1]{%
  \begingroup\ttfamily
  \def\_{\textunderscore\allowbreak}%
  #1\endgroup}
\makeatother

\newtheorem{theorem}{Theorem}[section]
\newtheorem{lemma}[theorem]{Lemma}
\newtheorem{proposition}[theorem]{Proposition}
\newtheorem{conjecture}[theorem]{Conjecture}
\theoremstyle{definition}
\newtheorem{definition}[theorem]{Definition}
\newtheorem{remark}[theorem]{Remark}
\newtheorem{computationalresult}[theorem]{Computational result}
\theoremstyle{remark}

\newcommand{\dg}{^\circ}
\newcommand{\Area}{\operatorname{Area}}
\newcommand{\RP}{\mathbb{RP}^2}

\title{Maximal Polygonal Packings on the Sphere}
\author{Joel Hass\thanks{ORCID: \href{https://orcid.org/0000-0002-9019-4464}{0000-0002-9019-4464}, Department of Mathematics, UC Davis} \    and
Roger Schlafly\thanks{ORCID: \href{https://orcid.org/0009-0006-9524-245X}{0009-0006-9524-245X}, Real Software}  }
\date{December 30, 2026\\[2pt] {\small Version 2. Version 1: November 30, 2026, arXiv:2612.01131v1}}

\begin{document}
\maketitle

\begin{abstract}
We find the first maximal packings of regular spherical polygons that do not arise from tilings, giving sharp bounds on the largest achievable area. We find all maximal packings on the 2-sphere of three regular $d$-gons, four hexagons, five squares, and eleven pentagons, along with infinite families of additional examples. In contrast, we show that 19 of the 20 icosahedron triangles are not maximal: arbitrarily small coordinated motions enlarge them, and we certify a strict local maximum with larger triangles.
Using verified computations run inside Lean, we find the maximal packings of five and of six triangles and the maximal packing of four squares.
We also find the first examples of local maxima, saddle points, and anti-optimum configurations of triangles. Finally we produce all maximal packings of two and three triangles and the maximal packings of seven regular $12k$-gons on the projective plane. Uniqueness, where it holds, is proved up to congruence. Most of these results are verified in Lean. The Lean sources, the programs, and the companion manuscripts are available on GitHub. 
\end{abstract}

\vspace*{2\baselineskip}



\section{Introduction}\label{sec:intro}

The search for maximal packings in Euclidean space has a long history. It asks how densely can one pack equal sized circles in the plane, or equal sized balls in space? This paper concerns a closely related question: packing congruent regular polygons on the unit sphere. A {\em packing} of $N$ copies of a regular $d$-sided polygon $P$ in the 2-sphere is a collection of congruent copies of $P$ with disjoint interiors. The packing is {\em maximal} if no packing by the same number of regular $d$-sided polygons exists in which the polygons are larger. Thus ``maximal'' always refers to the largest common size. It does not mean merely that no further piece can be inserted. 
The \emph{density} of a packing is the total area of the pieces divided by the area $4\pi$ of the sphere, so a maximal packing maximizes the density. A packing is a \emph{tiling}
if there are no gaps, i.e., if the union of the pieces is the entire sphere, so that the density is one. Two polygons or packings are {\em congruent} if there is an isometry of the 2-sphere that takes the vertices and edges of one to the vertices and edges of the other.  A maximal packing is {\em unique} if any other maximal packing is congruent.

\begin{figure}[htbp]
\centering
\includegraphics[width=0.2\textwidth]{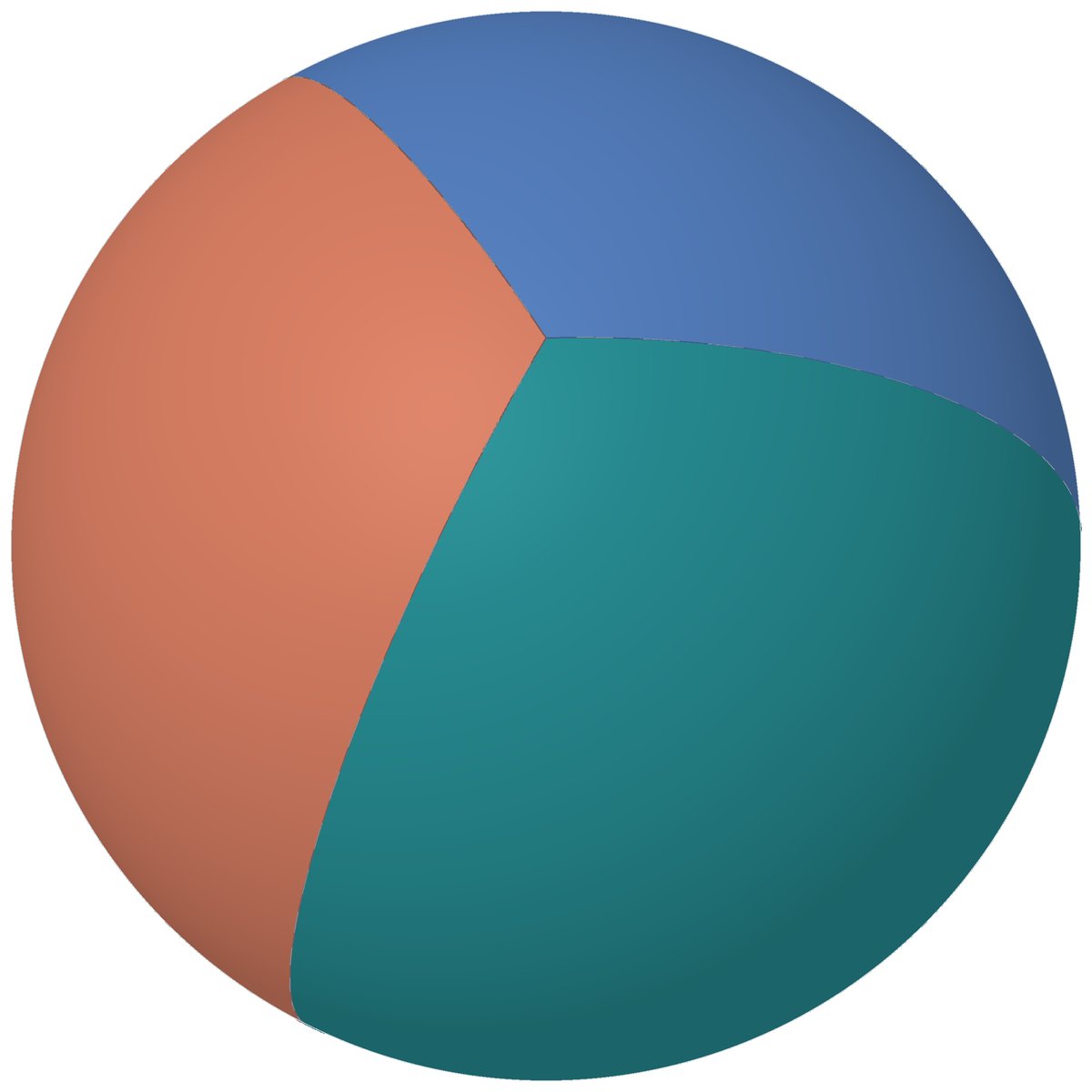} \ \ 
\includegraphics[width=0.2\textwidth]{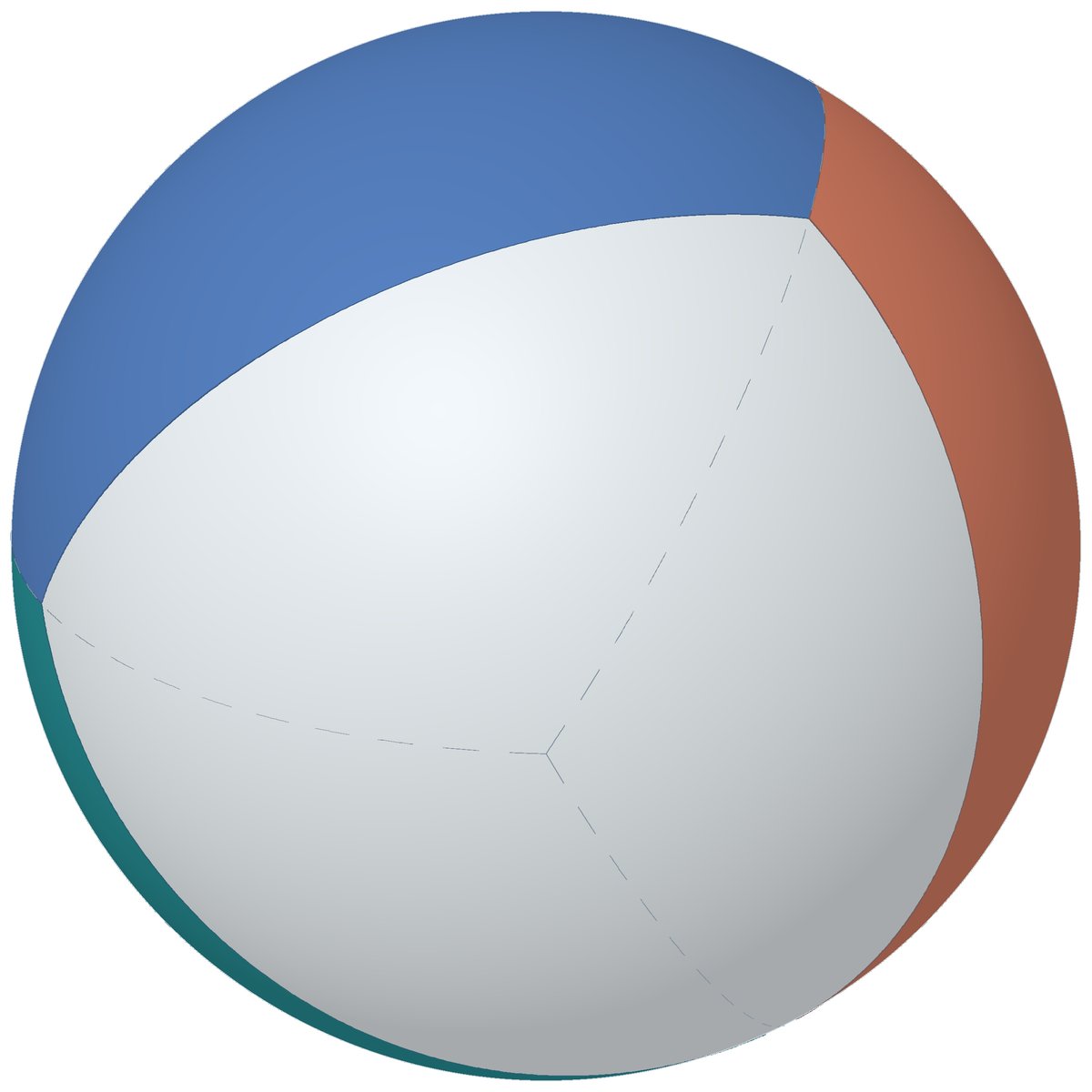} \ \ \ \ \ \ \ \ \ \ \ 
\includegraphics[width=0.2\textwidth]{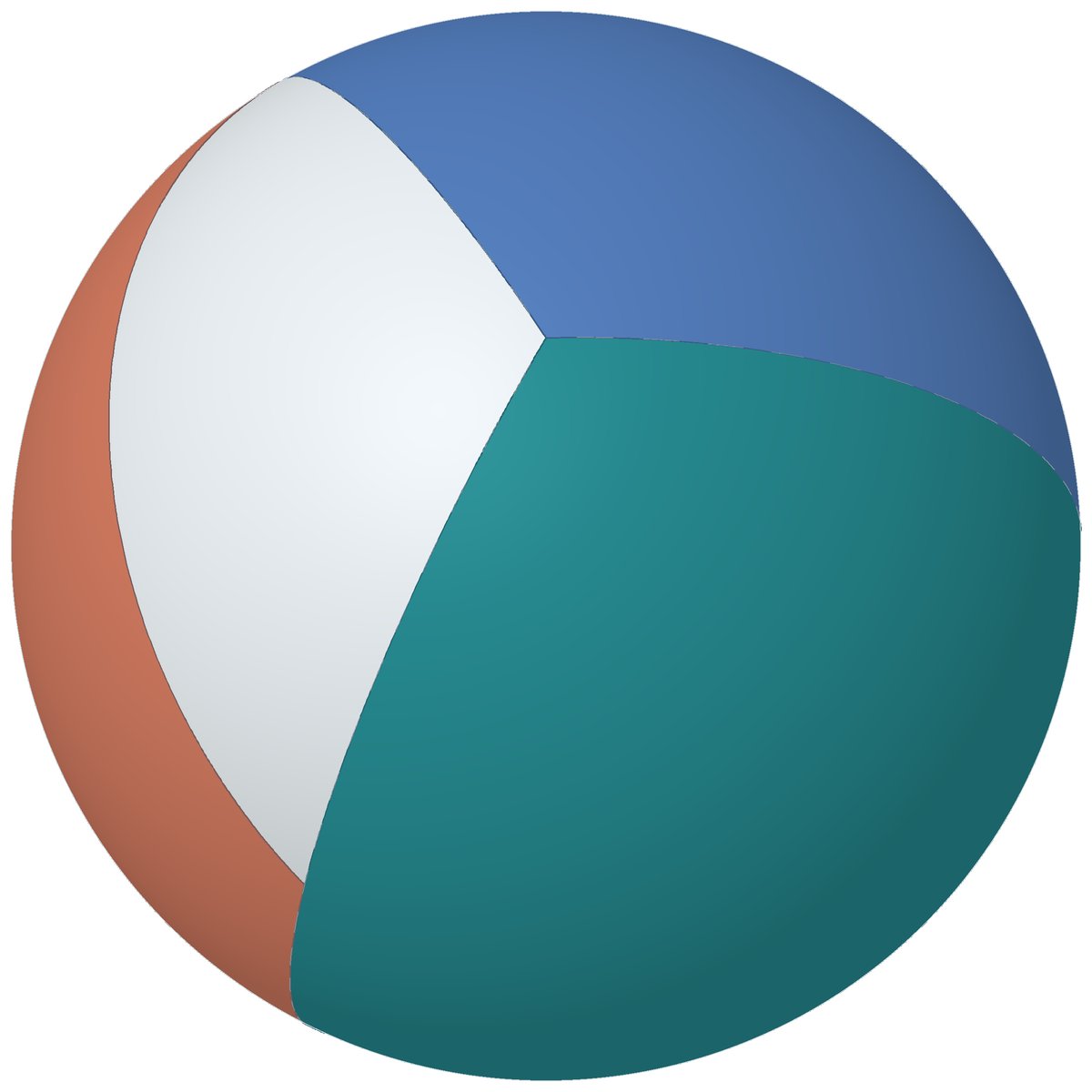} \ \ 
\includegraphics[width=0.2\textwidth]{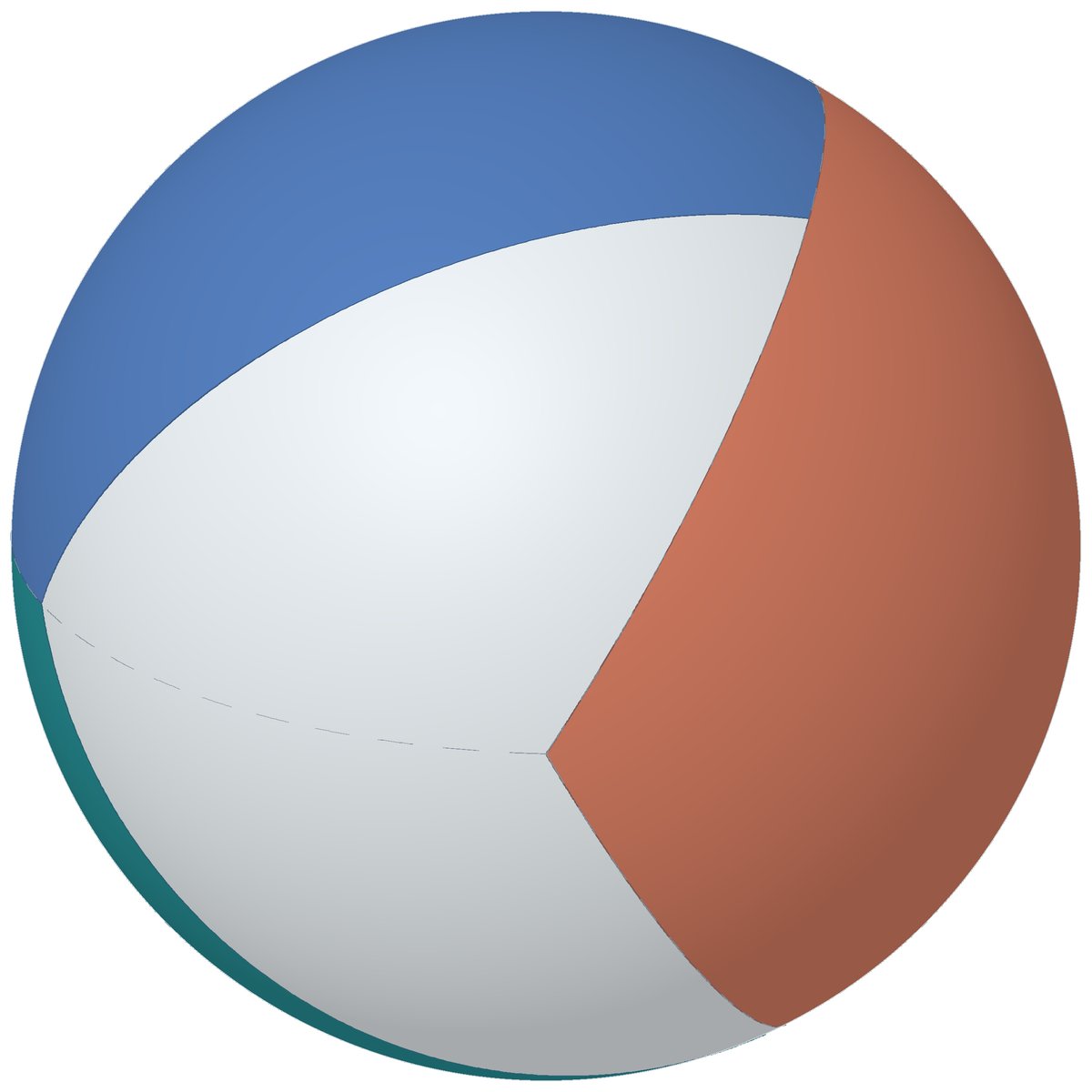}
\caption{Two distinct maximal packings of the 2-sphere by three regular triangles. The white regions are not covered. The first configuration, at left, corresponds to three faces of the regular
tetrahedron. In the second configuration one of the triangles is reflected across the equator.}
\label{example1}
\end{figure}

\begin{figure}[htbp]
\centering
\includegraphics[width=0.2\textwidth]{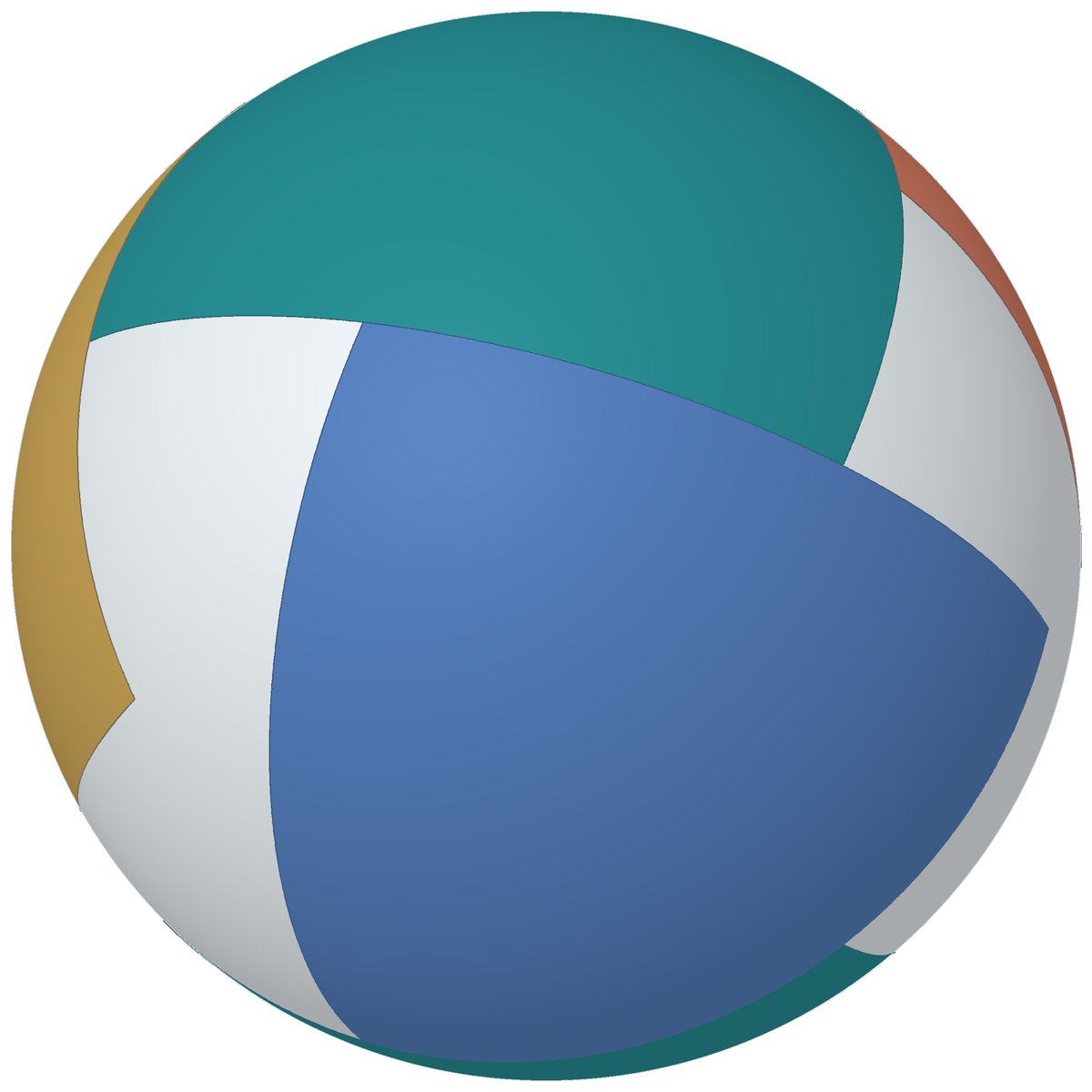} \ \ 
\includegraphics[width=0.2\textwidth]{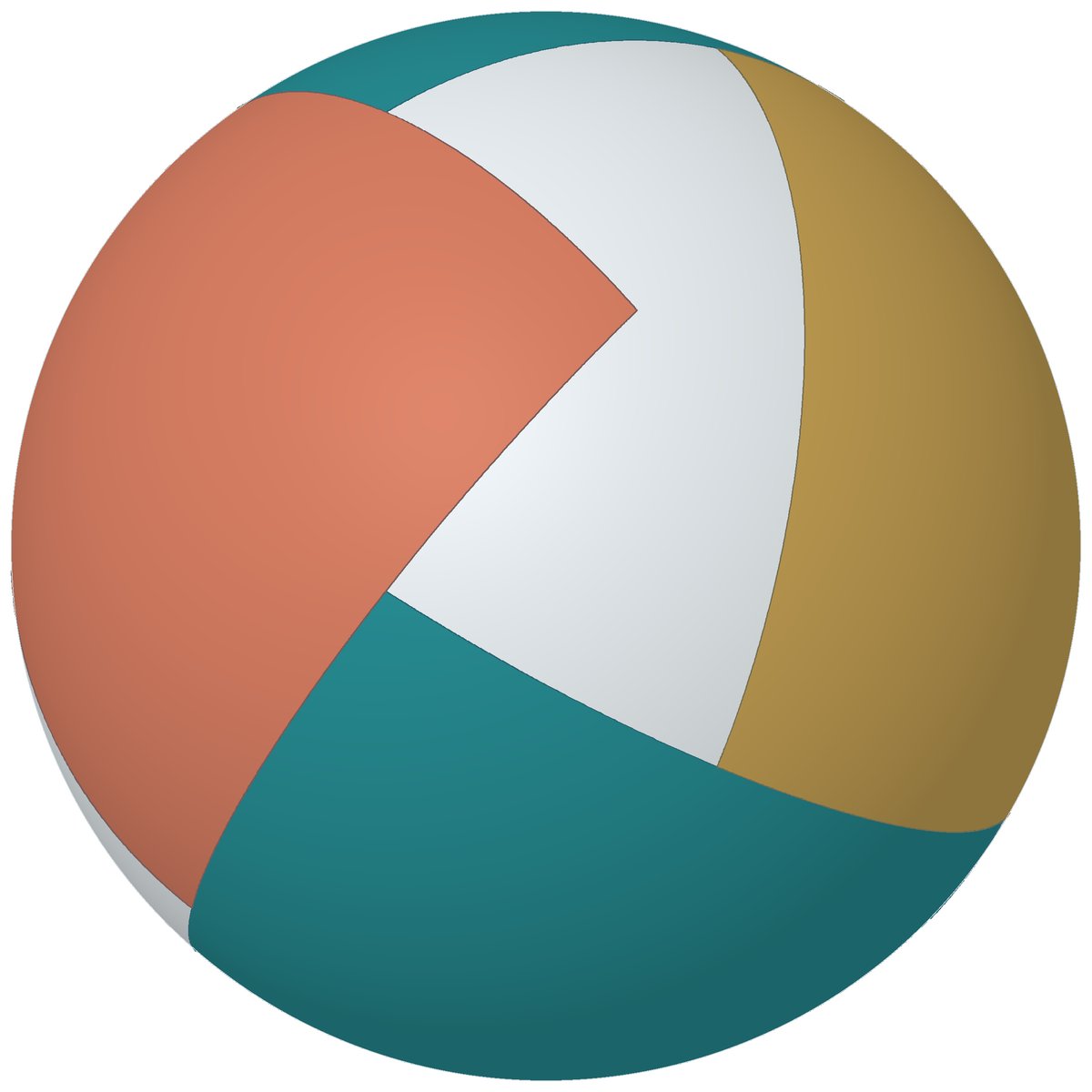}  
\caption{A maximal packing of the 2-sphere  by five regular triangles. The configuration is unique.}
\label{example2}
\end{figure}

The five platonic solids give packings of the sphere into four, eight, and twenty triangles, six squares, and twelve pentagons. Any tiling is necessarily a maximal packing, because no packing can have density greater than one. Each of these is a configuration where a collection of $N$ regular polygons achieve the largest possible size. In this paper we describe and prove the maximality of explicit polygonal packings for a range of $N$ and $d$. These are the first provable maxima not arising from a tiling. Examples are shown in Figure~\ref{example1} and Figure~\ref{example2}.

The problem of packing congruent regular polygons generalizes the classical problem of finding $N$ non-overlapping circles on a sphere with maximal possible radius, known as the {\em Tammes problem} \cite{Tammes1930,GrokTammes,WikiTammes}. The cases $N\le2$ are elementary. Classical proofs settle $N=3$ to $14$ and $N=24$ \cite{FejesToth43,SchutteWaerden,Robinson24,Danzer86,Boroczky11,MusinTarasov13,MusinTarasov}. Cohn's table of spherical codes \cite{CohnTable} keeps an up-to-date list of these cases, with references (an archived copy of its data is \cite{CohnArchive}). As of November 2026 it also marks $N=15$ and $N=16$ as solved, on the strength of recent computer-assisted preprints \cite{Tammes15,Tammes16}, the second of which its author calls a proof candidate. Packing regular polygons on a sphere raises additional difficulties, since polygons have orientations as well as centers.

The spherical polygon problem also has a long history, which by one account goes back to Aristotle. In {\em On the Heavens} (De Caelo III.8),  Aristotle claimed that
regular tetrahedra can fill space without gaps \cite{Aristotle, OSV2026, LagariasZong}. That claim is false. The related question ``How many regular tetrahedra
can share a common vertex?'' is equivalent to a question about packing equilateral spherical triangles. A regular
tetrahedron with one vertex at the center of the sphere cuts out a spherical triangle with side $60\dg$
and interior angle $\arccos(1/3)\approx 70.53\dg$. The maximal number of triangles of this size in a packing is  only known to be one of  $20$, $21$, or $22$
\cite{OSV2026}.

\begin{figure}[htbp]
\centering
\includegraphics[width=0.24\textwidth]{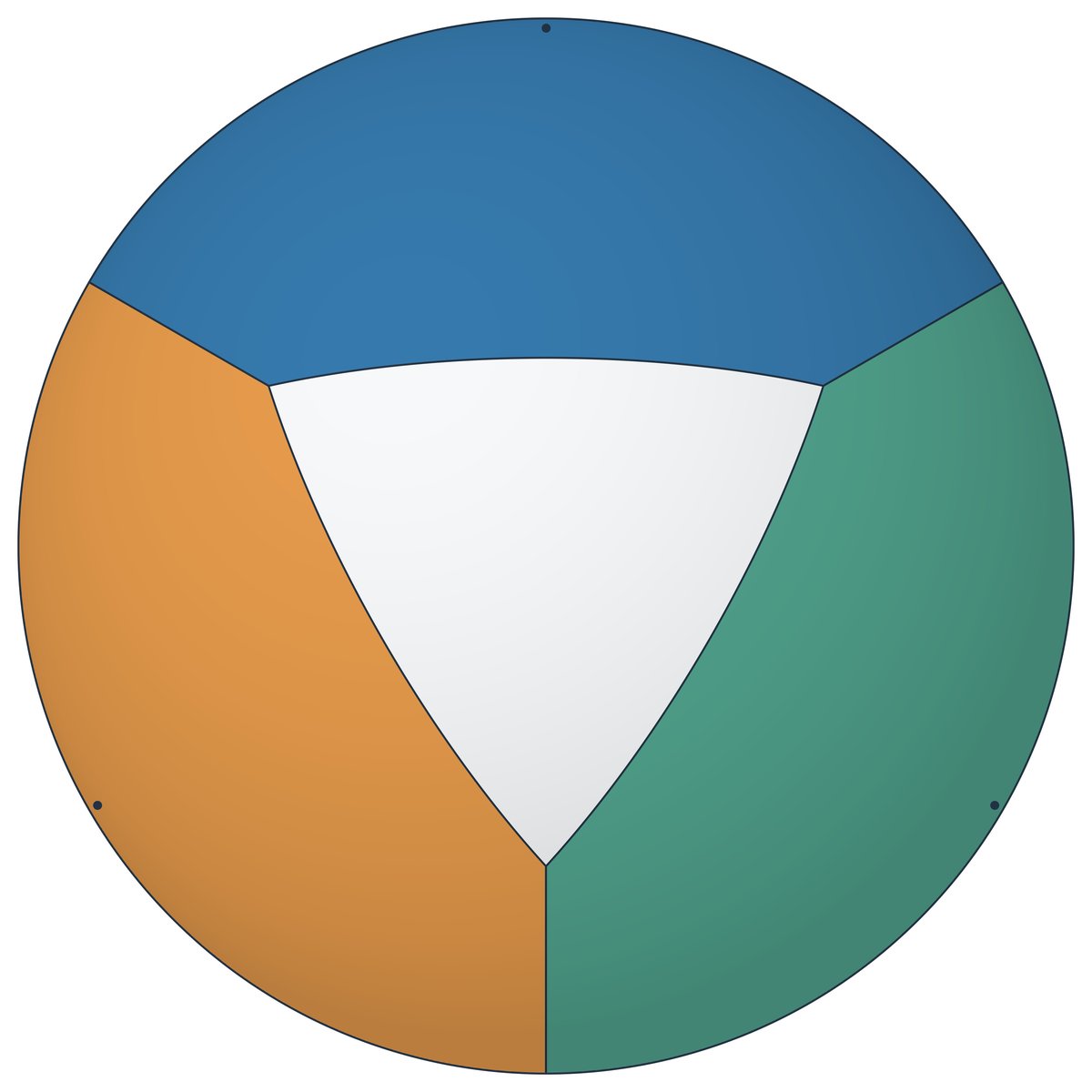} \ \ 
\includegraphics[width=0.24\textwidth]{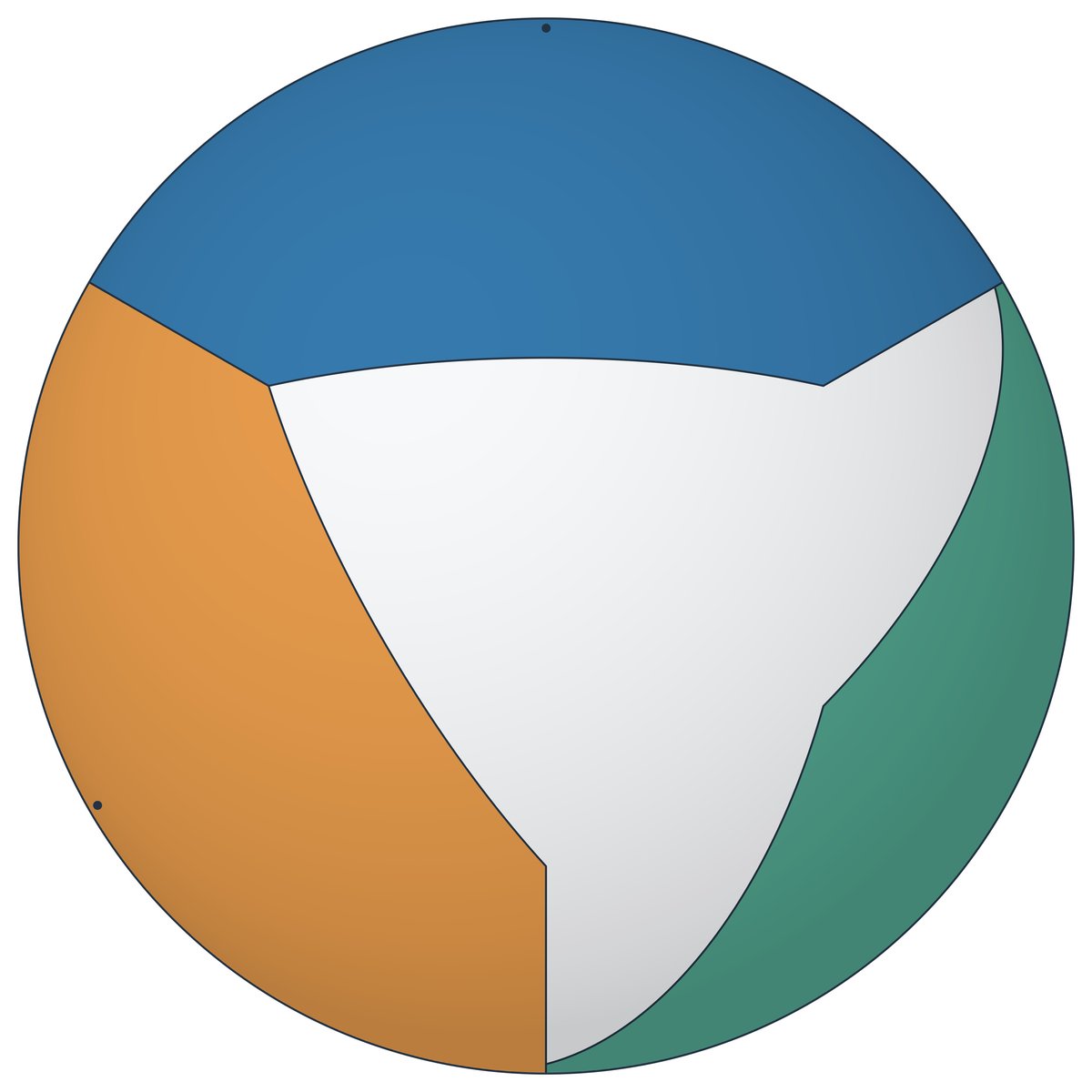}  \ \ \ \ \ \ \ \ 
\includegraphics[width=0.24\textwidth]{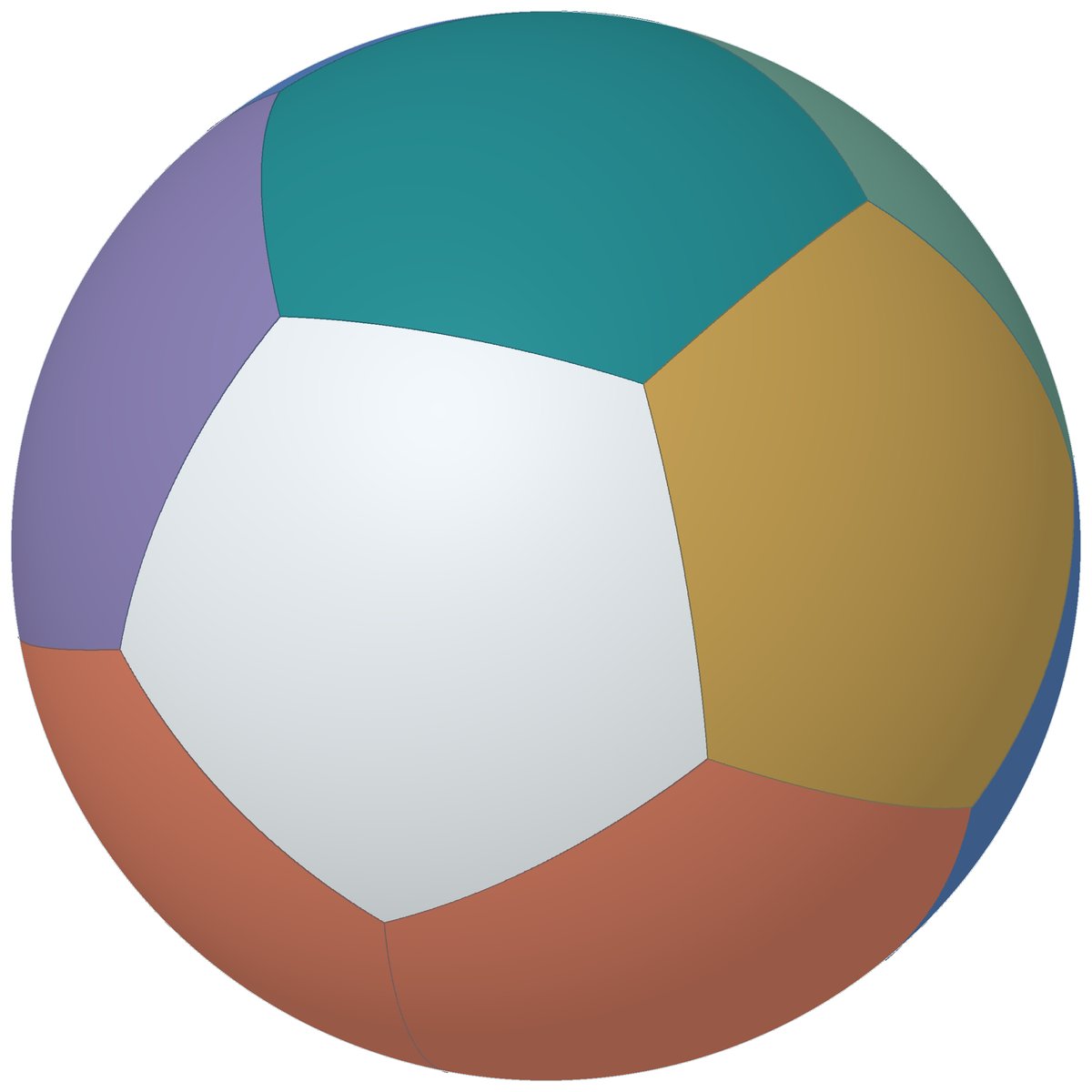}  
\caption{Left and center: the two maximal packings of the 2-sphere by three pentagons, the icosahedral packing and the
mixed packing (Theorem~\ref{thm:pent3}), drawn from exact coordinates from a common viewpoint. In the mixed packing the
pentagon on the right is flipped to the other corner of its lune. Right: the maximal packing by eleven pentagons, the
dodecahedron minus one face (Theorem~\ref{thm:pent11}).}
\label{fig:pentagons}
\end{figure}

In their 2001 paper {\em Packing of Equal Regular Pentagons on a Sphere}, Tarnai and Gáspár asked ``How must $n$ equal non-overlapping regular spherical pentagons be packed on a sphere?'' so as to maximize their size \cite{TarnaiGaspar}. They identified locally maximal arrangements for various values of $N$, and noted that the polygon problem is more difficult than its circular counterpart because the combinatorial structure of contacts between polygons is less readily characterized. While they conjectured various maximal configurations, they did not establish global maximality except for $N=12$, the dodecahedral tiling.  Figure~\ref{fig:pentagons} shows the two maximal packings of three pentagons and the maximal packing of eleven pentagons established in this paper.

In a more recent paper, de Oliveira Filho, Spomer, and Vallentin explored the general problem \cite{OSV2026}. They observed that ``proving maximality is substantially more difficult'' for spherical polygons than for spherical circles, and that rigorous proofs of maximality were known only when the polygons tile the sphere. In some cases they established that a given number of congruent polygons cannot be packed when the polygons exceed a specified size, though without identifying globally maximal configurations. (In \cite{OSV2026}, ``maximal'' refers to the number of
polygons of a given size; here it refers to the size of $N$ polygons.)

Tilings by regular polygons are found in some degenerate cases where either $d$ or $N$ are smaller than three. For example a spherical lune is a 2-sided polygon consisting of two geodesic arcs from the north pole to the south pole of the 2-sphere. One can tile the 2-sphere with $N$ spherical lunes that each subtend an angle of $2\pi/N$ at each pole, showing that each is maximal. We can exclude these by assuming that $d \ge 3$. We can also consider the northern hemisphere to be a $d$-gon by placing $d$ vertices along the equator. Then for any value $d\ge 1$ we get a tiling of the 2-sphere that has the northern and southern hemispheres as its two tiles. For $N=2$ this is the only maximum: two regular $d$-gons with antipodal centers do not overlap for any circumradius less than $\pi/2$, so they can be arbitrarily close to hemispheres (Figure~\ref{fig:n2n4}, left), but the supremum is attained only by two hemispheres, and two open hemispheres are disjoint only if their poles are antipodal. For $d\ge3$ this is also a Lean theorem. We can exclude these cases by requiring $N \ge 3$.  We also assume throughout that $d > 2$, excluding cases involving 0-gons, 1-gons and 2-gons.

\begin{figure}[htbp]
\centering
\setlength{\tabcolsep}{3pt}
\begin{tabular}{cccc}
\includegraphics[width=0.22\textwidth]{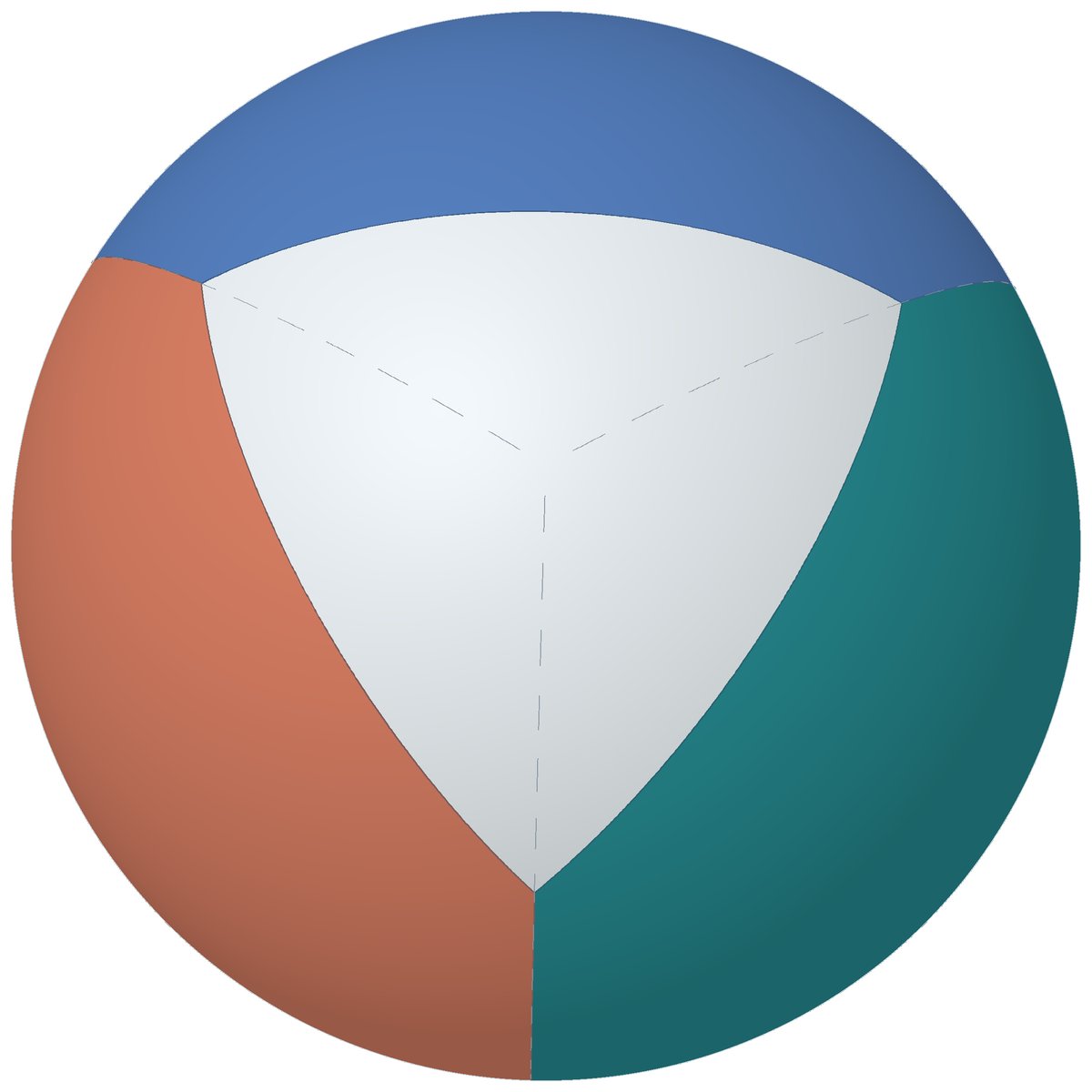} &
\includegraphics[width=0.22\textwidth]{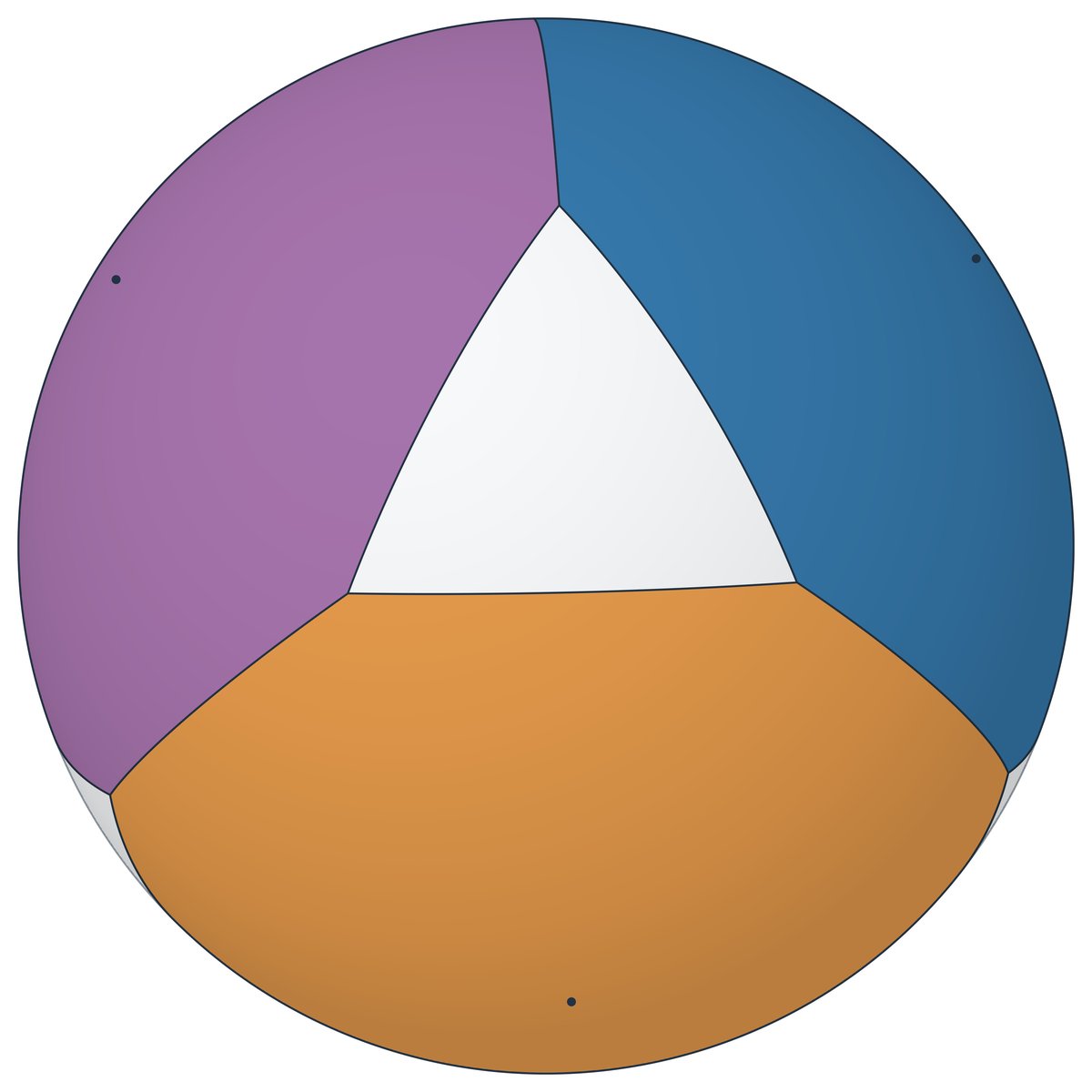} &
\includegraphics[width=0.22\textwidth]{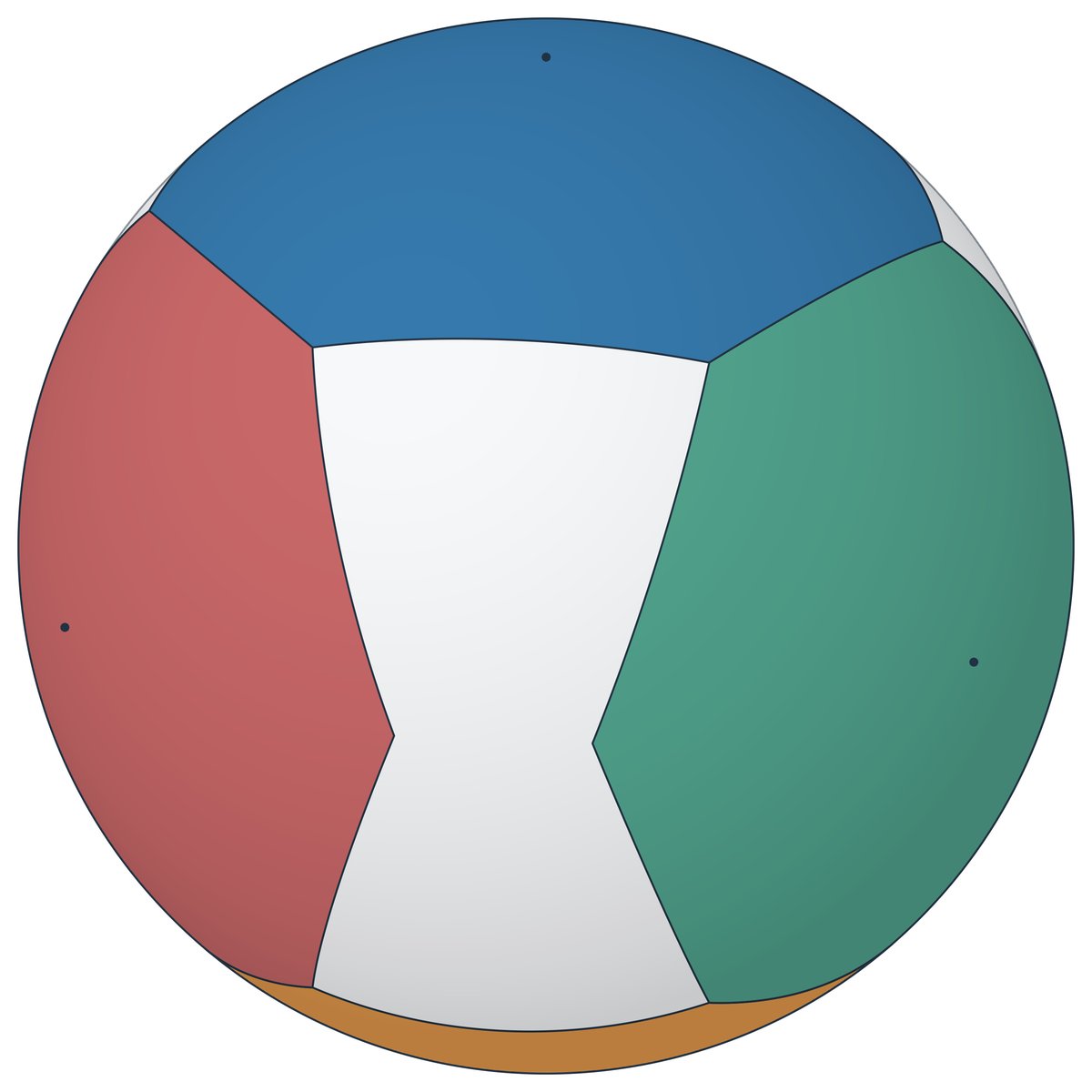} &
\includegraphics[width=0.22\textwidth]{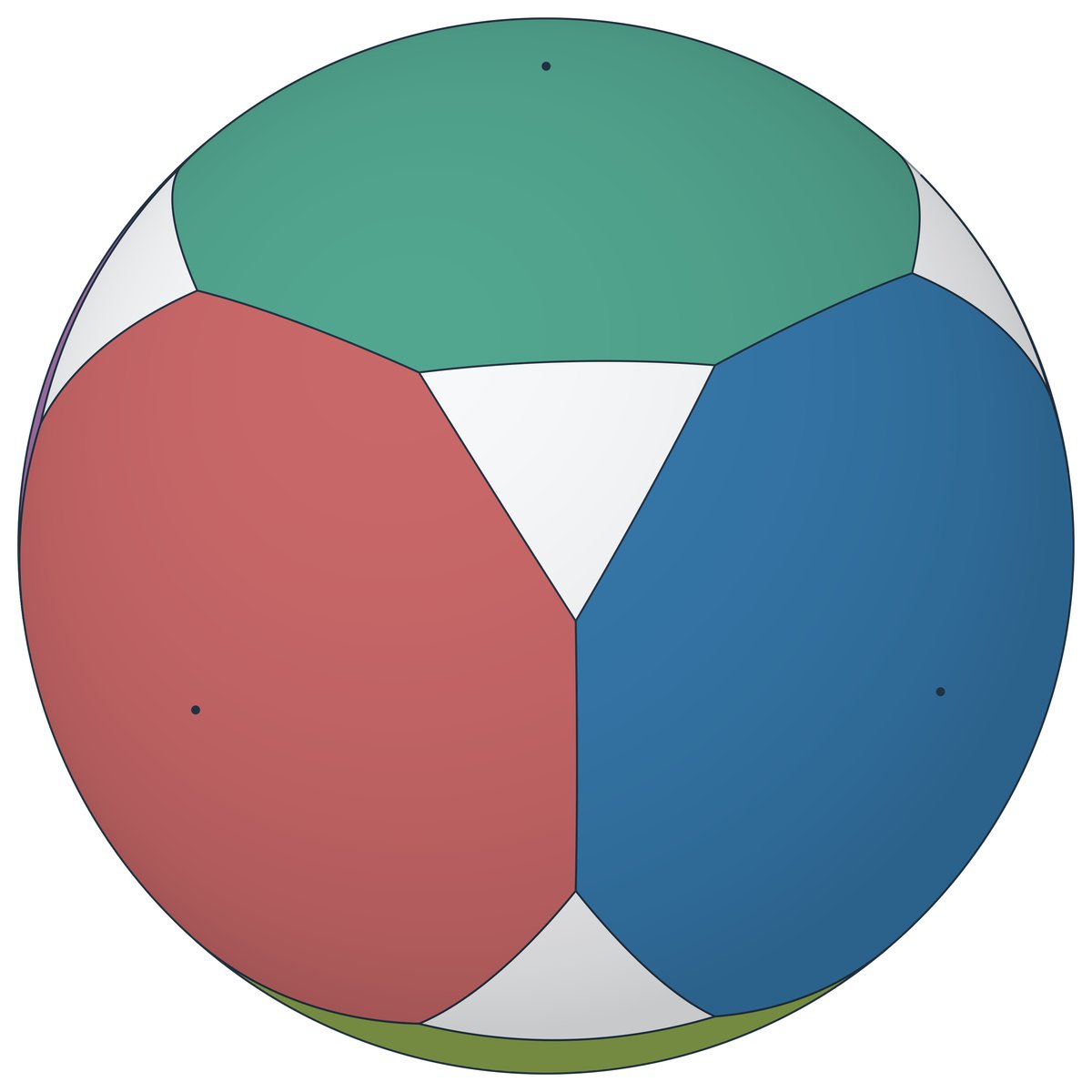} \\
(a) three squares & (b) four hexagons & (c) five hexagons & (d) six octagons \\[4pt]
\includegraphics[width=0.22\textwidth]{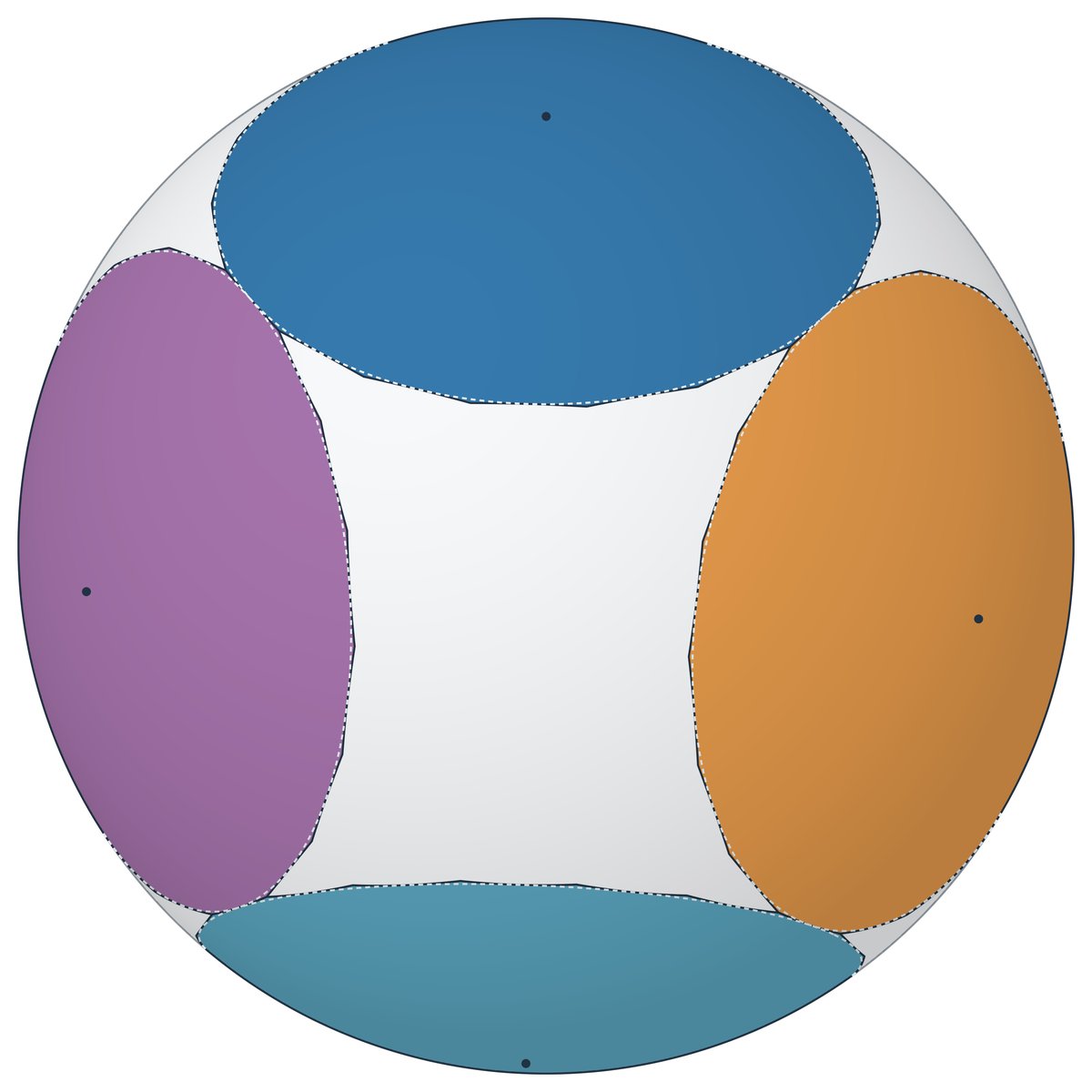} &
\includegraphics[width=0.22\textwidth]{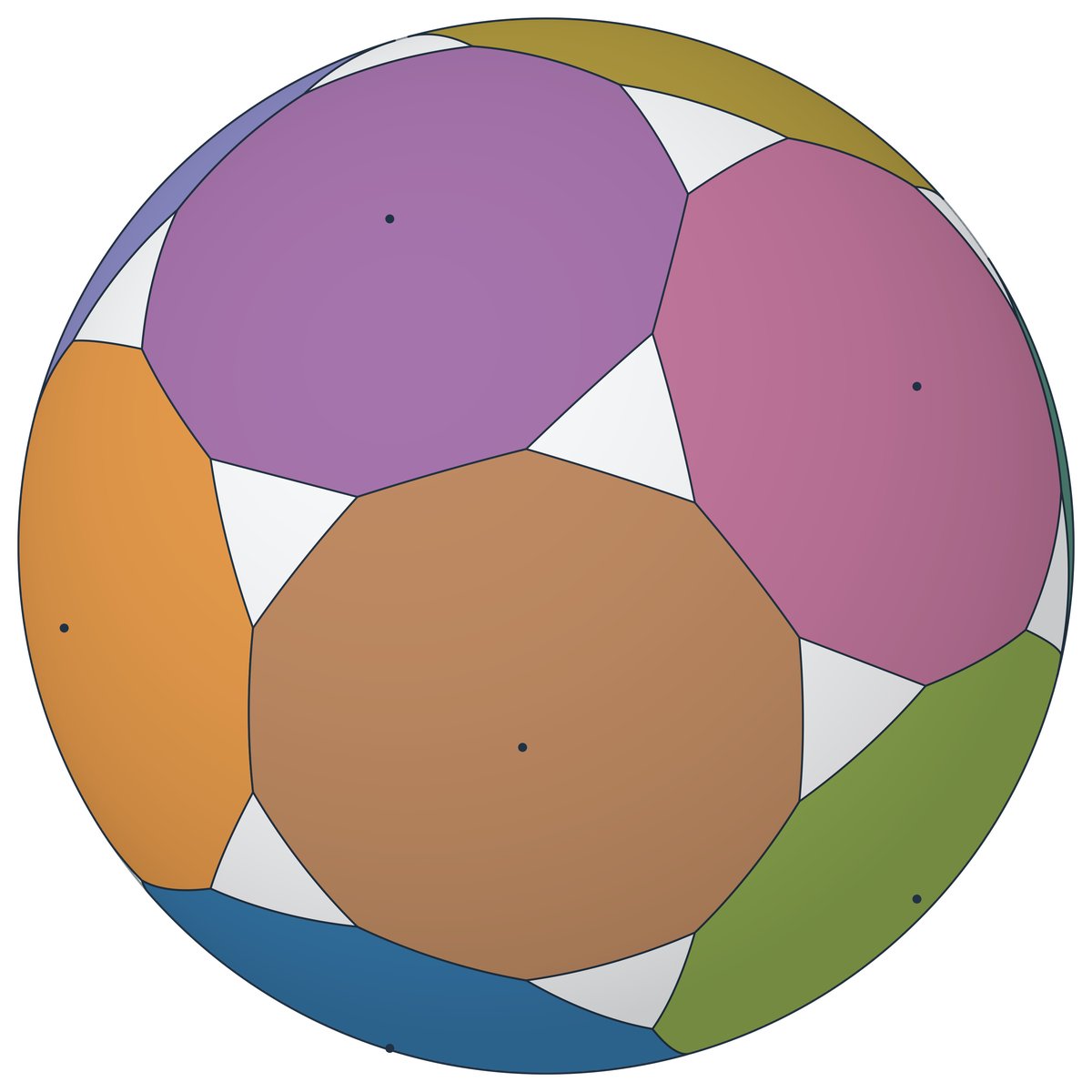} &
\includegraphics[width=0.22\textwidth]{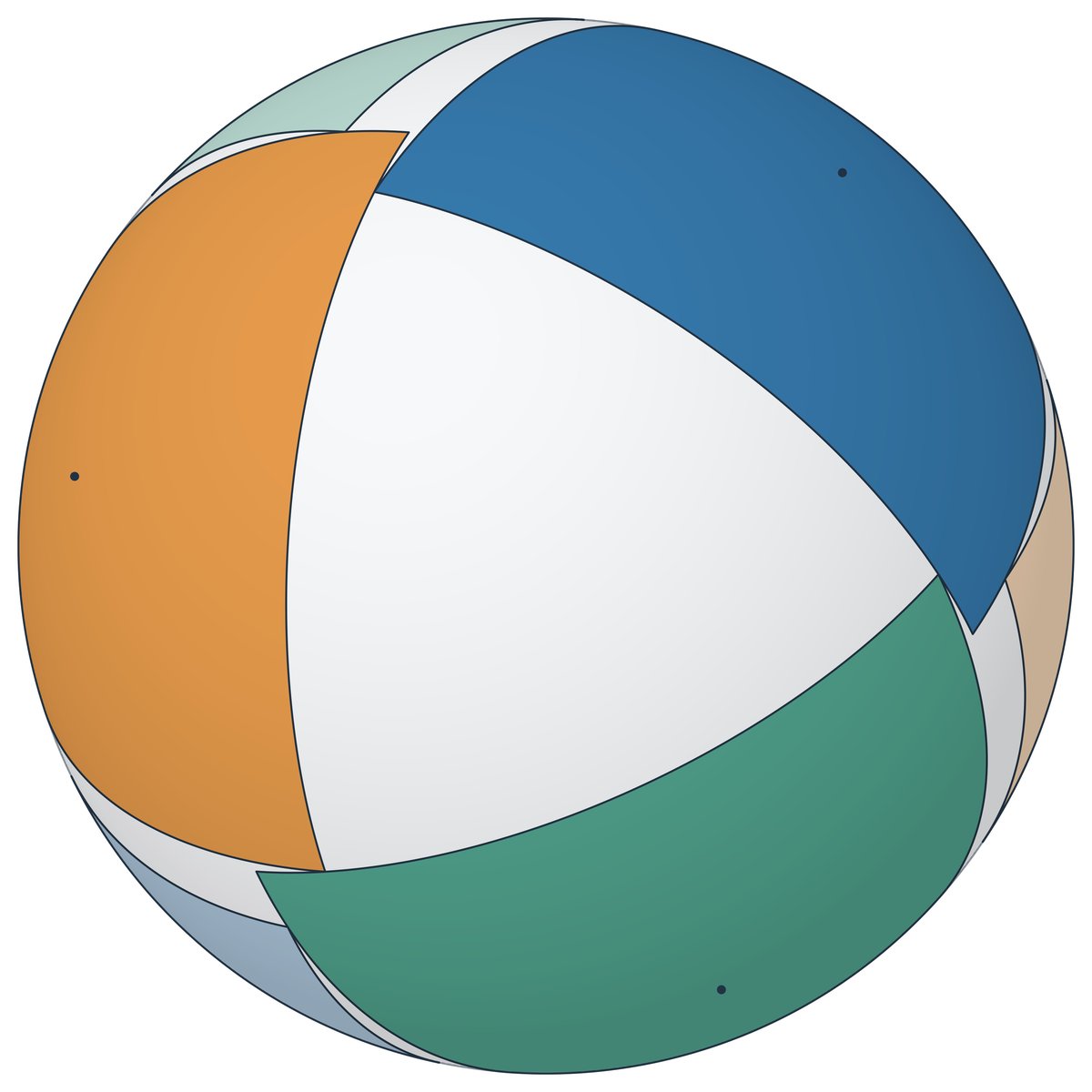} & \\
(e) seven 18-gons & (f) twelve decagons & (g) $\RP$ pinwheel &
\end{tabular}
\caption{Maximal packings illustrating the contributions listed above: (a) the right prism of three squares
(Theorem~\ref{thm:three-even}); (b) four hexagons in the faces of the tetrahedron (Theorem~\ref{thm:ngon4});
(c) five hexagons, centered at two poles and at three equatorial points $120\dg$ apart (Theorem~\ref{thm:ngon56});
(d) six octagons in the faces of the cube (Theorem~\ref{thm:ngon56}); (e) seven 18-gons centered at the seven-point
Tammes configuration (Theorem~\ref{thm:seven}); (f) twelve decagons in the faces of the dodecahedron
(Theorem~\ref{thm:ngon1112}); (g) the pinwheel, a maximal packing of three triangles in $\RP$ drawn with its antipodal
lift (Theorem~\ref{thm:rp2n3}).}
\label{fig:contrib}
\end{figure}

\begin{figure}[htbp]
\centering
\includegraphics[width=\textwidth]{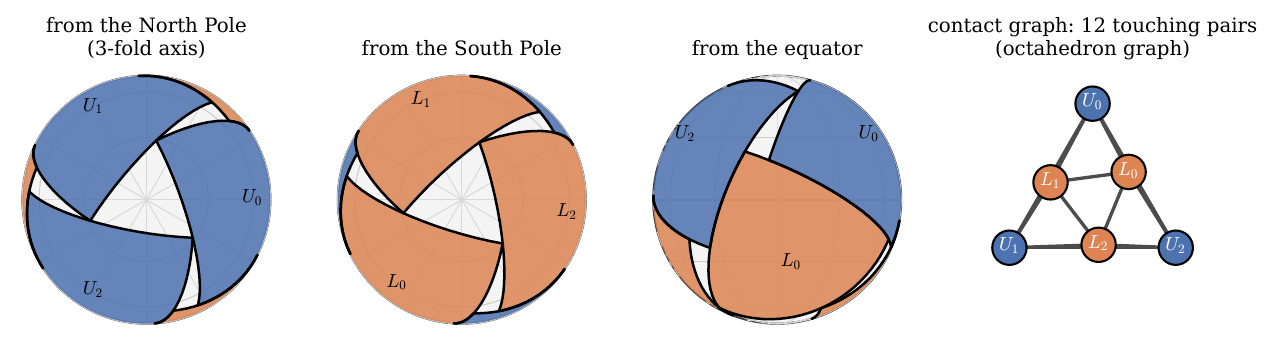}
\caption{The $D_3$ packing of six triangles at $\theta\approx96.0002\dg$: upper triangles blue, lower triangles orange.
Right: its contact graph, the octahedron graph. It is the unique maximal packing of six triangles (Theorem~\ref{thm:n6}).}
\label{fig:n6}
\end{figure}

Our contribution to this problem includes the following:
\begin{enumerate}
 \item {\bf Three $d$-gons, $d$ odd:} A maximal packing of three congruent regular spherical $d$-gons, with $d$ odd, consists of $d$-gons with area equal to $\pi$. There are exactly two such configurations, up to isometry of the sphere and permutations of the polygons and their vertices. So there are exactly two maximal configurations of three regular triangles, three regular pentagons, three regular heptagons, etc. In each the three maximal $d$-gons have area $\pi$ (Figures~\ref{example1} and~\ref{fig:pentagons}).
 \item {\bf Three $d$-gons, $d$ even:} A maximal packing of three congruent regular spherical $d$-gons, with $d$ even, consists of three $d$-gons with area converging to $\pi$ for large $d$. The maximal configuration is unique (Figure~\ref{fig:contrib}a).
  \item {\bf Four squares:} There is a unique maximal configuration of four squares, up to congruence: the exact $D_{2d}$ packing with circumradius $R_0=\arctan\sqrt{1+\sqrt5}\approx60.9306\dg$ (Figure~\ref{fig:sqn4}). Maximality, local and global, and uniqueness are proved in Lean with \code{native\_decide}, in the \code{lean} trust model (Section~\ref{sec:sq4}).
  \item {\bf Four $d$-gons for $d=3k$:} For example four triangles, four hexagons and four nonagons. This follows from the solution to the four points Tammes problem. The maximal packing is unique (Figure~\ref{fig:contrib}b).
 \item {\bf Five $d$-gons for $d$ even:} This follows from the five points Tammes problem. The bound is attained exactly when $d$ is even: by five squares (the cube minus a face), five hexagons, five octagons, five decagons, and so on. The maximal packings correspond to the partitions of $d$ into three parts, each at least $d/4$, so uniqueness depends on $d$: the maximum is unique for $d=4,6,10$, but there are two classes for $d=8$ and three for $d=12$ (Figures~\ref{fig:contrib}c and~\ref{fig:five-classes}).
 \item {\bf Five triangles:} There is a unique maximal configuration of five triangles, up to isometry and permutation. This configuration, shown in Figure~\ref{fig:n5}, has a closed form expression. The fact that it is maximal was proved by an extensive computation, run and checked inside Lean (with \code{native\_decide}, see Section~\ref{sec:n5}; Figure~\ref{example2}).
 \item {\bf Six triangles:} There is a unique maximal configuration of six triangles, up to congruence: a twisted triangular antiprism with symmetry group $D_3$ and interior angle $\theta^*_6\approx96.0002279\dg$ (Figure~\ref{fig:n6}). It has no simple closed form. Maximality and uniqueness are proved in Lean, again with \code{native\_decide}, in the \code{c} and \code{iv} trust models (Section~\ref{sec:n6}).
 \item {\bf Seven triangles:} The octahedron minus one face is a packing of seven triangles with $\theta=90\dg$. Wu \cite{WuSeven} has announced a proof that it is maximal, so that $\theta^*(7)=90\dg$, and that in every maximal packing four triangles share a vertex and tile a hemisphere. This was conjectured in version~1 of this paper (Conjecture~5.12). The announced proof includes a Lean~4 formalization in its own repository, not checked as part of this paper (Section~\ref{sec:n7}).
\item {\bf Six $d$-gons for $d=4k$}: In addition to the Platonic cube, examples of this case include six octagons and six 12-gons. It follows from the  solution of the six points Tammes problem. The maximal packing is unique (Figure~\ref{fig:contrib}d).
\item {\bf Seven $d$-gons for $d=18k$}: Examples are seven 18-gons and seven 36-gons. It follows from the  solution of the seven points Tammes problem, whose equilateral contact triangles have angles of exactly $80\dg$. The maximal packing is unique (Figures~\ref{fig:contrib}e and~\ref{fig:seven}).
 \item  {\bf Eleven pentagons:} The maximal configuration consists of 11 of the 12 pentagons forming a spherical dodecahedron. This follows from the solution to the  Tammes problem for 11 points. The maximal packing is unique (Figure~\ref{fig:pentagons}).
 \item {\bf Twelve $d$-gons for $d=5k$}: In addition to the Platonic dodecahedron, examples of this case include 12 decagons and 12 15-gons. This follows from the solution to the 12 points Tammes problem. The maximal packing is unique (Figure~\ref{fig:contrib}f).
 \item {\bf Nineteen triangles:} The 19 triangles of the icosahedron minus a face do not form a maximal packing: arbitrarily small coordinated motions of many triangles make them larger. We give an explicit packing of 19 larger triangles, and we prove that a packing near it is a strict local maximum, which we conjecture to be the global maximum (Figure~\ref{fig:n19}).
 \item  {\bf Two and three triangles on the projective plane:} Packings of the real projective plane can be viewed as packings of the sphere, with an antipodal symmetry. There are 2 types of maximal packings of 2 triangles and 3 types of maximal packings of 3 triangles on the projective plane. Within each type the triangles can still move, so these maxima are not unique. These are covered by 4 and 6 triangles on the sphere with antipodal symmetry (Figures~\ref{fig:contrib}g, \ref{fig:rp2n2}, and~\ref{fig:rp2types}).
 \item {\bf Seven $d$-gons on the projective plane for $d=12k$:} Examples are seven 12-gons and seven 24-gons in $\RP$. This follows from the solution of the problem of packing seven lines through the origin in $\mathbb{R}^3$ \cite{CHS96,CohnWoo12,CGKLT}, whose optimal lines are the four diagonals and the three face normals of a cube. The maximal packing is unique. The same type of argument gives configurations including four $3k$-gons and five $5k$-gons in $\RP$, but the optimal configurations of eight to twelve lines \cite{CGKLT} give no maximal packings (Section~\ref{sec:rp2ngon}).
\end{enumerate}

All five cases of a Platonic solid minus one face are now settled, the octahedral one by Wu's announced proof. The tetrahedron minus one face ($N=3$ triangles, Theorem~\ref{thm:n3}), the cube minus one face ($N=5$ squares, Theorem~\ref{thm:sq5}), the octahedron minus one face ($N=7$ triangles, proof announced by Wu \cite{WuSeven}), and the dodecahedron minus one face ($N=11$ pentagons, Theorem~\ref{thm:pent11}) are maximal. The icosahedron minus one face ($N=19$ triangles, Theorem~\ref{thm:n19}) is not maximal.

The uniqueness statements hold up to congruence of the packing.

Some of these results are unexpected and rather surprising. Many cases of the maximal spherical packing problem are established by simple but previously overlooked proofs. A remarkable feature of the maximal packings of three $d$-gons with $d$ odd is that for all values of $d$, each $d$-gon has area exactly equal to $\pi$. The case of five triangles gives a configuration determined by an exact formula and gives a sharp area bound. The finite number of known solutions to the Tammes problem on the 2-sphere yields infinite families of solutions to the maximal packing problem. In contrast to what occurs when a tile is removed from any of the other Platonic solids, nineteen icosahedral triangles do not give a maximal packing. This is true despite the fact that  triangles cannot be perturbed individually, and shows that local searches for larger triangles can give misleading evidence about a packing. Finally, there are unexpected continuous families of solutions for two and three triangles in $\RP$.

\paragraph{Polygons of different sizes.} Maximizing the common circumradius $R$ of $N$ congruent regular spherical
$d$-gons is the same problem as maximizing the circumradius of the smallest polygon in a packing of $N$ regular
$d$-gons of arbitrary sizes. Indeed, a regular $d$-gon of circumradius $R<\pi/2$ is the intersection of $d$
hemispheres, and shrinking it about its center without rotating it moves each bounding great circle inward, so the
smaller polygon lies inside the larger one. Shrinking every polygon of a packing to the size of the smallest
therefore gives a packing of congruent polygons with the same centers and orientations, and the two problems have
the same maximum. So every bound in this paper applies to the smallest polygon of a packing of polygons of different
sizes, and the equality cases determine the centers and orientations, though not necessarily the sizes of the larger
polygons. (If every polygon of every maximal congruent packing touches another, as in the uniquely determined
packings of this paper, then no polygon of an extremal packing can be larger than the smallest: after shrinking it
would touch a neighbor, and enlarging it again would make it overlap that neighbor.) The reduction is a Lean theorem
(\code{congruent\_radii\_eq\_mixed\_min\_radii} and \code{mixed\_bound\_iff} in \code{NGonN3/Many/Mixed.lean}),
together with the transferred bounds for $N=3,4,5,6$.

Apart from the seven triangles, where we rely on the announced proof \cite{WuSeven}, each of the claims listed above is rigorously proved. Some  have short proofs that could easily have been previously found, but seem to have escaped notice. Some proofs are traditional and are presented along with a Lean verification. Others rely on extensive, provably rigorous computations. The  nature of each proof will be described.

For related results about tilings, see \cite{Adams1, Adams2, Adams3}.

\paragraph{Organization and Summary of Results.}
Section~\ref{sec:defs} sets up notation and the two basic bounds.
Section~\ref{sec:three} proves the results for three regular $d$-gons and gives the explicit packings of three
triangles, squares, and pentagons (Section~\ref{sec:three-small}). Section~\ref{sec:tilings} treats tilings, and Section~\ref{sec:gaps} treats other maximal packings with gaps:
five squares and eleven pentagons (Section~\ref{sec:tammessharp}), nineteen triangles,
and four, five, six, eleven, and twelve regular $d$-gons (Section~\ref{sec:ngonmany}), seven regular $18k$-gons and
the other Tammes configurations (Section~\ref{sec:tammes7}), and seven triangles (Section~\ref{sec:n7}).
Section~\ref{sec:method} describes the computer-assisted method, and Sections~\ref{sec:n3} to~\ref{sec:sq4} treat
the saddles and anti-optima of three triangles, five and six triangles, and four squares. Section~\ref{sec:summary} collects the results in Table~\ref{tab:summary}.
Several kinds of claims appear, and we keep them apart throughout. A \emph{Lean theorem} has been checked
in the Lean~4 proof assistant with no unproved steps, while a \emph{conditional} Lean theorem is checked in Lean
from a named hypothesis. A \emph{non-Lean proof} is a traditional proof that is not formalized. A \emph{search result}
rests on a computer branch-and-bound search that Lean has not replayed. Anything else is a conjecture. We also keep
apart three levels of formal evidence: a Lean theorem that depends only on Lean's standard axioms; a Lean theorem that
also depends on computations that Lean compiled and ran (\code{native\_decide}), where we name the trust model
(\code{lean}, \code{iv}, or \code{c}) of the compiled checkers; and results proved on paper or checked numerically
outside Lean. Three results use \code{native\_decide}: the theorems for five and for six triangles, and the exact
theorem for four squares. We indicate where this happens. Section~\ref{sec:rp2} treats packings of a hemisphere (Section~\ref{sec:hemi}) and of the real projective plane $\RP$, that is, antipodally symmetric packings of $S^2$, for $N=1,2,3,4,9,10$ (Table~\ref{tab:rp2}), and regular $d$-gons in $\RP$ (Section~\ref{sec:rp2ngon}). The full arguments are in the technical manuscripts
\cite{ManN234,ManN5,ManSquares,ManNGonLean} and in the repository described in Section~\ref{sec:tools}.
Appendix~\ref{app:n19} collects the verification details for nineteen triangles.

\section{Regular spherical polygons and elementary bounds}\label{sec:defs}

\begin{figure}[htbp]
\centering
\includegraphics[width=.74\textwidth]{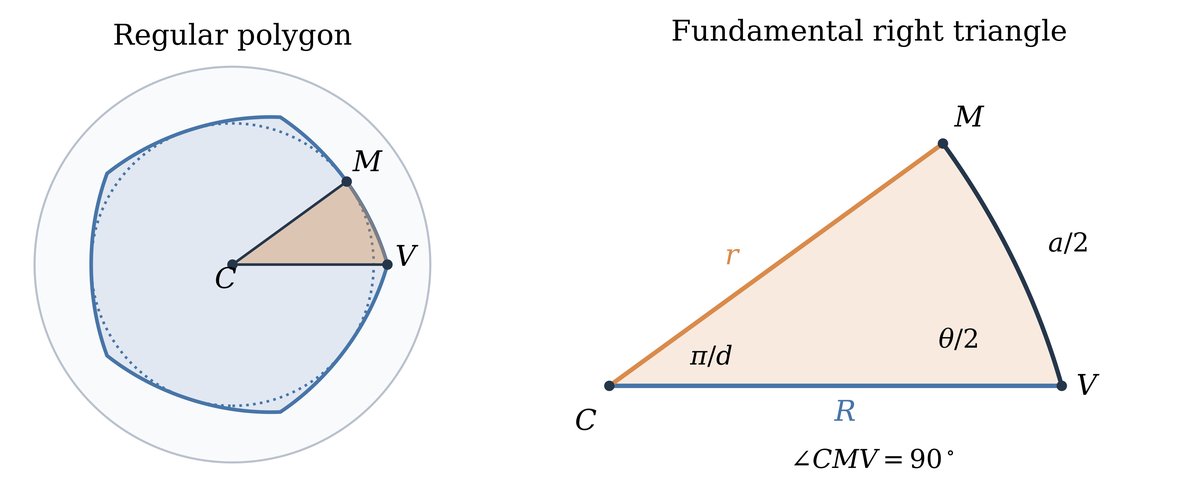}
\caption{A regular spherical polygon and its fundamental right triangle. $CV=R$, $CM=r$, and $MV=a/2$. The angles
at $C$, $V$, and $M$ are $\pi/d$, $\theta/2$, and $\pi/2$, respectively.}
\label{fig:model}
\end{figure}

\paragraph{Regular spherical polygons.}
A regular spherical $d$-gon is the spherical convex hull of $d$ equally spaced points on a circle of spherical
radius $R\in(0,\pi/2)$.  Its sides are great-circle arcs of length in $(0,\pi)$. Write $C$ for its center, $a$ for its side length,
$r$ for its inradius, and $\theta$ for its interior angle. The geodesics from $C$ to a vertex $V$ and to the midpoint
$M$ of an adjacent edge form a right spherical triangle (Figure~\ref{fig:model}). Thus
\[
\tan r=\cos\tfrac{\pi}{d}\,\tan R,\qquad
\sin\tfrac a2=\sin\tfrac{\pi}{d}\,\sin R,\qquad
\cos\tfrac{\theta}{2}=\sin\tfrac{\pi}{d}\,\cos r,\qquad
\Area=d\theta-(d-2)\pi .
\]
Concretely, a regular $d$-gon of circumradius $R$ is given by its center $c$ and an orthonormal tangent frame
$(e_1,e_2)$ at $c$ with $e_1 \times e_2 = c$. Its vertices are
\[
v_k=\cos R\,c+\sin R\,\Bigl(\cos\tfrac{2\pi k}{d}\,e_1+\sin\tfrac{2\pi k}{d}\,e_2\Bigr),\qquad k\in\mathbb{Z}\ (\text{indices mod } d),
\]
and its open interior is the set of unit vectors $x$ with $\langle v_k\times v_{k+1},x\rangle>0$ for all $k$.
For fixed $d$, the quantities $a,r,R,\theta$ and the area increase together. We measure size by $\theta$ for
triangles and by $R$ for the other polygons. Angles in the area formula are in radians. A polygon also has an
orientation about its center, which we call its \emph{spin}. The next three paragraphs give the formulas for
$d=3,4,5$ explicitly.

\paragraph{Triangles.}
An \emph{equilateral spherical triangle} is a region on $S^2$ bounded by three arcs of great circles of
equal length, meeting at three equal angles. It is determined, up to rotation, by its interior angle $\theta$
(the angle between two sides at a vertex). Unlike in the plane, $\theta$ is not always $60\dg$:
\begin{itemize}
\item A very small equilateral triangle is nearly flat, so its angles are just above $60\dg$. As the triangle
shrinks to a point, $\theta$ decreases to $60\dg$. No spherical triangle has $\theta$ exactly $60\dg$.
\item One eighth of the sphere (an \emph{octant}, e.g.\ $x,y,z\ge 0$) has $\theta = 90\dg$.
\item A face of the regular tetrahedron, projected onto the sphere, has $\theta = 120\dg$.
\item As $\theta\to180\dg$ the three vertices approach a great circle and the triangle fills a hemisphere. A great circle can be thought of as a degenerate triangle with $\theta=180\dg$.
\end{itemize}
So $\theta$ ranges over $(60\dg,180\dg)$, and bigger $\theta$ means a bigger triangle.
The same letters are used for triangles, squares, and pentagons. The side length $a$ is the spherical length of an edge.
The circumradius $R$ is the spherical distance from the center of the tile to a vertex, and the inradius $r$ is the
spherical distance from the center to an edge. Write $\gamma=\cos\theta$ (the letter $c$, with or without an index,
is reserved for centers). Spherical trigonometry gives
\begin{equation}\label{eq:trig}
\begin{gathered}
\cos a = \frac{\gamma}{1-\gamma},\qquad
\cos^2 R = \frac{1+\gamma}{3(1-\gamma)},\qquad
\tan r = \tfrac12\tan R,\\
\cos\frac{\theta}{2} = \frac{\sqrt3}{2}\cos r,\qquad
\Area = 3\theta-\pi .
\end{gathered}
\end{equation}
The area formula is Girard's theorem: the area of a spherical triangle is its angle sum minus $\pi$.
For example, $\theta=120\dg$ gives $\cos a=-1/3$ ($a\approx109.47\dg$), $\cos R = 1/3$, and area $\pi$,
one quarter of the sphere. All of $a,R,r$ and the area increase with $\theta$, so maximizing $\theta$ is the
same as maximizing any of them, and also the same as maximizing the density
$N(3\theta-\pi)/(4\pi)$. Several Lean statements are phrased with the edge cosine $q=\cos a$ in place of $\theta$. By  \eqref{eq:trig} a smaller edge cosine is a larger triangle. The Lean proofs of the $N=3$, $4$, and $8$ bounds
do not take Girard's theorem as a hypothesis.

\paragraph{Squares.}
A \emph{regular spherical square} is measured by its circumradius $R\in(0,\pi/2)$. It is given by a center
$c\in S^2$ and an orthonormal tangent frame $(e_1,e_2)$ at $c$. Write $s=\sin r$ and $t=\cos r$ for the inradius $r$.
The inward edge normals are $s\,c\pm t\,e_i$ ($i=1,2$), and the open square is the set of points at which all four
normals are positive, that is, the set of $x$ with $|x\cdot e_i|<(s/t)\,(x\cdot c)$ for $i=1,2$. Then
\begin{equation}\label{eq:sq}
\cos^2 R=\frac{t^2}{1+s^2},\qquad\text{that is,}\qquad \tan R=\sqrt2\,\tan r .
\end{equation}
The open cap of radius $r$ about $c$ lies in the open square, so two squares with disjoint interiors have centers
at least $2r$ apart. The frame matters only through the set $\{\pm e_1,\pm e_2\}$: a quarter-turn of the frame
does not change the square. The cube face has $s=t=\sqrt2/2$ and $\cos^2R=1/3$.

\paragraph{Pentagons.}
A \emph{regular spherical pentagon} is also measured by its circumradius $R\in(0,\pi/2)$ and given by a center
$c\in S^2$ and an orthonormal tangent frame $(e_1,e_2)$ at $c$. Its vertices are
\[
v_k=\cos R\,c+\sin R\,\Bigl(\cos\tfrac{2\pi k}{5}\,e_1+\sin\tfrac{2\pi k}{5}\,e_2\Bigr),\qquad k=0,\dots,4,
\]
and the pentagon is the spherically convex region bounded by the five arcs $v_kv_{k+1}$ (indices mod $5$). It lies
in the open hemisphere about $c$. Right triangles with vertices at the center, a vertex, and the midpoint of an edge
give
\begin{equation}\label{eq:pent}
\begin{gathered}
\tan r=\cos\tfrac{\pi}{5}\,\tan R=\tfrac{1+\sqrt5}{4}\,\tan R,\qquad
\sin\tfrac a2=\sin\tfrac{\pi}{5}\,\sin R,\\
\cos\tfrac{\theta}{2}=\sin\tfrac{\pi}{5}\,\cos r,\qquad
\Area=5\theta-3\pi .
\end{gathered}
\end{equation}
All of $r,a,\theta$ and the area increase with $R$, so maximizing $R$ is the same as maximizing any of them, and the
same as maximizing the density $N(5\theta-3\pi)/(4\pi)$. At $\tan R=2$, the maximum for three pentagons
(Section~\ref{sec:pent3}), we get $\tan r=\varphi=(1+\sqrt5)/2$, $\cos a=1/\sqrt5=\cos R$ (so $a=R$), $\theta=144\dg$,
and area $\pi$. The face of the regular dodecahedron has $\theta=120\dg$ and $\tan R=3-\sqrt5$. As $R\to90\dg$ the
vertices approach five equally spaced points on a great circle, $\theta\to180\dg$, and the pentagon fills a
hemisphere.

For the pentagon problem of Tarnai and G\'asp\'ar (Section~\ref{sec:intro}), their mechanical method, similar to the
``heating'' technique for circle packings, found locally extremal arrangements, which they conjectured to be maximal,
for $N=1,2,3,4,7,9,11,12$, and locally non-extremal arrangements for $N=10$ and $32$ \cite{TarnaiGaspar}. The lower
bounds of \cite{OSV2026} for pentagons closely approximate theirs, except for $N=9$, where \cite{OSV2026} finds a
larger radius. Section~\ref{sec:pent3} proves the case $N=3$. We have not been able to check against their figures which of our two maximal three-pentagon
packings their paper shows, so we make no claim about that.

\begin{figure}[htbp]
\centering
\includegraphics[width=.68\textwidth]{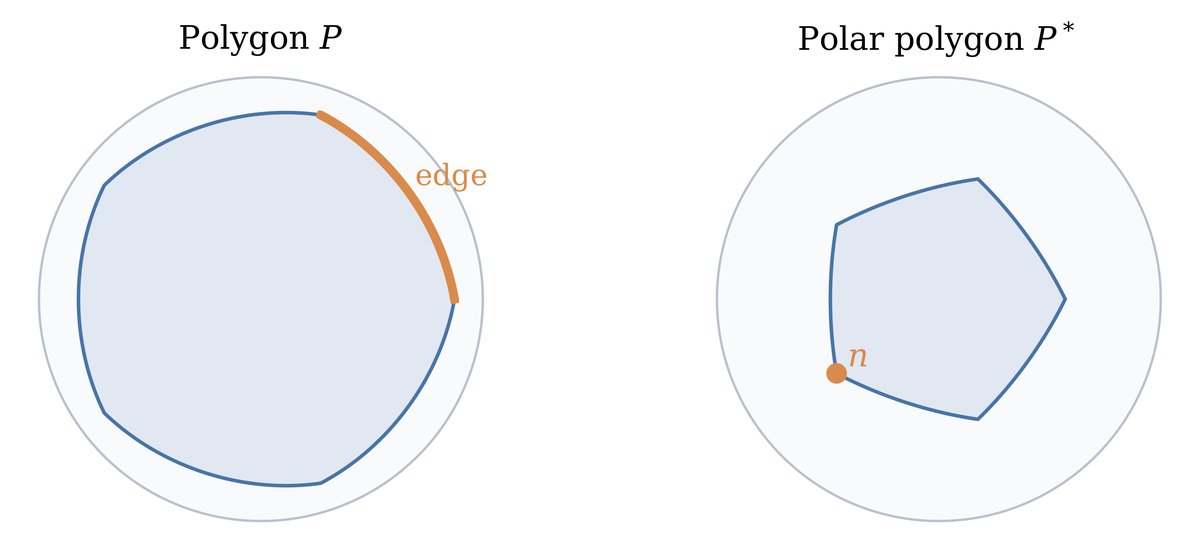}
\caption{Spherical polarity turns an edge of $P$ (orange) into a vertex of $P^*$: the inward unit normal $n$ to its
supporting great circle. A point of $P^*$ specifies a hemisphere containing $P$. Both panels are viewed along the
common center axis.}
\label{fig:polar}
\end{figure}

\paragraph{Spherical polarity.}
Polarity turns the edges of a convex polygon into points. For a convex spherical polygon $P$, the points $u$ with
$u\cdot x\ge0$ for every $x\in P$ are the centers of the hemispheres that contain $P$. This set is the \emph{polar
set} $P^*$ (defined formally, and used, in Section~\ref{sec:odd}). Each edge of $P$ lies on a great circle that
bounds a hemisphere containing $P$. The center of that hemisphere, the inward unit normal of the great circle, is a
vertex of $P^*$ (Figure~\ref{fig:polar}). So the polar set of a regular $d$-gon is again a regular $d$-gon, whose
vertices are the inward unit normals of the $d$ edges of $P$, and the exterior angle $\pi-\theta$ at a vertex of $P$
becomes the side length of $P^*$. A point of $P^*$ specifies a hemisphere containing $P$. Hence if a great circle
separates two polygons, its unit normal pointing toward the first lies in the polar set of the first polygon, and its
antipode lies in the polar set of the second. This is how polar sets enter the proofs for three polygons in
Section~\ref{sec:three}.

\begin{definition}\label{def:thetastar}
For $N\ge2$, let $\theta^*(N)$ be the supremum of all $\theta$ such that $N$ congruent equilateral spherical
triangles with interior angle $\theta$ can be placed on $S^2$ with pairwise disjoint interiors. Let $R^*_d(N)$ be the
analogous supremum of circumradii for $N$ congruent regular spherical $d$-gons. Thus $R^*_4(N)$ is for squares and
$R^*_5(N)$ for pentagons.
\end{definition}

For $N=1$ every single polygon is a packing, so the supremum of $R$ is $\pi/2$ (for triangles, $\theta\to180\dg$). It
is approached by polygons that tend to a hemisphere, and it is not attained within the model $R<\pi/2$.

Removing a piece from a packing leaves a packing, so $\theta^*(N)\ge\theta^*(N+1)$, and similarly for squares and
pentagons.
Shrinking every piece about its own center also preserves a packing.

\paragraph{The area bound.}
The $N$ triangles have total area $N(3\theta-\pi)$, which cannot exceed $4\pi$. Hence
\begin{equation}\label{eq:area}
\theta^*(N) \le \frac{\pi}{3} + \frac{4\pi}{3N} = 60\dg + \frac{240\dg}{N}.
\end{equation}
Equality holds exactly when the packing is a tiling. This gives $180\dg,140\dg,120\dg,108\dg,100\dg,\dots$
for $N=2,3,4,5,6,\dots$. For pentagons the same argument gives $N(5\theta-3\pi)\le4\pi$.

\begin{figure}[htbp]
\centering
\includegraphics[width=0.78\textwidth]{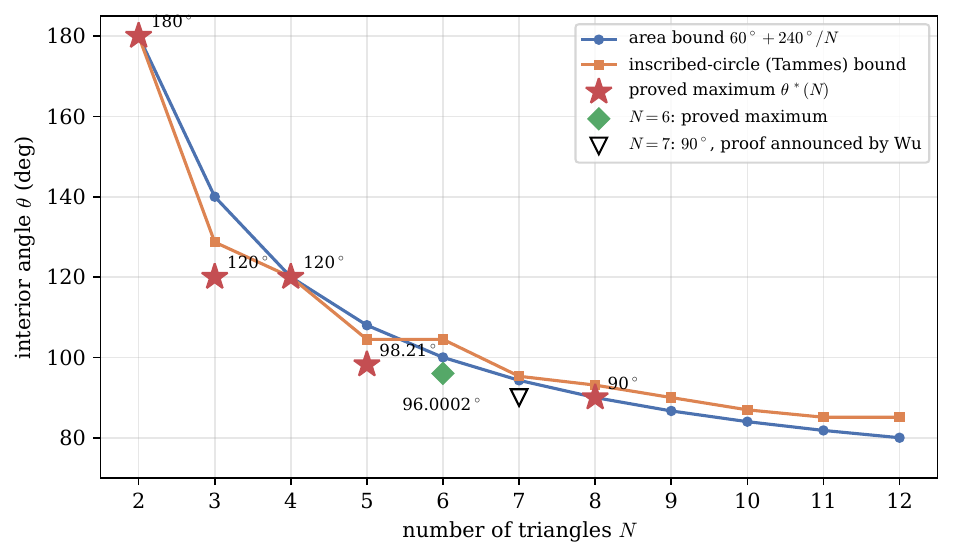}
\caption{Upper bounds on $\theta^*(N)$ for triangles from area \eqref{eq:area} and from inscribed circles
\eqref{eq:tammes}, together with the angles of Table~\ref{tab:summary}. The mark for $N=6$ is the maximum
(Theorem~\ref{thm:n6}). The mark for $N=7$ is at $\theta=90\dg$, the maximum according to
the proof announced by Wu \cite{WuSeven}.}
\label{fig:bounds}
\end{figure}

\paragraph{The inscribed-circle (Tammes) bound.}
We call the closed region bounded by a circle on $S^2$ a \emph{cap}; the inscribed circle of a polygon bounds its
\emph{inscribed cap}, and it is the caps that are packed. Each triangle contains its inscribed cap, of radius $r$. A packing by triangles therefore gives a packing
of the inscribed circles, so $r$ is at most the maximal Tammes radius $r_N$ for $N$ circles, and by
\eqref{eq:trig}
\begin{equation}\label{eq:tammes}
\theta^*(N) \le 2\arccos\Bigl(\tfrac{\sqrt3}{2}\cos r_N\Bigr).
\end{equation}
For $N=5$, the Tammes maximum has minimum distance $90\dg$, so $r_5=45\dg$ and \eqref{eq:tammes} gives
$\theta^*(5)\le\arccos(-1/4)\approx104.48\dg$, better than the area bound $108\dg$.
For $N=3$ it gives $128.68\dg$ (versus $140\dg$). For $N=4$ both bounds give $120\dg$, and for $N\ge6$
the area bound is the better of the two. Figure~\ref{fig:bounds} compares both bounds with the known maxima.
The same inscribed-cap argument applies to squares and pentagons. It is sharp for three, five, and six squares and
for eleven pentagons (Sections~\ref{sec:tilings} and~\ref{sec:gaps}).

\section{Packings of three polygons}\label{sec:three}

In this section we describe maximal packings of three $d$-gons, for every $d\ge 3$. The argument is somewhat simpler for even-sided polygons, which we present first. When the number of sides is odd there are exactly two distinct maximal configurations. The area of a $d$-gon in any of these odd-sided configurations is exactly $\pi$.  In the limit as $d \to  \infty$, both the even and odd configurations converge to three round circles of diameter $2\pi/3$ with centers on the equator.

\subsection{Three even-sided polygons}
We establish the maximal packing of three $d$-sided regular spherical polygons with $d$ even.

\begin{theorem}\label{thm:three-even}
A maximal packing of three $d$-sided regular spherical polygons with $d$ even consists of three such polygons with centers equidistant on the equator, with each pair sharing a single common edge. This configuration is unique. The area of a maximal $d$-gon is $2\pi-2d\,\arcsin\!\left(\frac12\sin\frac{\pi}{d}\right).$
\end{theorem}
\begin{proof}
The inscribed circle in a regular spherical $d$-gon is tangent to each edge of the $d$-gon at the center point of that edge.  When $d$ is even, the inscribed circle meets the edge midpoints in pairs of points that are diametrically opposite on the circle. The Tammes problem solution for $N=3$ is known. There are three disjoint circles of radius $\pi/3$ on the 2-sphere, this is the maximal size of three disjoint circles, and any such configuration has the center points of the circles lying on a great circle, which we can take to be the equator. Placing the center points of three even-sided polygons at the three centers of these circles and rotating each so they meet the equator at a right angle shows that the polygons can be placed so that their interiors are disjoint and so that their inscribed circles have radius $\pi/3$.  Any larger disjoint polygons would lead to overlapping inscribed circles, and thus overlapping polygons. Moreover a configuration in which a polygon was rotated relative to the equator by an angle of less than $2\pi/d$ would lead to an overlap with an adjacent polygon. Rotation by $2\pi/d$ corresponds to a symmetry of the polygon.  A computation with spherical geometry shows that the area of a spherical $d$-gon whose inscribed circle has radius $\pi/3$ is equal to $2\pi-2d\,\arcsin\!\left(\frac12\sin\frac{\pi}{d}\right)$, since its interior angle $\alpha$ satisfies $\cos(\alpha/2)=\cos(\pi/3)\sin(\pi/d)$ and its area is $d\alpha-(d-2)\pi$.
\end{proof}

Two steps of this proof can be made explicit. First, the bound for three caps: if the open caps of radius $r$
about unit vectors $c_0,c_1,c_2$ are disjoint, then $c_i\cdot c_j\le\cos2r$ for $i\ne j$, and
\begin{equation}\label{eq:caps}
0\le|c_0+c_1+c_2|^2=3+2\sum_{i<j}c_i\cdot c_j\le3+6\cos2r ,
\end{equation}
so $\cos2r\ge-\frac12$, that is, $r\le60\dg$. Equality occurs only if $c_0+c_1+c_2=0$, that is, only if the centers
are $120\dg$ apart on a great circle. Second, the step about rotations is the following lemma, which is used again
in Section~\ref{sec:tammessharp}.

\begin{lemma}[Tangency]\label{lem:tangency}
If two regular spherical polygons have inradius $r$, disjoint interiors, and centers exactly $2r$ apart, then the
arc from each center to the other passes through the midpoint of an edge.
\end{lemma}
\begin{proof}
The two inscribed caps touch at the midpoint $P$ of
the arc between the centers $c_i$ and $c_j$. Write an edge normal of polygon $i$ as $n=s\,c_i+t\,e$, with $s=\sin r$,
$t=\cos r$, and $-e$ the unit tangent at $c_i$ toward that edge's midpoint, and let $u$ be the unit tangent at $c_i$
toward $c_j$, so $c_j=\cos2r\,c_i+\sin2r\,u$. Then $n\cdot(c_i+c_j)=2st^2(1+e\cdot u)\ge0$, with equality only for
$e=-u$. If no edge midpoint lies in the direction $u$, then $P$ lies in the open polygon $i$, and so do nearby
points of the open cap about $c_j$, which lie in the open polygon $j$. This contradicts disjointness.
\end{proof}

For a $d$-gon with $d$ even, the tangents toward the two neighbors are opposite, so by Lemma~\ref{lem:tangency} the
spin of each $d$-gon is fixed up to a rotation by a multiple of $2\pi/d$, that is, up to a symmetry of the $d$-gon.

\subsection{Three odd-sided polygons}\label{sec:odd}
\begin{theorem}\label{thm:three-odd}
Each polygon in a maximal packing of three $d$-sided regular spherical polygons with $d$ odd lies in a $(2\pi/3)$-lune. The area of each maximal $d$-gon is $\pi$ and the three polygons realize one of two maximal configurations.
\end{theorem}
The proof, given after Lemma~\ref{lem:lune-area} below, uses spherical polar sets.

\noindent{\bf Definition.}
For a subset $S \subset S^2$ of the sphere, the {\em spherical polar set  $S^\ast$} is defined to be
\[
S^\ast=\{u\in S^2:u\cdot x\ge0 \mbox{ for every } x\in S\}.
\]
Thus \(u\in S^\ast\) means that the hemisphere
\[
H(u)=\{x\in S^2:u\cdot x\ge0\}
\]
contains \(S\).

The edges of a regular spherical polygon $P$ correspond to vertices in \(P^\ast\), and if
a vertex of $P$ has an interior angle of $\alpha$ then it gives rise to an edge in \(P^\ast\) whose length is equal to the exterior angle $\pi-\alpha$. 
So a regular polygon \(P\) with interior angle \(\alpha\) has a polar set that is also a regular polygon, and with side length $\ell=\pi-\alpha$.

\begin{lemma}\label{lem:polar-lune} Three non-overlapping congruent convex polygons have polar sets of diameter greater or equal to $\pi/3$. If equality occurs then the sphere is divided into three spherical lunes subtending an angle of $2\pi/3$ with each lune containing one of the three polygons.
\end{lemma}
\begin{proof}
Suppose $P_1,P_2,P_3$ are congruent polygons with disjoint interiors and that their polar sets, which are also congruent, have diameter smaller or equal to $\pi/3$.  Since they are convex, each pair $P_i,P_j$ of distinct polygons can be separated by a great circle $C_{i,j}$, with $P_i$ lying in one hemisphere bounded by $C_{i,j}$ and $P_j$ in the opposite hemisphere. Note that $C_{i,j}$ can meet $P_i$ and $P_j$ along their boundary. Thus we have three great circles $C_{i,j}$ separating the three polygons pairwise. Take $u_{i,j}$ to be the center point of the hemisphere bounded by $C_{i,j}$ and containing $P_i$.  Then  $u_{i,j} \in {P_i}^\ast$ and $  u_{j,i}=-u_{i,j}$ lies at the center of the hemisphere containing $P_j$ and thus $-u_{i,j} \in {P_j}^\ast$. 

We now consider the three points  $u_{1,2}, u_{2,3}, u_{3,1}$.  Since $u_{2,3}$ and $u_{2,1}$ both lie in ${P_2}^\ast$ we have that $d(u_{2,3}, u_{2,1}) \le \pi/3 $. Then by the triangle inequality, 
$$
\pi =d( u_{1,2}, u_{2,1}) \le d(u_{1,2}, u_{2,3}) + d( u_{2,3},u_{2,1})   \le   d(u_{1,2}, u_{2,3})+\pi/3
$$ 
so that 
$$d(u_{1,2}, u_{2,3}) \ge 2\pi/3.$$

Similarly we have that 
$$d(u_{2,3}, u_{3,1})\ge 2\pi/3$$
and
$$d(u_{3,1}, u_{1,2}) \ge 2\pi/3.$$
The three distances therefore add up to at least $2\pi$. The perimeter of a spherical triangle is at most $2\pi$, with equality only when its three vertices lie on a great circle. So each distance is equal to $2\pi/3$ and the three points are equally spaced along a great circle. In particular the diameter of the polar sets cannot be smaller than $\pi/3$, since then each of the three distances would exceed $2\pi/3$.

It remains to describe the equality case. The polygon $P_1$ lies in the hemispheres centered at $u_{1,2}$ and at $u_{1,3}=-u_{3,1}$. These centers are $\pi/3$ apart, so $P_1$ lies in the lune $L_1=\{x\in S^2: u_{1,2}\cdot x\ge0,\ u_{3,1}\cdot x\le0\}$, of angle $2\pi/3$. Define $L_2$ and $L_3$ by cyclically permuting the indices, so that $P_i\subset L_i$. Since $u_{1,2},u_{2,3},u_{3,1}$ are equally spaced on a great circle, their sum is zero, and so the three numbers $u_{1,2}\cdot x$, $u_{2,3}\cdot x$, $u_{3,1}\cdot x$ sum to zero for every $x\in S^2$. It follows that the lunes $L_1,L_2,L_3$ cover the sphere and have disjoint interiors. Each is bounded by semicircles of two of the circles $C_{i,j}$. 
\end{proof}

It remains to find the regular $d$-sided polygons $P$ in a $2\pi/3$-lune that have maximal area.
\begin{lemma}\label{lem:lune-area}
Let $L$ be a lune of angle \(2\pi/3\) on the unit sphere, and let \(d\ge3\) be odd. Every convex regular spherical \(d\)-gon \(P\subset L\) satisfies
\[
\operatorname{area}(P)\le\pi.
\]
Equality holds for exactly two configurations, interchanged by reflection in the great circle equidistant from the two vertices of \(L\).
\end{lemma}

\begin{proof}
Let \(a,b\) be the inward unit normals to the bounding great circles of \(L\). Thus
\[
a\cdot b=\cos(\pi/3)=\tfrac12.
\]
Consider the spherical polar polygon
$$
{P}^\ast =  \{u\in S^2:u\cdot x \ge0\text{ for every }x\in P\}.
$$
Its vertices \(u_1,\ldots,u_d\) are the inward unit normals to the sides of \(P\). In particular \(a,b\in {P}^\ast\), since the corresponding hemispheres contain \(P\).

Let \(\alpha\) be the interior angle of \(P\). The polygon $P^\ast$ is regular, with spherical side length \(\ell=\pi-\alpha\). Then spherical geometry gives that 
\[
\operatorname{area}(P)
=d\alpha-(d-2)\pi
=2\pi-d\ell.
\]
We will show that \(\ell \ge \pi/d \), implying that  
$
\operatorname{area}(P)
\le  \pi.
$

The vertices of \({P}^\ast \) lie in a Euclidean plane in which they form a  regular Euclidean \(d\)-gon. The longest diagonal of a $d$-gon in a Euclidean plane for odd $d$ has length
\[
D=\frac{\sin(\ell/2)}{\sin(\pi/(2d))}.
\]
If \(\ell<\pi/d\), then \(D<1\), so \(u_i\cdot u_j>1/2\) for every pair of vertices. Every point of \( {P}^\ast \) is, up to scaling, a convex combination of its vertices. If \(x=\sum_i\lambda_iu_i\) and \(y=\sum_j\mu_ju_j\) are convex combinations, then \(x\cdot y=\sum_{i,j}\lambda_i\mu_j\,u_i\cdot u_j>1/2\) and \(|x|,|y|\le1\), so \(\frac{x}{|x|}\cdot\frac{y}{|y|}\ge x\cdot y>\frac12\). Thus any two points of \({P}^\ast\) have inner product greater than \(1/2\). This contradicts \(a\cdot b=1/2\). Hence \(\operatorname{area}(P)\le\pi\).

When equality holds we have \(\ell=\pi/d\) and \(D=1\), so all \(u_i\cdot u_j\ge1/2\). If the normalized combinations \(x/|x|\), \(y/|y|\) have inner product \(1/2\), then \(\frac12\ge x\cdot y\ge\frac12\) and \(|x||y|=1\), so \(|x|=|y|=1\). By strict convexity of the ball, each of \(x,y\) is then a single vertex, and the two vertices have inner product \(1/2\). So two points of \({P}^\ast\) have scalar product \(1/2\) only if both are endpoints of a longest diagonal. In particular, \(a,b\) are endpoints of a longest diagonal of \(P^\ast\).

The Euclidean circumradius of \({P}^\ast\) is strictly larger than half this diagonal, and is equal to
\[
\frac{1}{2\cos(\pi/(2d))}>\frac12.
\]
There are exactly two circles of this radius on \(S^2\) passing through \(a,b\). They are exchanged by reflection in the plane spanned by \(a,b\). On each circle, \(a,b\) determine a unique regular \(d\)-gon with \(ab\) a longest diagonal. The spherical polar of either of these two polygons lies in \(L\) and has area \(\pi\). These give the two possible maximal configurations.
\end{proof}

\paragraph{Why the area is $\pi$.}
There is a short way to see the value $\pi$ once one knows, from the equality case in the proof of
Lemma~\ref{lem:lune-area}, that the normals $a,b$ of the two walls of the lune are the ends of a longest diagonal of
$P^\ast$, so that two sides of the largest $P$ lie on the walls. (A smaller $d$-gon in $L$ need not touch them.) Let
$O$ be the center of the sphere, $V$ a vertex of $P^\ast$, and $E_1E_2$ the side of $P^\ast$ opposite $V$, which
exists since $d$ is odd. The chords $VE_1$ and $VE_2$ are longest diagonals, so each subtends the angle $\pi/3$ at $O$
and has length $1$. Hence the Euclidean triangles $VE_1E_2$ and $OE_1E_2$ are congruent. The angle of the first at $V$
is inscribed in the circle through the vertices of $P^\ast$ and cuts off the arc $E_1E_2$, which is $1/d$ of that
circle, so it equals $\pi/d$. Therefore $\angle E_1OE_2=\pi/d$. This is the side length $\ell$ of $P^\ast$, and so
$\operatorname{area}(P)=2\pi-d\ell=\pi$.

\paragraph{The maximal circumradius.}
Write $m=\lfloor d/2\rfloor$. For even $d$ the maximal $d$-gon has inradius $r=60\dg$ (proof of
Theorem~\ref{thm:three-even}). For odd $d$ it has area $\pi$, so $\theta=\pi-\pi/d$, and the relation
$\cos\frac\theta2=\sin\frac\pi d\cos r$ of Section~\ref{sec:defs} gives $\cos r=1/(2\cos\frac{\pi}{2d})$, that is,
$\tan^2r=1+2\cos\frac\pi d<3$. Since $\tan R=\tan r/\cos\frac\pi d$, in both cases the maximal circumradius is given
by
\begin{equation}\label{eq:Rstar3}
\tan R^*_d(3)=\frac{\sqrt{1-2\cos\bigl(2\pi m/d\bigr)}}{\cos(\pi/d)}
=\begin{cases}
\sqrt3/\cos(\pi/d), & d\text{ even},\\[2pt]
\sqrt{1+2\cos(\pi/d)}\,/\cos(\pi/d), & d\text{ odd},
\end{cases}
\end{equation}
and the inradius is exactly $60\dg$ for even $d$ and less than $60\dg$ for odd $d$.

\paragraph{The lune packings.}
Divide the sphere into three $120\dg$ lunes by three meridians through poles $\pm W$, as in
Lemma~\ref{lem:polar-lune}. For odd $d$, by the proof of Lemma~\ref{lem:lune-area}, a maximal $d$-gon in such a
lune has two edge normals at the ends of a longest diagonal of its polar set, so after a cyclic relabeling its edges
$0$ and $m$ lie on the two boundary meridians. These two edges are not parallel, and the $d$-gon can sit in either
corner of its lune, the one near $W$ or the one near $-W$. Let $A$ be the packing with all three $d$-gons in the same
corner, and $B$ the packing with one of them flipped to the other corner. For even $d$ the maximal packing of
Theorem~\ref{thm:three-even} has the same description: each $d$-gon has its opposite edges $0$ and $m$ on the
boundary meridians of its lune, its center is on the equator, and the two corners give the same $d$-gon. We again
call it $A$. It is a \emph{prism}, with the three centers $120\dg$ apart on the great circle normal to $W$.
The center of a $d$-gon in a corner is at distance $r$ from both boundary meridians, so its height $\pm z$ along $W$
satisfies $z^2=1-\tfrac43\sin^2r$. Thus $z=0$ for even $d$ and $z\ne0$ for odd $d$. In $A$ every pair of centers has
inner product $(3z^2-1)/2$, while in $B$ the two pairs that involve the flipped $d$-gon have inner product
$-(1+z^2)/2$.

\begin{proof}[Proof of Theorem~\ref{thm:three-odd}]
By Lemma~\ref{lem:lune-area}, three $d$-gons of area $\pi$, one in each lune of a division of the sphere into three
$2\pi/3$-lunes, form a packing. Conversely, let $P_1,P_2,P_3$ be a packing whose $d$-gons have area at least $\pi$.
As in the proof of Lemma~\ref{lem:lune-area}, the area is $2\pi-d\ell$, so $\ell\le\pi/d$ and the longest diagonal
of ${P_i}^\ast$ has Euclidean length $D\le1$. The diameter of the convex polygon ${P_i}^\ast$ is attained at two
vertices, so it is at most $\pi/3$. By Lemma~\ref{lem:polar-lune} equality holds and each $P_i$ lies in one of three
$2\pi/3$-lunes, and by Lemma~\ref{lem:lune-area} each $P_i$ has area $\pi$ and is one of the two extremal $d$-gons in
its lune. Of the $2^3$ choices, a rotation by $2\pi/3$ about the common axis of the lunes and the half-turns about the
axes through the middles of the lunes reduce them to two: all three $d$-gons in the same position, or one of them
reflected, that is, the lune packings $A$ and $B$. These two are not congruent: an isometry, together with a
relabeling, preserves the set of inner products of pairs of centers, and $(3z^2-1)/2\ne-(1+z^2)/2$ because
$z\ne0$.
\end{proof}

Theorems~\ref{thm:three-even} and~\ref{thm:three-odd}, with the value \eqref{eq:Rstar3}, are also Lean theorems
for every $d\ge3$. The formal statement and its proof, which is the argument above in an inner-product form, are
described in \cite{ManNGonLean}. Section~\ref{sec:three-small} gives explicit coordinates and values for triangles,
squares, and pentagons.

\subsection{Three triangles, squares, and pentagons}\label{sec:three-small}

For small $d$, Theorems~\ref{thm:three-even} and~\ref{thm:three-odd} and \eqref{eq:Rstar3} specialize as follows. The center inner products are those of the lune packings $A$ and $B$.
\begin{center}
\small
\begin{tabular}{@{}c l c l@{}}
\toprule
$d$ & $R^*_d(3)$ & maximal packings & center inner products ($A$; $B$) \\
\midrule
$3$ & $\arctan2\sqrt2=\arccos(1/3)\approx70.5288\dg$ & two ($A$, $B$) & $-1/3$; $-5/9$ \\
$4$ & $\arctan\sqrt6=\arccos(1/\sqrt7)\approx67.7923\dg$ & one (prism) & $-1/2$ \\
$5$ & $\arctan2\approx63.4349\dg$ & two ($A$, $B$) & $-\sqrt5/5$; $\sqrt5/15-2/3$ \\
$6$ & $\arctan2\approx63.4349\dg$ & one (prism) & $-1/2$ \\
\bottomrule
\end{tabular}
\end{center}
For $d=6$, $R^*_6(3)=R^*_5(3)$: three hexagons of the same circumradius as the maximal pentagons fit, with inradius
exactly $60\dg$. As $d\to\infty$, $R^*_d(3)\to\arctan\sqrt3=60\dg$, the Tammes radius for three caps. We now give
the explicit packings for triangles, squares, and pentagons. Each of these three cases also has its own Lean proof,
with explicit coordinates. The Lean statements and declaration names are listed in \cite{ManNGonLean}.

\paragraph{Three triangles.}
The tetrahedral tiling gives a packing for $N=4$ at $120\dg$. Throwing away one triangle gives a packing for
$N=3$ with density $3/4$. The area bound only says $\theta^*(3)\le140\dg$, so it is not obvious that one
cannot do better with three triangles. By Theorem~\ref{thm:three-odd} one cannot, but the maximum is not unique:
there is one other packing with the same density $3/4$.
Let $P_\pm=(0,0,\pm1)$ be the poles and divide the sphere into three $120\dg$ \emph{lunes} (orange-slice
regions between two half great circles from pole to pole) bounded by the meridians at longitudes $-60\dg$,
$60\dg$, $180\dg$:
$L_0=[-60\dg,60\dg]$, $L_1=[60\dg,180\dg]$, $L_2=[-180\dg,-60\dg]$. Let
\[
B_0=\Bigl(\tfrac{\sqrt2}{3},-\tfrac{\sqrt6}{3},-\tfrac13\Bigr),\quad
B_1=\Bigl(\tfrac{\sqrt2}{3},\tfrac{\sqrt6}{3},-\tfrac13\Bigr),\quad
B_2=\Bigl(-\tfrac{2\sqrt2}{3},0,-\tfrac13\Bigr),
\]
which lie on the three meridians at height $z=-1/3$.

\begin{figure}[htbp]
\centering
\includegraphics[width=0.8\textwidth]{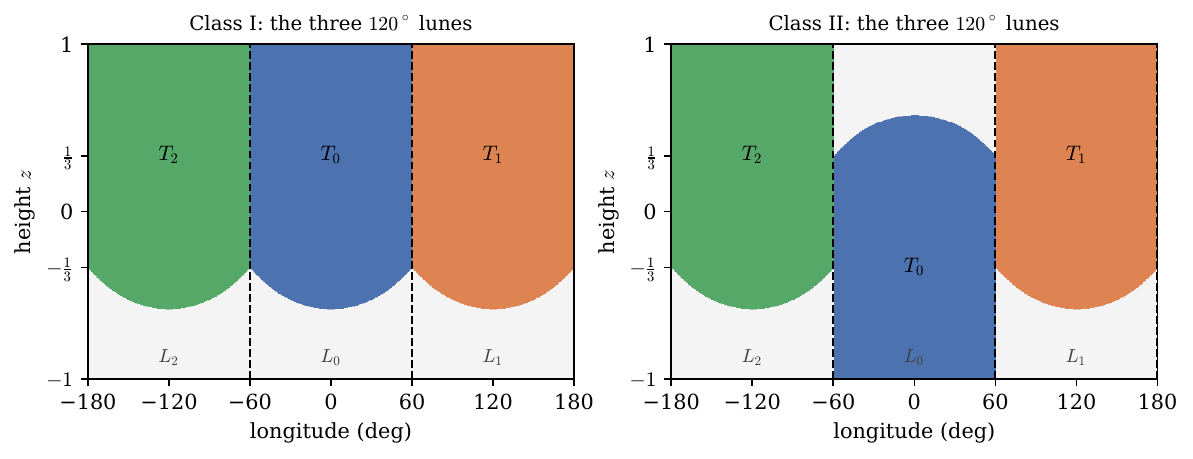}
\caption{The two maximal packings of three triangles on an equal-area map (longitude versus height $z$). Dashed
lines are the boundaries of the three $120\dg$ lunes. Each triangle fills the full width of its lune.}
\label{fig:lunes}
\end{figure}

\begin{definition}[The two maximal packings for $N=3$]\label{def:n3}
\begin{itemize}
\item \textbf{Class I} (tetrahedron minus one face): the triangles with vertices $T_0=P_+B_0B_1$,
$T_1=P_+B_1B_2$, and $T_2=P_+B_2B_0$.
All three share the North Pole as a vertex, neighboring triangles share a full edge, and the fourth face of the
tetrahedron, the cap below $z=-1/3$, is left empty.
\item \textbf{Class II} (one triangle flipped): keep $T_1$ and $T_2$, and replace $T_0$ by its mirror image in the
equator, $T_0^-=P_-B_1^-B_0^-$, where $B_i^-$ is $B_i$ with the sign of $z$ reversed. Now $T_0^-$ has its apex at the
South Pole and its other two vertices at height $z=+1/3$. It touches each of $T_1$, $T_2$ along a segment of a
meridian of length $\arccos(7/9)\approx38.94\dg$.
\end{itemize}
In both, each triangle has $\theta=120\dg$ and side $a=\arccos(-1/3)\approx109.47\dg$, and each triangle lies in
its own lune with two of its edges on the lune's boundary (Figures~\ref{example1} and~\ref{fig:lunes}). These are
the lune packings $A$ and $B$ of Section~\ref{sec:odd} for $d=3$.
\end{definition}

The two classes are genuinely different: in Class I there is a point (the pole) common to all three triangles,
and in Class II there is not. In each lune, the triangle may sit with its apex at $P_+$ or at $P_-$. Of the
$2^3=8$ choices, the two with all apexes at the same pole give Class I and the six mixed choices give Class II.

\begin{theorem}[$N=3$, Lean]\label{thm:n3}
Any packing of $3$ congruent equilateral triangles on $S^2$ has $\theta\le120\dg$, i.e., density at most $3/4$.
Equality holds if and only if there exist an orthogonal transformation of $S^2$ and a relabeling of the
triangles and their vertices that carry the packing to Class I or to Class II. Class I and Class II are not
orthogonal images of each other.
\end{theorem}

The proof uses the case $d=3$ of the polar-set bound of Section~\ref{sec:odd}, in the form: if $\theta\ge90\dg$ and two
unit vectors $n_1,n_2$ both lie in the dual cone $T^*$ of a triangle $T$, then $n_1\cdot n_2\ge-\cos\theta$, with
equality only when $n_1,n_2$ are the inward normals of two edges of $T$. An equivalent ``lune-width'' proof notes
that each triangle lies in a lune whose opening angle is at least $\theta$, while the three opening angles add up to
at most $360\dg$. One more fact from \cite{ManN234}, which is a non-Lean proof: Class I and
Class II cannot be deformed into each other through packings with $\theta$ close to $120\dg$. Any such deformation
must at some moment move one triangle across the equator, and that is only possible if
$\theta\le\theta_1\approx118.2606\dg$ (Section~\ref{sec:saddles}).

\paragraph{Three squares.}
For $d=4$ Theorem~\ref{thm:three-even} reads as follows, in the notation of \eqref{eq:sq} in Section~\ref{sec:defs}.

\begin{theorem}[$N=3$ squares]\label{thm:sq3}
Three congruent regular squares with pairwise disjoint interiors have inradius $r\le60\dg$, that is, $t^2\ge1/4$
with $t=\cos r$, hence $\cos^2R=t^2/(2-t^2)\ge1/7$, that is,
$R\le\arccos(1/\sqrt7)=\arctan\sqrt6\approx67.7923\dg$. The bound is attained by the \emph{right prism}: centers at
$c_k=(\cos\tfrac{2\pi k}{3},\sin\tfrac{2\pi k}{3},0)$, frames $\{\pm u_k,\pm e_3\}$ where $u_k$ is the eastward unit
tangent at $c_k$, and $s=\sqrt3/2$, $t=1/2$. Every packing attaining the bound is the image of the right prism under
an orthogonal transformation, after relabeling.
\end{theorem}

The bound is \eqref{eq:caps}, and the spin is fixed by Lemma~\ref{lem:tangency}: for square $i$ the unit tangents
toward its two neighbors are opposite, because $c_j+c_k=-c_i$, so one frame axis is the tangent to the great circle
through the centers and the other is $\pm e_3$. For the prism, adjacent squares are separated by the great circle
through the midpoint $P_{ij}=c_i+c_j$ of the arc between their centers and the poles: each edge with normal
$s\,c_i-t\,u$ lies on that meridian, and the neighboring square lies on the other side.

The prism has gaps: there is a hole around each pole, and the area bound for three squares is not sharp. On the
sphere, a turn of a prism square by an angle $\delta$ pushes the edge across the common tangent point by
$n(\delta)\cdot P=\sin r\cos r\,(1-\cos\delta)=\tfrac{\sqrt3}{4}(1-\cos\delta)$. The proof does not need this
expansion, only the strict inequality of Lemma~\ref{lem:tangency} at $P$.

\begin{figure}[htbp]
\centering
\includegraphics[width=0.36\textwidth]{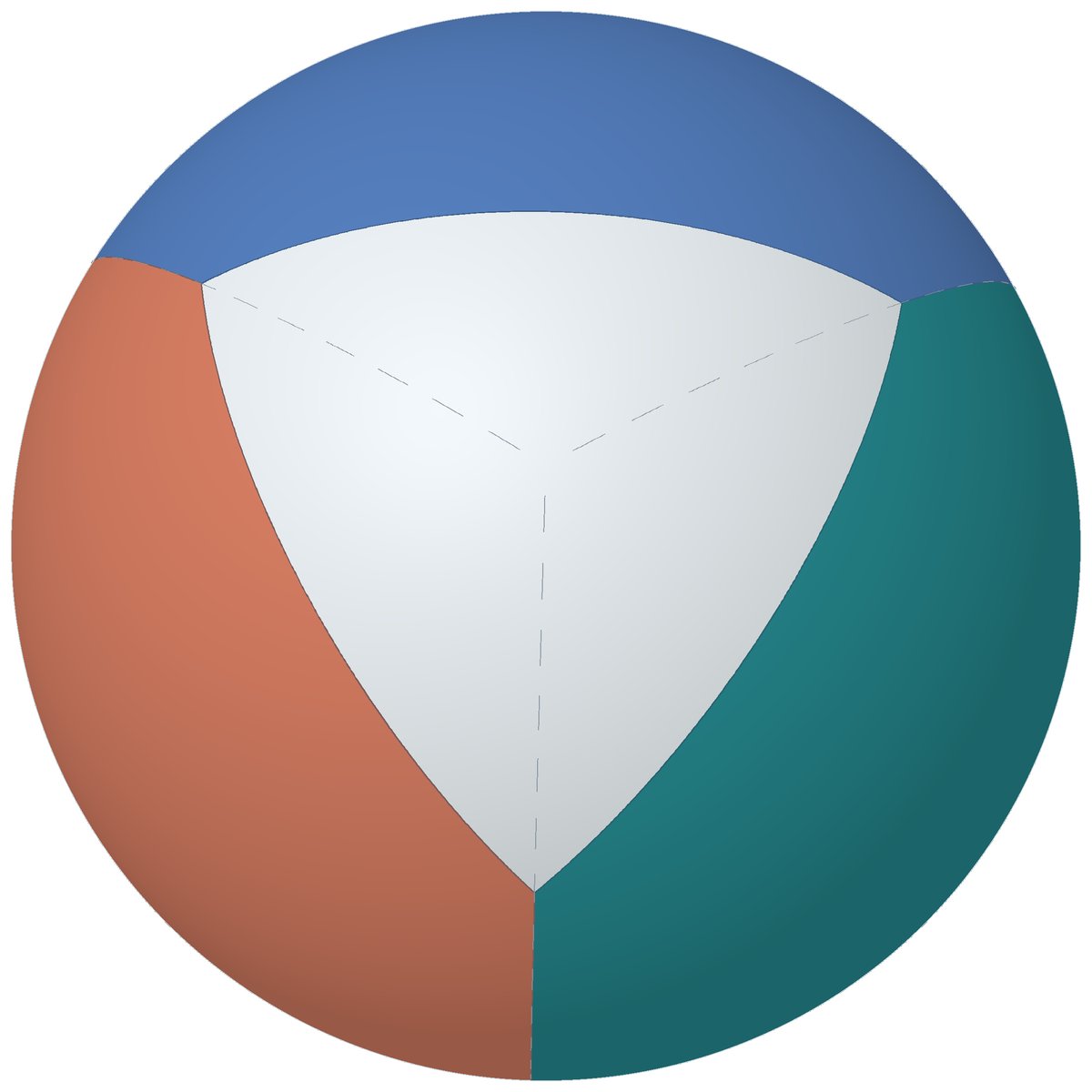}
\caption{The right prism: three squares at $\cos^2R=1/7$.}
\label{fig:sqn3}
\end{figure}

\paragraph{Three pentagons.}\label{sec:pent3}
The regular icosahedron plays for three pentagons the part that the regular tetrahedron plays for three
triangles, and once again the maximum is not unique.
Let $W=(0,0,1)$ and divide the sphere into three $120\dg$ lunes bounded by the meridians at longitudes $-60\dg$,
$60\dg$, $180\dg$: $L_k$ is the lune of longitudes $[120k\dg-60\dg,\,120k\dg+60\dg]$ for $k=0,1,2$. Put
\[
h_0=\sqrt{\tfrac{5-2\sqrt5}{15}}\approx0.1876,\qquad h_1=\sqrt{\tfrac{5+2\sqrt5}{15}}\approx0.7947,
\]
and let $c_k^\pm$ be the point of longitude $120k\dg$ at height $z=\pm h_0$. Let $P_k^+$ be the regular pentagon of
circumradius $\arctan2$ with center $c_k^+$ and one vertex on the meridian of $c_k^+$ at height $-h_1$. Its other
four vertices lie on the two meridians bounding $L_k$, at heights $h_1$ and $-h_0$ on each, so $P_k^+$ lies in $L_k$
with an edge on each boundary meridian of the lune. Two non-adjacent edges of $P_k^+$ extended meet beyond the
edge between them, at $W$. We say $P_k^+$ sits in the \emph{northern corner} of its lune. Let $P_k^-$ be the mirror
image of $P_k^+$ in the equator, which sits in the southern corner. The heights come from the position of the
center: it is at spherical distance $r$ from both boundary meridians of $L_k$, so it lies on the central meridian
at a latitude $\lambda$ with $\sin r=\sin60\dg\cos\lambda$, and $\sin^2r=\varphi^2/(1+\varphi^2)=(5+\sqrt5)/10$
gives $\cos^2\lambda=\frac43\sin^2r=1-h_0^2$.

\begin{figure}[htbp]
\centering
\includegraphics[width=0.8\textwidth]{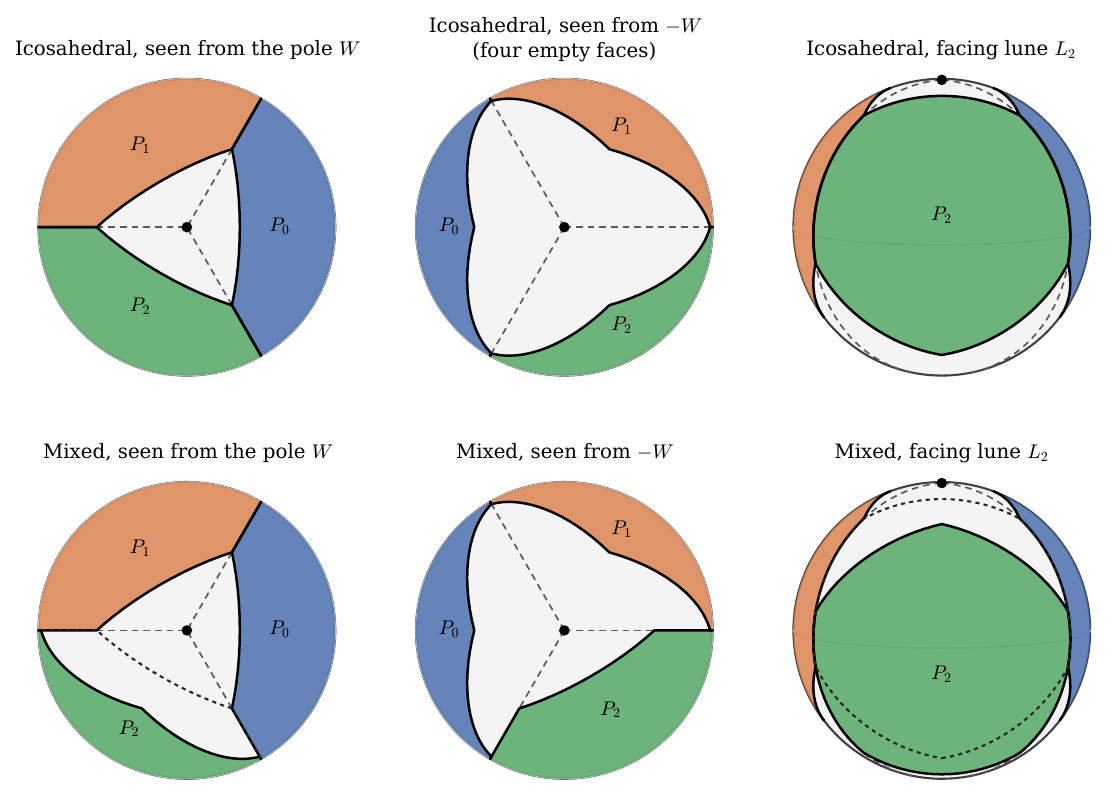}
\caption{The two maximal packings of three pentagons at $R=\arctan2$, in the lune frame. Dashed lines are the
three boundary meridians and the dot is the pole $W$ or $-W$. Top: the icosahedral packing, three vertex figures
of the regular icosahedron. The empty face around $W$ is the curved triangle in the middle of the first view.
Bottom: the mixed packing, with $P_2$ flipped to the southern corner of its lune. The dotted outline is where $P_2$
sits in the icosahedral packing. Both packings are maximal, and every maximum is congruent to one of them
(Theorem~\ref{thm:pent3}, Lean).}
\label{fig:pent3}
\end{figure}

\begin{figure}[htbp]
\centering
\includegraphics[width=0.8\textwidth]{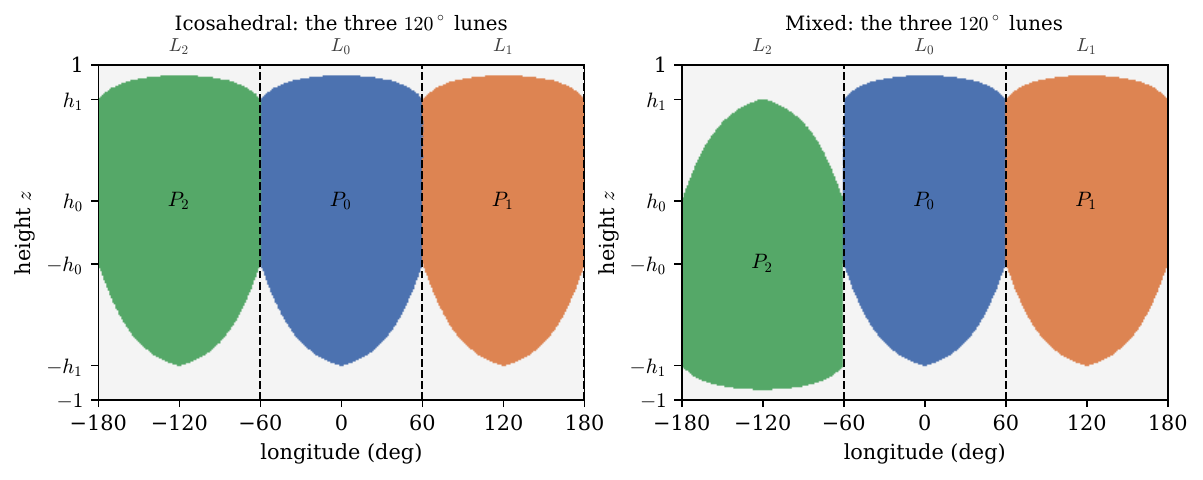}
\caption{The same packings on an equal-area map (longitude versus height $z$), with
$h_0=\sqrt{(5-2\sqrt5)/15}$ and $h_1=\sqrt{(5+2\sqrt5)/15}$. Dashed lines are the boundaries of the three $120\dg$
lunes. Each pentagon has an edge on both boundary meridians of its lune. Flipping $P_2$ to the southern corner turns
the full shared edges at longitudes $180\dg$ and $-60\dg$ into contacts along $|z|\le h_0$.}
\label{fig:pent3lunes}
\end{figure}

\begin{definition}[The two maximal packings of three pentagons]\label{def:pent3}
\begin{itemize}
\item The \textbf{icosahedral packing} is $P_0^+,P_1^+,P_2^+$. All three pentagons sit in the northern corners of
their lunes, and neighboring pentagons share a full edge along a boundary meridian.
\item The \textbf{mixed packing} (one pentagon flipped) is $P_0^+,P_1^+,P_2^-$. Now $P_0^+$ and $P_1^+$ still share
a full edge, while $P_2^-$ shares no vertex with the other two. It touches each of them along the segment
$|z|\le h_0$ of a meridian, of length $2\arcsin h_0\approx21.62\dg$.
\end{itemize}
In both, each pentagon has $R=\arctan2$, $r=\arctan\varphi$, $a=R$, $\theta=144\dg$, and area $\pi$, so the density
is $3/4$ (Figures~\ref{fig:pent3} and~\ref{fig:pent3lunes}). These are the packings $A$ and $B$ of
Section~\ref{sec:odd} for $d=5$.
\end{definition}

The first packing is the icosahedron minus five triangles. The twelve points of longitude $0\dg,120\dg,240\dg$ at
heights $h_0,-h_1$ and of longitude $60\dg,180\dg,300\dg$ at heights $h_1,-h_0$ are the vertices of a regular
icosahedron whose threefold axis is $W$. Its vertices $c_0^+,c_1^+,c_2^+$ are pairwise second neighbors, with
pairwise inner product $-\sqrt5/5$ (angle $\approx116.57\dg$). Since no two of them are adjacent, no face contains
two of them, and the five faces at each of them form a pentagonal pyramid, $15$ faces in all. The base of the
pyramid, projected to the sphere, is the pentagon $P_k^+$, the vertex figure at $c_k^+$. The three centers and the
nine distinct pentagon vertices are all twelve vertices of the icosahedron. The five faces that contain none of the
three centers are left empty: one face around $W$ and four faces around $-W$. Deleting these five faces from the
icosahedral tiling of the sphere by $20$ triangles leaves the three pyramids, that is, the three pentagons. The
second packing is obtained from the first by flipping one pentagon to the other corner of its lune, exactly as Class
II is obtained from Class I for triangles.

The two classes are not congruent, even allowing reflections. In the icosahedral packing all three pairs of centers
have inner product $-\sqrt5/5$. In the mixed packing $\langle c_0^+,c_1^+\rangle=-\sqrt5/5$, but each pair involving
$P_2^-$ has inner product
\[
\langle c_k^+,c_2^-\rangle=-\tfrac12\bigl(1-h_0^2\bigr)-h_0^2=\tfrac{\sqrt5}{15}-\tfrac23\approx-0.5176 .
\]
\begin{theorem}[$N=3$ pentagons, Lean]\label{thm:pent3}
Any packing of three congruent regular spherical pentagons on $S^2$ has circumradius $R\le\arctan2\approx63.4349\dg$,
i.e., density at most $3/4$. The bound is attained, and every packing with $R=\arctan2$ is carried, by a rotation in
$SO(3)$ after relabeling the three pentagons and cyclically relabeling the vertices of each, to the icosahedral
packing or to the mixed packing. These two packings are not congruent.
\end{theorem}

Theorem~\ref{thm:pent3} is the case $d=5$ of Theorem~\ref{thm:three-odd}. Its separate Lean proof, with the
icosahedral and mixed packings given by explicit frames, is described in \cite{ManNGonLean}.

For comparison, the area bound $3(5\theta-3\pi)\le4\pi$ gives only $\theta\le156\dg$ (the maximum has
$\theta=144\dg$), and the inscribed-cap bound with the Tammes radius $r_3=60\dg$ gives only
$\tan R\le\sqrt3\,(\sqrt5-1)$, that is, $R\le64.96\dg$. Neither is sharp. The table of
\cite{OSV2026} lists a packing of three pentagons of radius $1.107148$ radians, which is $\arctan2$ to six
decimals, and marks it as having the largest possible number of pentagons of that radius. That is a bound on the
number of pentagons of a given size. It does not bound the radius of three pentagons.

\section{Tilings are maximal packings}\label{sec:tilings}

Since no packing has density greater than $1$, a tiling by $N$ congruent pieces is a maximal packing: the area
bound is attained. This gives maximality for $N=4,8,20$ triangles, $N=6$ squares, and $N=12$ pentagons. Uniqueness is less obvious
and fails for the octahedron.

\begin{figure}[htbp]
\centering
\includegraphics[width=\textwidth]{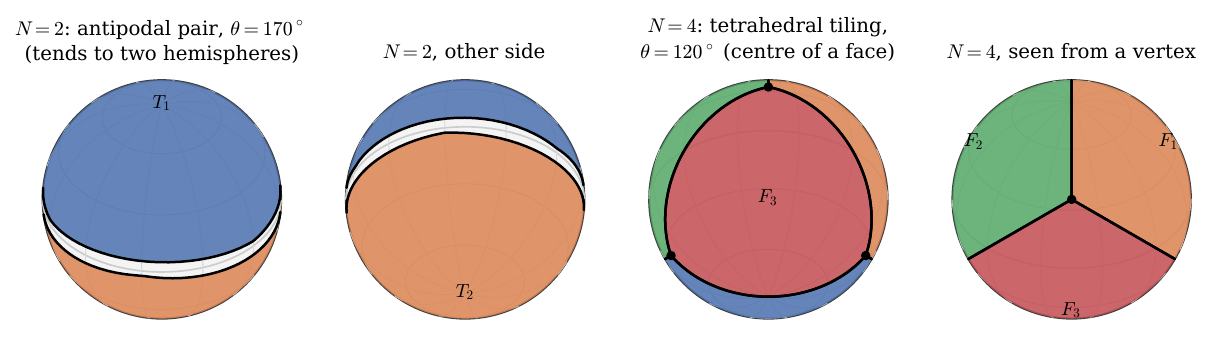}
\caption{Left: the degenerate case $N=2$, two antipodal triangles with $\theta=170\dg$. As $\theta\to180\dg$
they fill two hemispheres. Right: the tetrahedral tiling ($N=4$, $\theta=120\dg$), seen from the center of a face and from a vertex.}
\label{fig:n2n4}
\end{figure}

\paragraph{Triangles, $N=4$, $8$, $20$.}
The regular tetrahedron, octahedron, and icosahedron give tilings of $S^2$ by $4$, $8$, and $20$ equilateral
triangles with $\theta=120\dg$, $90\dg$, and $72\dg$ (three, four, and five triangles around each vertex). See Figures~\ref{fig:n2n4} and~\ref{fig:n78}.
Since these packings have density $1$, the area bound \eqref{eq:area} is attained and they are maximal:
$\theta^*(4)=120\dg$, $\theta^*(8)=90\dg$, $\theta^*(20)=72\dg$. For $N=4$ the tiling is the unique maximum, since a tiling by four triangles with $\theta=120\dg$ must have three
triangles at each vertex. In Lean, the bound is \code{n4\_packing\_cos\_edge\_ge} (via \code{n3\_n4\_sharp\_bound}),
and uniqueness of the vertex set up to an orthogonal transformation is \code{n4\_uniqueness}. The Lean bound
restricts a four-triangle packing to three triangles and does not use Girard's theorem.
The case $N=20$ is classical. Its bound is now also a Lean theorem, \code{s2\_ico\_bound}, proved by the volume argument of Section~\ref{sec:rp2}. Uniqueness has a short proof, which is not formalized.

\begin{theorem}[$N=20$ triangles]\label{thm:n20}
Every packing of twenty congruent equilateral spherical triangles with $\theta=72\dg$ is the regular icosahedron, up
to rotation.
\end{theorem}

\begin{proof}
Each triangle has area $3\theta-\pi=\pi/5$, so the twenty triangles have total area $4\pi$. The complement of the
union of the closed triangles is open and has measure zero, so it is empty: the packing is a tiling. Let $v$ be a
vertex of a triangle $T$. Every other triangle that contains $v$ has $v$ either as a vertex, where it fills an angle
of $72\dg$ near $v$, or in the interior of an edge, where it fills $180\dg$; $v$ is in no open triangle. Since the
triangles cover a neighborhood of $v$ without overlap, $360\dg=72\dg\,a+180\dg\,b$ with $a\ge1$ (counting $T$). If
$b=1$, the remaining $180\dg$ would be a multiple of $72\dg$. If $b=2$, nothing is left for $T$. So $b=0$ and $a=5$: no
vertex lies in the interior of an edge. Two triangles that share a segment of an edge then share the whole edge, since
the edges have equal length and neither contains a vertex of the other in its interior. So the tiling is edge-to-edge,
and the triangle across an edge of $T$ is the mirror image of $T$ in that edge. The icosahedral tiling that contains
$T$ obeys the same rule, and every triangle is reached from $T$ by crossing edges, so the two tilings agree.
\end{proof}

\paragraph{The octahedron is not unique.}
For $N=8$ the octahedron is maximal but \emph{not} the unique maximum: keep the four triangles of the northern
hemisphere and rotate the four southern ones by any angle about the polar axis. Each hemisphere is still tiled,
so this is again a packing with $\theta=90\dg$, and for a generic angle it is not congruent to the octahedron.
The reason is that the equator of the octahedron is a union of four edges, so the two hemispheres can slide
along it. Lean proves more: every maximal packing of eight triangles is of this form.

\begin{theorem}[$N=8$, Lean]\label{thm:n8}
Any packing of eight congruent equilateral spherical triangles has edge cosine at least $0$ (so $\theta\le90\dg$),
and the coordinate octants attain equality. Every packing attaining equality is a twisted octahedron: after an
orthogonal transformation, the four upper triangles are the coordinate octants in $x_3\ge0$, and the four lower
triangles are the octants in $x_3\le0$ rotated about the $x_3$-axis by some angle. The packing is the regular
octahedron exactly when it is corner-to-corner.
\end{theorem}

The Lean names are \code{N8.n8\_sharp\_bound}, \code{N8.n8\_not\_unique}, \code{N8.n8\_classification}, and
\code{N8.n8\_corner\_to\_corner\_octahedron}.

\paragraph{Squares, $N=6$: the cube is unique.}
Unlike the octahedron, the cube has no great circle made of edges: the plane through the origin and a cube edge
also cuts two opposite faces along a diagonal. So there is no twist, and indeed the cube is the only maximum.

\begin{theorem}[$N=6$ squares, Lean]\label{thm:sq6}
Six congruent regular squares with pairwise disjoint interiors satisfy $t^2\ge1/2$, hence $\cos^2R\ge1/3$, that is
$R\le\arccos(1/\sqrt3)$. The bound is attained by the six faces of the cube, with $s=t=\sqrt2/2$ and centers
$\pm e_i$. Every packing at $\cos^2R=1/3$ is the cube written in some orthonormal frame, and any two such packings
differ by a rotation and a relabeling of the six squares.
\end{theorem}

\begin{proof}[Outline of the proof]
Disjoint squares have centers at least $2r$ apart, so $c_i\cdot c_j\le\cos 2r=2t^2-1$. Six unit vectors in
$\mathbb{R}^3$ cannot have pairwise negative inner products (\code{no\_six\_pairwise\_neg}), so $2t^2-1\ge0$. This is
\code{n6\_squares\_bound}, and \code{n6\_squares\_attained} checks the cube. At equality, $s=t=\sqrt2/2$
(\code{SquaresN6.st\_eq}) and all $c_i\cdot c_j\le0$. Then the centers are $\pm u_1,\pm u_2,\pm u_3$ for an orthonormal
basis (\code{six\_frame}): project the other five centers onto the plane perpendicular to $c_1$. The projections are
pairwise non-acute, five nonzero vectors in a plane cannot be pairwise non-acute (\code{planar\_five}), so exactly
one center is $-c_1$ and the other four project to a cross, and in fact are that cross. Next, each frame is forced
(\code{spin\_forced}): if a neighbor $f\perp c$ is not along a frame axis, the point $c+\lambda f$ for a suitable
$\lambda>1$ lies in both open squares. Hence each square is a cube face in the frame $(u_1,u_2,u_3)$
(\code{interior\_eq\_cubeFace}, \code{n6\_squares\_cube}). Finally, the linear map sending one such frame to another
is orthogonal and carries squares to squares (\code{n6\_squares\_unique}). If its determinant is $-1$, replacing
$b_3$ by $-b_3$ gives a rotation with the same set of faces. That last sign flip is a one-line proof, not a
separate Lean declaration.
\end{proof}

\begin{figure}[htbp]
\centering
\includegraphics[width=0.36\textwidth]{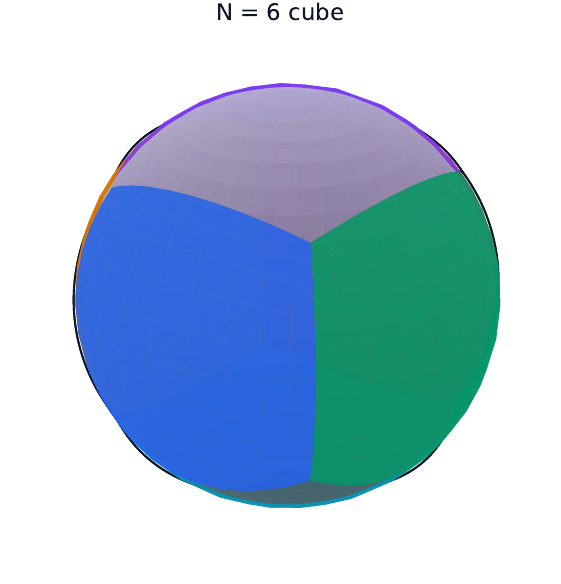}
\caption{The six faces of the cube, $\cos^2R=1/3$. The bound, the packing, and uniqueness up to rotation are Lean
theorems.}
\label{fig:sqn6}
\end{figure}

\paragraph{Pentagons, $N=12$: the dodecahedron.}
The regular dodecahedron tiles the sphere by twelve regular pentagons, three at each vertex, so $\theta=120\dg$.
Each face has area $5\cdot\frac{2\pi}{3}-3\pi=\frac{\pi}{3}$, the twelve faces have area $4\pi$, and the area bound is
attained. By \eqref{eq:pent}, or by the spherical law of cosines $\cos a=\cos^2R+\sin^2R\cos72\dg$, the face has
$\cos a=\sqrt5/3$ ($a\approx41.8103\dg$), $\cos^2R=(5+2\sqrt5)/15$, and
\[
R^*_5(12)=\arctan\bigl(3-\sqrt5\bigr)\approx37.3774\dg .
\]
The maximum is unique. In a tiling by pentagons with $\theta=120\dg$ a
vertex cannot lie in the interior of another tile's edge, because $180\dg$ is not a multiple of $120\dg$, so the
tiling is edge-to-edge with three tiles at each vertex, and it is the dodecahedron (compare the proof of
Theorem~\ref{thm:n20}). None of this is formalized here.

\section{Maximal packings with gaps}\label{sec:gaps}

A tiling is maximal for a trivial reason. When the maximal packing has gaps, the area bound is not sharp and a
different argument is needed. We saw this in packings of three polygons in Section~\ref{sec:three}.  We now look at packings with gaps when $N > 3$.

\subsection{Five squares and eleven pentagons: the Tammes bound is sharp}\label{sec:tammessharp}

For both five squares and 11 pentagons the inscribed-circle bound is attained by a Platonic tiling with one face removed. In both proofs
the last step is the tangency lemma, Lemma~\ref{lem:tangency}: \emph{if two of the
polygons have inradius $r$, disjoint interiors, and centers exactly $2r$ apart, then the arc from each center to
the other passes through the midpoint of an edge.}

\begin{theorem}[$N=5$ squares]\label{thm:sq5}
Five congruent regular squares with pairwise disjoint interiors satisfy $\cos^2R\ge1/3$, that is,
$R^*_4(5)=\arccos(1/\sqrt3)\approx54.7356\dg$, the same as for six squares. The bound is attained by five faces of the
cube, and every maximal packing is the cube minus one face, up to rotation.
\end{theorem}

In Lean (\code{lean/SphereTriangles/SquaresN5.lean}), \code{SquaresN5.no\_five\_pairwise\_neg} says that five unit
vectors in $\mathbb{R}^3$ cannot have all pairwise inner products negative, \code{n5\_squares\_bound} is the bound,
\code{n5\_squares\_attained} is the attainment by five faces of the cube of \code{n6\_squares\_attained}, and
\code{n5\_squares\_sharp} combines them. All four depend only on Lean's standard axioms (\code{propext},
\code{Classical.choice}, \code{Quot.sound}). Uniqueness is the argument below. It is not formalized.

\begin{proof}
\emph{Bound.} As in \eqref{eq:caps}, the centers satisfy $c_i\cdot c_j\le\cos2r=2t^2-1$. If
$t^2<1/2$, all ten inner products are negative, which is impossible for five vectors in $\mathbb{R}^3$. (Project
onto the orthogonal complement of $c_5$: the projections of $c_1,\dots,c_4$ still have pairwise negative inner
products, which is impossible for four vectors in a plane.) So $t^2\ge1/2$, and \eqref{eq:sq} gives
$\cos^2R=t^2/(1+s^2)\ge1/3$. This is the part of the Tammes theorem for $N=5$ \cite{SchutteWaerden} that we need.

\emph{Centers at equality.} Now $t^2=1/2$, $r=45\dg$, and $c_i\cdot c_j\le0$ for $i\ne j$. We claim that two of the
centers are antipodal and the other three are orthogonal to them. Let $w_1,\dots,w_4$ be the projections of
$c_1,\dots,c_4$ onto $c_5^\perp$, so that $c_i\cdot c_j=w_i\cdot w_j+\alpha_i\alpha_j$ with $\alpha_i=c_i\cdot c_5\le0$.
Then $w_i\cdot w_j\le-\alpha_i\alpha_j\le0$. If some $w_i=0$, then $c_i=-c_5$. Otherwise four nonzero vectors in a
plane are pairwise at least $90\dg$ apart, so they point along $e,f,-e,-f$ for an orthonormal pair $e,f$, say
$w_1,w_2$ along $\pm e$ and $w_3,w_4$ along $\pm f$. For a pair at exactly $90\dg$, $0\ge c_i\cdot c_j=\alpha_i\alpha_j\ge0$,
so $\alpha_1\alpha_3=\alpha_1\alpha_4=\alpha_2\alpha_3=\alpha_2\alpha_4=0$. Either $\alpha_3=\alpha_4=0$, and then
$c_4=-c_3$, or $\alpha_1=\alpha_2=0$, and then $c_2=-c_1$. Finally, if $c_k=-c_l$, every other center $c_m$ has
$c_m\cdot c_k\le0$ and $c_m\cdot c_l\le0$, so $c_m\perp c_k$. (Unlike the squares, the five Tammes points are not
unique: the three points on the equator may move, as long as they stay at least $90\dg$ apart.)

\emph{Frames.} Relabel so that $c_4=p$ and $c_5=-p$, with $c_1,c_2,c_3$ on the equator. Each $c_k$, $k\le3$, is at
distance $90\dg=2r$ from $p$, so by the tangency argument the direction from $p$ to $c_k$ is a frame axis of square
$4$. Hence $c_1,c_2,c_3$ are three of the four points $\pm e_1,\pm e_2$ for the frame $(e_1,e_2)$ of square $4$. Say
$c_1=e_1$, $c_2=e_2$, $c_3=-e_1$ after renaming and changing signs of the axes. The same argument at $-p$ shows that
the frame of square $5$ contains $\pm e_1$ and $\pm e_2$, so squares $4$ and $5$ are the faces of the cube with
centers $\pm p$. For $k\le3$, the direction from $c_k$ to $p$ is $p$ itself, so $\pm p$ is a frame axis of square $k$,
and the other axis is $\pm\,p\times c_k$. So square $k$ is the cube face with center $c_k$. Thus the packing is the cube
with the face centered at $-e_2$ removed.
\end{proof}

\begin{figure}[htbp]
\centering
\includegraphics[width=0.36\textwidth]{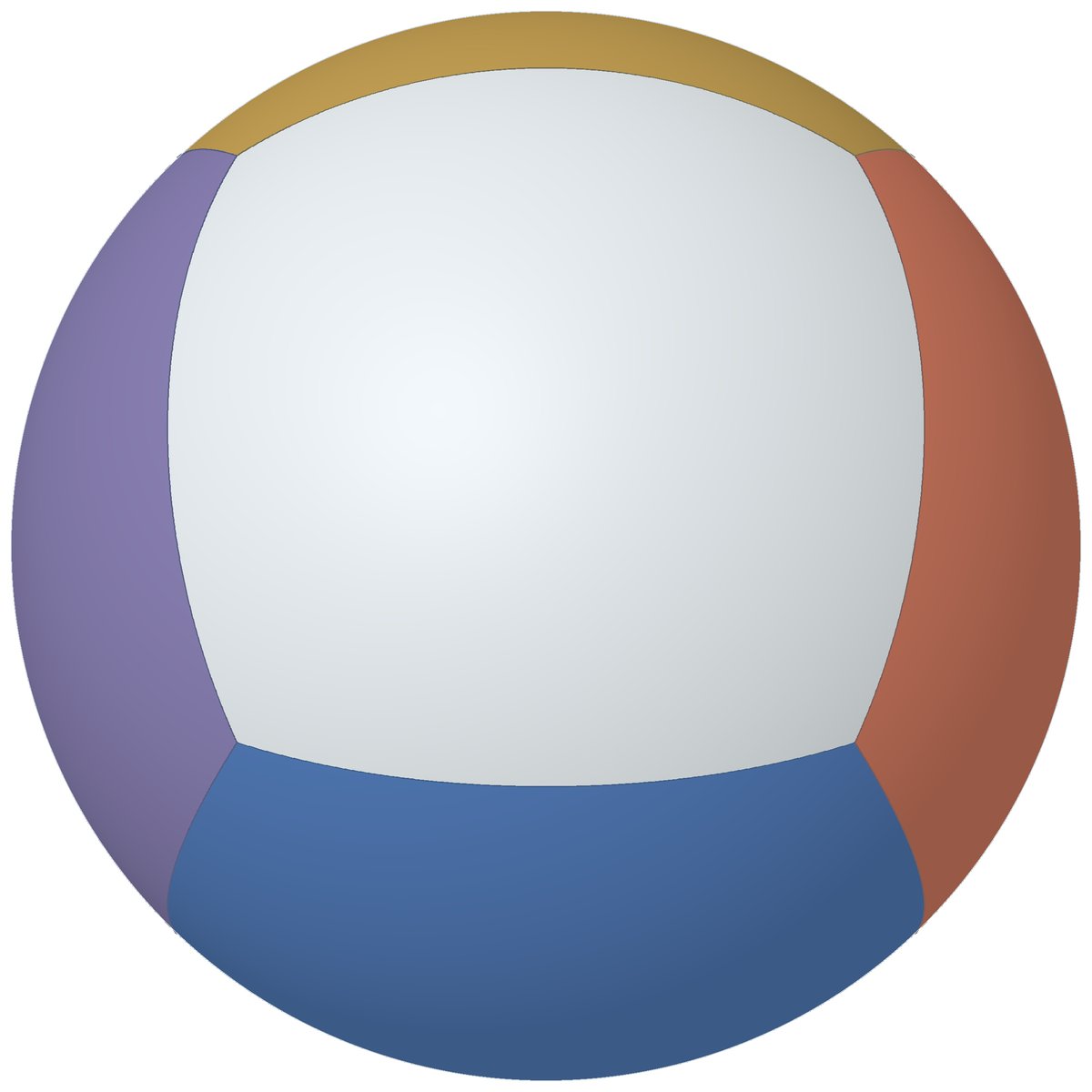}
\caption{Five faces of the cube, the maximal packing of five squares (Theorem~\ref{thm:sq5}). The white square is not part of the packing. The bound is a Lean
theorem. Uniqueness is proven, but not formalized.}
\label{fig:sqn5}
\end{figure}

\begin{theorem}[$N=11$ pentagons]\label{thm:pent11}
Eleven congruent regular pentagons with pairwise disjoint interiors have $R\le\arctan(3-\sqrt5)\approx37.3774\dg$,
so $R^*_5(11)=R^*_5(12)$. The bound is attained by eleven faces of the regular dodecahedron, and every maximal packing is
the dodecahedron minus one face, up to rotation.
\end{theorem}

This theorem rests on B\"or\"oczky's solution of the Tammes problem for $11$ points \cite{Boroczky11}, including its
uniqueness statement (as used in \cite{BHS}), which we have not formalized. Nothing in this theorem is a Lean
theorem. It proves the case $N=11$ of the Tarnai--G\'asp\'ar problem \cite{TarnaiGaspar}. We have not checked against
their figures that their arrangement for $N=11$ is this one.

\begin{proof}
The inscribed caps of radius $r$ form a packing of $11$ circles, so $2r$ is at most the maximal minimum distance
for $11$ points, which is $\arctan2$, the edge of the icosahedron \cite{Boroczky11}. By \eqref{eq:pent}, $R$ is
an increasing function of $r$, and $2r=\arctan2$ gives $\tan r=1/\varphi$ and $\tan R=\tan r/\cos(\pi/5)=3-\sqrt5$,
the face of the dodecahedron (Section~\ref{sec:tilings}). Its faces have disjoint interiors, so the bound is attained.
At equality, B\"or\"oczky's uniqueness theorem says that the centers are the vertices of a regular icosahedron
minus one vertex. Each center has at least four others at distance exactly $2r$, so by the tangency argument an edge
midpoint of each pentagon points to a neighboring center. A regular pentagon of given size is determined by its
center and the direction to one edge midpoint, and in the dodecahedron dual to this icosahedron the face centered
at $c_i$ has its edge midpoints pointing to the neighbors of $c_i$. So each pentagon is a face of that dodecahedron.
\end{proof}

\subsection{Nineteen triangles: the icosahedron minus a face is not maximal}\label{sec:n19}
The icosahedron packing of 20 triangles is maximal, and its bound is also a Lean theorem (\code{s2\_ico\_bound} and \code{s2\_ico\_packing}, Theorem~\ref{thm:rp2n10}). Removing one face might be thought to give a maximal 19-triangle packing, as removing a face from the tetrahedron, cube, octahedron, and dodecahedron gives a maximal packing. However, it is not.

The 19-triangle packing has  $\theta=72\dg$. Proving it is not maximal cannot be done with the area bound, as it gives $\theta^*(19)\le60\dg+240\dg/19\approx72.632\dg$. The inscribed-circle bound does not help either: at $\theta=72\dg$ the inscribed circles have diameter $2r\approx41.81\dg$, while $19$ points can be spread with minimum distance above $45\dg$. 

\begin{theorem}[$N=19$ triangles]\label{thm:n19}
\begin{enumerate}[label=(\alph*)]
\item There are $19$ congruent equilateral spherical triangles with pairwise disjoint interiors and edge cosine
$q=37618800/84254041<1/\sqrt5$, that is, with $\cos\theta=q/(1+q)=37618800/121872841$ and
$\theta\approx72.0207499065\dg>72\dg$.
\item There are $19$ congruent equilateral spherical triangles with pairwise disjoint interiors and an exact rational
edge cosine $q_{\mathrm{Feas}}$ with $0.4462<q_{\mathrm{Feas}}<0.4463$ and $q_{\mathrm{Feas}}<1/\sqrt5$, so
$\theta=\arccos\bigl(q_{\mathrm{Feas}}/(1+q_{\mathrm{Feas}})\bigr)>72\dg$. Numerically $\theta\approx72.02893773972\dg$.
\item The icosahedron minus a face is not locally maximal: for every $\varepsilon>0$ there are $19$ congruent
equilateral spherical triangles with pairwise disjoint interiors and edge cosine $q<1/\sqrt5$ (so $\theta>72\dg$)
whose vertices are within $\varepsilon$, in each coordinate, of the corresponding vertices of the icosahedron minus a
face.
\end{enumerate}
Hence $72.0289\dg<\theta^*(19)\le72.632\dg$ (the lower bound from (b), the upper bound from area), and the icosahedron minus a face is not a maximal packing of $19$ triangles.
\end{theorem}

The packing was found numerically, with $\theta \approx 72.0289377397\dg$. A floating-point
certificate (separating great circles with margin about $10^{-7}$) gives $\theta=72.0289294\dg$. It has a rotational
symmetry of order $3$, checked numerically to $10^{-14}$, with one triangle centered on the axis and the other $18$ in six orbits
of three. It has no mirror symmetry (Figure~\ref{fig:n19}). The exact rational packings of parts (a) and (b) are described in
Appendix~\ref{app:n19}. For the strict inequality $72.0289\dg<\theta$ in part (b), an interval evaluation shows
$\cos\theta(u^\star)<\cos72.0289\dg$, with $u^\star$ as below.

\begin{figure}[htbp]
\centering
\includegraphics[width=0.7\textwidth]{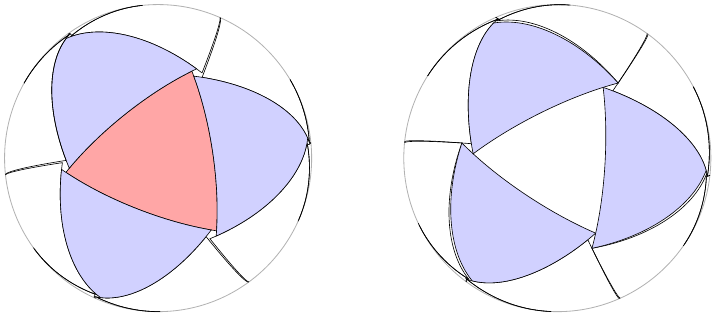}
\caption{The exact packing of $19$ triangles of Theorem~\ref{thm:n19}(b), $\theta\approx72.0289\dg$, in orthographic
projection along its threefold axis (left) and from the opposite side (right). The triangle on the axis is shaded
red. Triangles that cross the rim of a view are drawn as outlines only.}
\label{fig:n19}
\end{figure}

\paragraph{A strict local maximum.} Near the packing of part (b) we parametrize configurations by a shrink parameter
$u>-1/3$
(edge cosine $q(u)=(2u+3u^2)/(1+2u+3u^2)$, increasing in $u$, so increasing $u$ makes the triangles smaller) and Cayley
coordinates $w=(w_0,\dots,w_{18})$, $w_i\in\mathbb{R}^3$, that rotate the $19$ triangles independently. The \emph{collar}
\code{InNbhd} fixes the gauge $w_0=0$, which removes the rotation of the whole configuration, and requires
$\sum_i|w_i-\hat w_i|^2\le(1.5\cdot10^{-4}-10^{-40})^2$ around an explicit rational center $\hat w$. Let
$u_{\mathrm{Low}}=282855496711863651359103/10^{24}$ and let $u^\star=282855496711863651363865/10^{24}$ be the
$24$-digit ceiling of the size $u_{\mathrm{Feas}}$ of the packing of part (b), with $q(u_{\mathrm{Feas}})=q_{\mathrm{Feas}}$
and $0<u_{\mathrm{Feas}}-u_{\mathrm{Low}}<5\cdot10^{-21}$.

\begin{theorem}[$N=19$: strict local maximum in the collar]\label{thm:n19max}
There is a packing $(u_s,w_s)$ of $19$ congruent equilateral spherical triangles in the collar, with
$u_{\mathrm{Low}}\le u_s\le u^\star$, such that every packing $(u,w)$ in the collar has $u\ge u_s$, with equality only
if $w=w_s$. Equivalently, every packing of the collar with $w\ne w_s$ has $u>u_s$: up to rotation, $(u_s,w_s)$ is a
strict, isolated local maximum of $\theta$, and it is the unique maximizer of $\theta$ over the collar.
\end{theorem}

Every packing in the collar with $u\le u^\star$ lies within $1.2\cdot10^{-9}$ of $\hat w$ (step (1) of the proof in
Appendix~\ref{app:n19}), far inside the collar radius $1.5\cdot10^{-4}$. So the maximizer is interior to the collar,
and it is a strict local maximum in the full configuration space, up to rotation. The theorem does not say that the
collar contains no other, lower, local maxima.

Since the packing of part (b) lies in the collar, $u_{\mathrm{Low}}\le u_s\le u_{\mathrm{Feas}}$, so
$q(u_s)\le q_{\mathrm{Feas}}<1/\sqrt5$, and the vertex angle $\theta_s$ of the local maximum lies in
$[\theta(u_{\mathrm{Feas}}),\theta(u_{\mathrm{Low}})]$, an interval of width about $1.6\cdot10^{-19}$ degrees:
$\theta_s=72.028937739719986429\ldots\dg$, correct to $18$ decimals. This is a short combination of the Lean theorems
listed in Appendix~\ref{app:n19}, not a single named Lean theorem, and the degree values are numerical evaluations of the exact endpoints. Since
$(u_s,w_s)$ is a packing, $\theta^*(19)\ge\theta_s$.

\begin{conjecture}\label{conj:n19}
The packing $(u_s,w_s)$ of Theorem~\ref{thm:n19max} is a globally maximal packing of $19$ congruent equilateral
triangles, so $\theta^*(19)=\theta_s\approx72.0289377397\dg$.
\end{conjecture}

The evidence for the conjecture is numerical only. In $245$ local optimizations from random, $C_3$-symmetric,
near-$D_3$, and twisted-icosahedron starts, $142$ runs reach $\theta_s$, all congruent, $41$ stop at the icosahedron
minus a face, and none ends above $\theta_s+10^{-7}$ degrees; $96$ more restarts found no other local maximum near or
above $\theta_s$. Lean says nothing about packings outside the collar.

Our first numerical search missed this packing. Starting from $10$
perturbations of the icosahedron minus a face, from $27$ copies of it with one to five triangles moved to random
positions, and from $12$ random packings, all $49$ runs ended at $\theta\le72\dg$, most of them at the icosahedron
minus a face, which suggested $\theta^*(19)=72\dg$. That is false. In the icosahedron minus a face no
single triangle can move while the others stay fixed (a first-order check), so no individual motion improves it.
By Theorem~\ref{thm:n19}(c), however, coordinated motions of many triangles improve it arbitrarily nearby.

The question for $\RP$ with $N=9$ (Section~\ref{sec:rp2}) is different: an antipodally symmetric packing has an
even number of triangles on $S^2$, and the new packing has no antipodal symmetry.

\subsection{Four, five, six, eleven, and twelve regular $d$-gons}\label{sec:ngonmany}

The inscribed-circle argument of Section~\ref{sec:defs} works for every regular $d$-gon, with the regular $d$-gons and
the congruence of Sections~\ref{sec:defs} and~\ref{sec:intro} (now for $N$ $d$-gons). A regular $d$-gon of circumradius $R<\pi/2$ contains its
inscribed open cap, of radius $r$ with $\tan r=\tan R\cos(\pi/d)$. Write $g=\cos^2R+\sin^2R\cos^2(\pi/d)$, so that
$\cos^2r=\cos^2R/g$. If two $d$-gons have disjoint interiors, their centers satisfy
\begin{equation}\label{eq:capdot}
(1+c_i\cdot c_j)\,g\le2\cos^2R,\qquad\text{that is,}\qquad c_i\cdot c_j\le\cos2r,
\end{equation}
because otherwise the normalized midpoint of $c_i$ and $c_j$ lies in both inscribed caps. Equality in
\eqref{eq:capdot} forces tangency: some edge normal of $d$-gon $i$ is a positive multiple of $c_i-c_j$, that is, the
arc from $c_i$ to $c_j$ crosses the boundary at an edge midpoint (this is the tangency argument of
Section~\ref{sec:tammessharp}). A $d$-gon is determined, up to a cyclic relabeling of its vertices, by its center
and the direction of one edge normal. The tilings by four, six, and twelve faces give \emph{inscribed} packings of
$d$-gons whenever the number of sides of the face divides $d$: a $d$-gon with the same inradius as a face, turned
so that its edge midpoints include those of the face, lies in the face.

\begin{theorem}[$N=4$]\label{thm:ngon4}
Four congruent regular $d$-gons, $d\ge3$, with pairwise disjoint interiors satisfy
$\tan R\le\sqrt2/\cos(\pi/d)$, and at equality their centers form a regular tetrahedron. If $3\mid d$, the bound
is attained by four $d$-gons inscribed in the faces of the regular tetrahedron, and any two maximal packings are
congruent. All of this is a Lean theorem. If $3\nmid d$, the bound is not attained (non-Lean proof below). For squares,
for example, the bound is $\arctan2\approx63.43\dg$, while the maximal packing has $R_0=\arctan\sqrt{1+\sqrt5}\approx60.93\dg$
(Section~\ref{sec:sq4}).
\end{theorem}

\begin{theorem}[$N=5,6$]\label{thm:ngon56}
Five, and so also six, congruent regular $d$-gons with pairwise disjoint interiors satisfy
$\tan R\le1/\cos(\pi/d)$ (Lean). For $N=6$, equality in this bound forces the centers to be $\pm u_1,\pm u_2,\pm u_3$
for an orthonormal basis. If $4\mid d$ the bound is attained by the faces of the cube, and any two maximal packings are
congruent (Lean). If $4\nmid d$ it is not attained (non-Lean proof below). For $N=5$ the bound is attained by five faces of the
cube if $4\mid d$ (Lean). More generally it is attained exactly when $d$ is even, and the maximal packings, up to
congruence, correspond to the partitions $d=a+b+c$ into three parts with $a,b,c\ge d/4$ (non-Lean). So the maximum
is unique for $d=4,6,10$, but not for $d=8$ (two classes), $12$ (three), or $14$ (two).
\end{theorem}

In Lean (\code{lean/NGonN3/Many}), the statements are \code{four\_ngon\_bound}, \code{four\_ngon\_attained}, \code{four\_ngon\_optimal\_centers},
\code{four\_ngon\_unique}; \code{five\_ngon\_bound}, \code{five\_ngon\_attained}; and \code{six\_ngon\_bound},
\code{six\_ngon\_attained}, \code{six\_ngon\_optimal\_centers}, \code{six\_ngon\_unique}. The degenerate case
$N=2$ (Section~\ref{sec:intro}) is \code{two\_ngon\_hemisphere}, \code{two\_ngon\_antipodal}, and
\code{two\_ngon\_attained}. They are restated in
\code{ChallengeNGon.lean} and compared by Comparator (Section~\ref{sec:tools}). The main lemmas are the cap
inclusion \code{mem\_openInterior\_of\_cap}, the center bound \eqref{eq:capdot} (\code{center\_dot\_bound}), tangency
(\code{tangent\_normal}), and rigidity (\code{vertex\_eq\_of\_center\_normal}).

\begin{proof}
\emph{Bounds.} For four unit vectors, $0\le|c_1+\dots+c_4|^2=4+2\sum_{i<j}c_i\cdot c_j$, so by \eqref{eq:capdot}
$4g\le\sum_{i<j}(1+c_i\cdot c_j)g\le12\cos^2R$, which is $\sin^2R\cos^2(\pi/d)\le2\cos^2R$. At equality every
$c_i\cdot c_j=-1/3$. Among five unit vectors in $\mathbb{R}^3$ some two have $c_i\cdot c_j\ge0$
(\code{no\_five\_pairwise\_neg}, Section~\ref{sec:tammessharp}), and \eqref{eq:capdot} gives
$\sin^2R\cos^2(\pi/d)\le\cos^2R$. At equality for $N=6$, all $c_i\cdot c_j\le0$, and the centers are $\pm$ an
orthonormal basis (\code{six\_frame}, Theorem~\ref{thm:sq6}).

\emph{Attainment.} For $3\mid d$, place a $d$-gon of circumradius $\arctan(\sqrt2/\cos(\pi/d))$ at the north pole with
edges $0$, $d/3$, $2d/3$ facing the three other face centers of a regular tetrahedron, and carry it to the other faces by
the half-turns about the edge midpoints. Each $d$-gon has an edge normal along $c_i-c_j$ for every other center $c_j$,
so it lies in the open Voronoi cell of its center, and distinct cells are disjoint. The cube is the same with edges
$0$, $d/4$, $d/2$, $3d/4$ facing the four neighbors; for the opposite face, $2c_i=(c_i-c_j)+(c_i+c_j)$ for a neighbor
$c_j$.

\emph{Uniqueness.} At equality the centers form a regular tetrahedron ($N=4$) or $\pm$ an orthonormal basis ($N=6$),
so a rotation carries the centers of the model to them. Every $d$-gon has a neighbor with equality in
\eqref{eq:capdot}, so by tangency it has an edge normal along $c_i-c_j$, as does the model $d$-gon with the same
center. By rigidity the two $d$-gons agree up to a cyclic relabeling.

\emph{Strictness and $N=5$ (non-Lean).} In a maximal packing the edge midpoints of a $d$-gon point in directions
$2\pi/d$ apart. For $N=4$ the three neighbors of each center are $120\dg$ apart as seen from it, and by tangency they
are edge-midpoint directions, so $3\mid d$. For $N=6$ the four neighbors are $90\dg$ apart, so $4\mid d$. When the bound is not attained, the supremum
is strictly smaller. Indeed, take packings whose circumradii increase to the bound. The joint space of centers,
frames, and radii is compact, so a subsequence converges. A positive overlap in the limit would persist nearby, so
the limit is a packing at the bound, a contradiction. For
$N=5$, as in the proof of Theorem~\ref{thm:sq5}, two centers are antipodal, $\pm p$, and the other three lie on the
equator, pairwise at least $90\dg$ apart. If there is a second antipodal pair of centers, the equatorial gaps are
$90\dg,90\dg,180\dg$, the cube type, whichever pair is taken as the poles. Otherwise the polar pair is determined by
the packing. Each equatorial $d$-gon touches both $\pm p$, so two of its edge midpoints
are opposite, and $d$ is even. The $d$-gon at $p$ touches the three equatorial ones, so their longitudes differ by
multiples of $2\pi/d$, say $a,b,c$ steps with $a+b+c=d$ and $a,b,c\ge d/4$. Conversely, for even $d$ each such
partition gives a packing: a gap of exactly $90\dg$ (when $4\mid d$) is a contact along an edge. A larger gap is at least $90\dg+180\dg/d$,
because the gaps are multiples of $360\dg/d$ and, when $d\equiv2\pmod4$, $90\dg$ lies halfway between two such
multiples. This exceeds $2R$: with $x=\pi/d$ we have $\tan R=\sec x<\sec x+\tan x=\tan(\pi/4+x/2)$, so
$2R<\pi/2+x$. Hence the circumcaps of two equatorial $d$-gons with a gap larger than $90\dg$ are disjoint. Two partitions give congruent packings exactly when they are the same
multiset (the half-turn about an equatorial axis reverses the cyclic order). For octagons, for example, the cube
minus a face has gaps $90\dg,90\dg,180\dg$, and the packing with equatorial centers at longitudes $0\dg$, $90\dg$,
$225\dg$ has gaps $90\dg,135\dg,135\dg$. It has one antipodal pair of centers instead of two, so the two are not
congruent. We checked these packings numerically as well.
\end{proof}

\begin{figure}[htbp]
\centering
\setlength{\tabcolsep}{3pt}
\begin{tabular}{ccccc}
\includegraphics[width=0.18\textwidth]{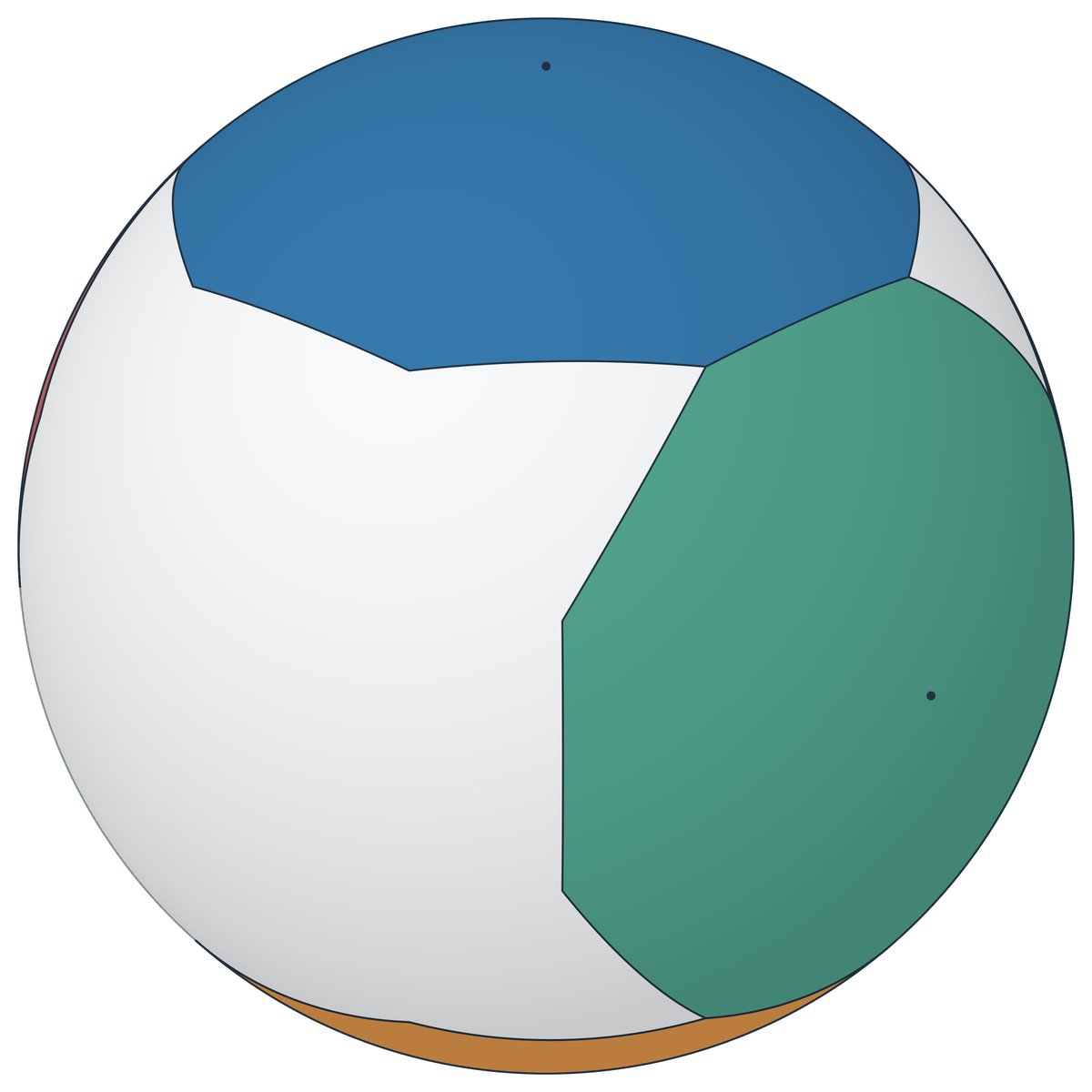} &
\includegraphics[width=0.18\textwidth]{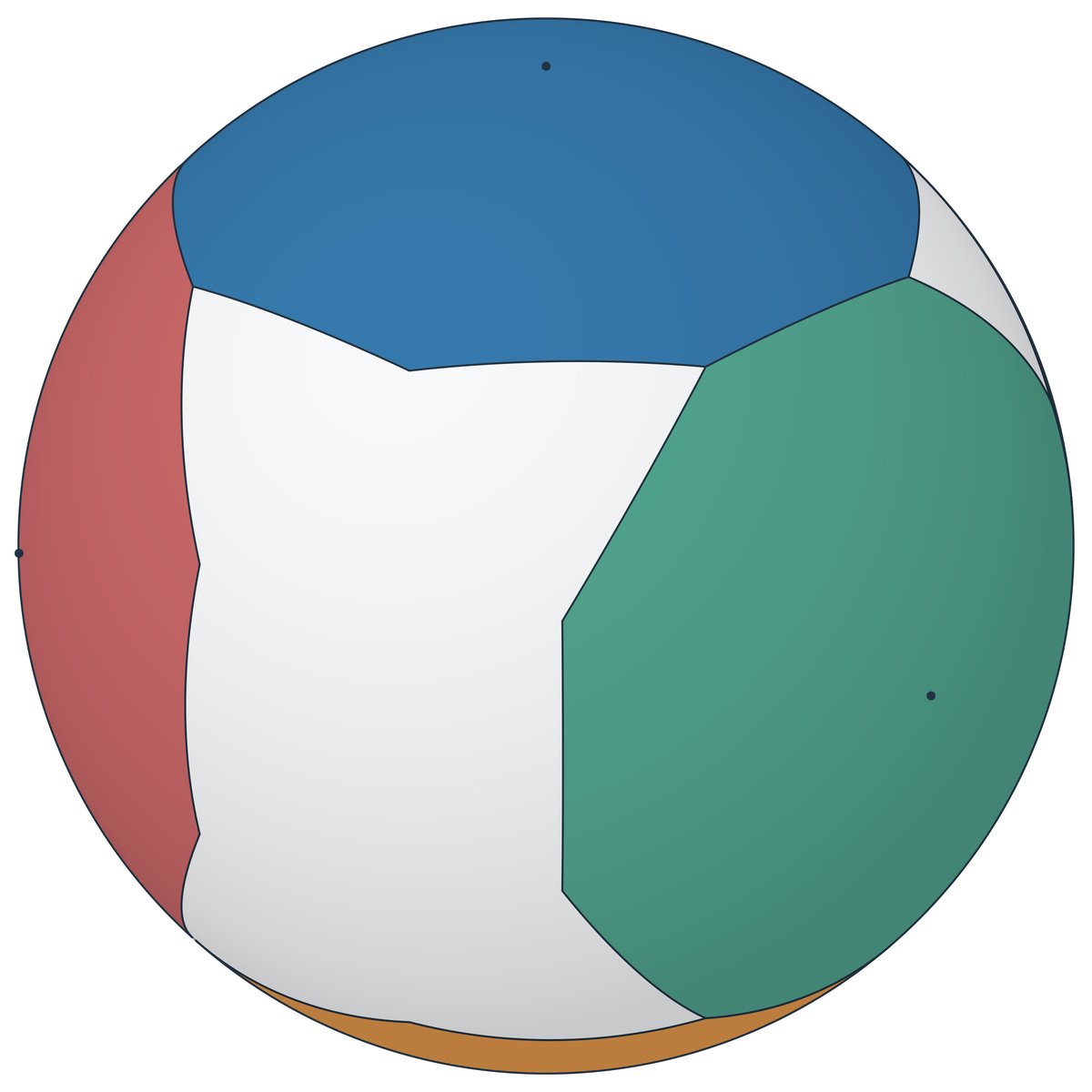} &
\includegraphics[width=0.18\textwidth]{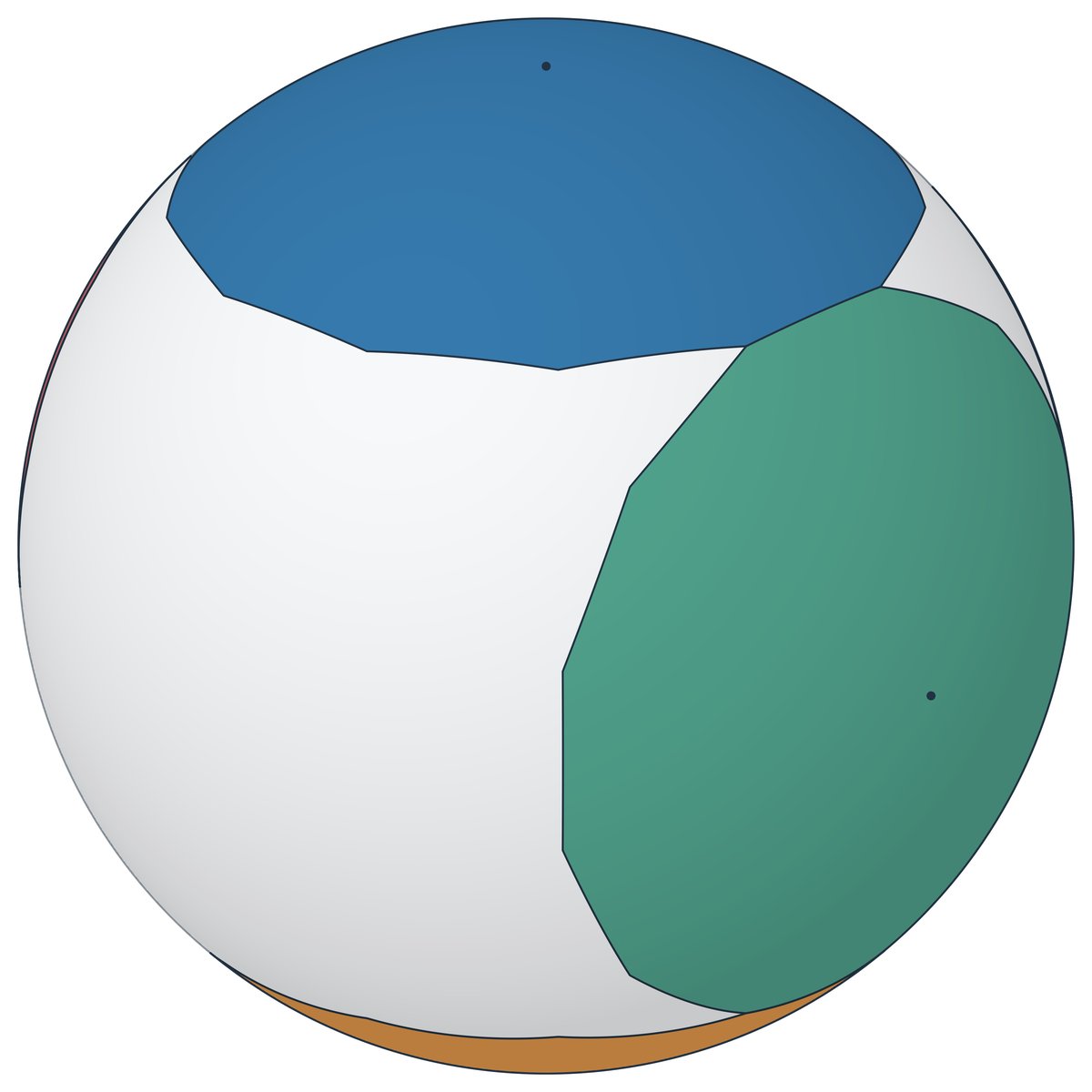} &
\includegraphics[width=0.18\textwidth]{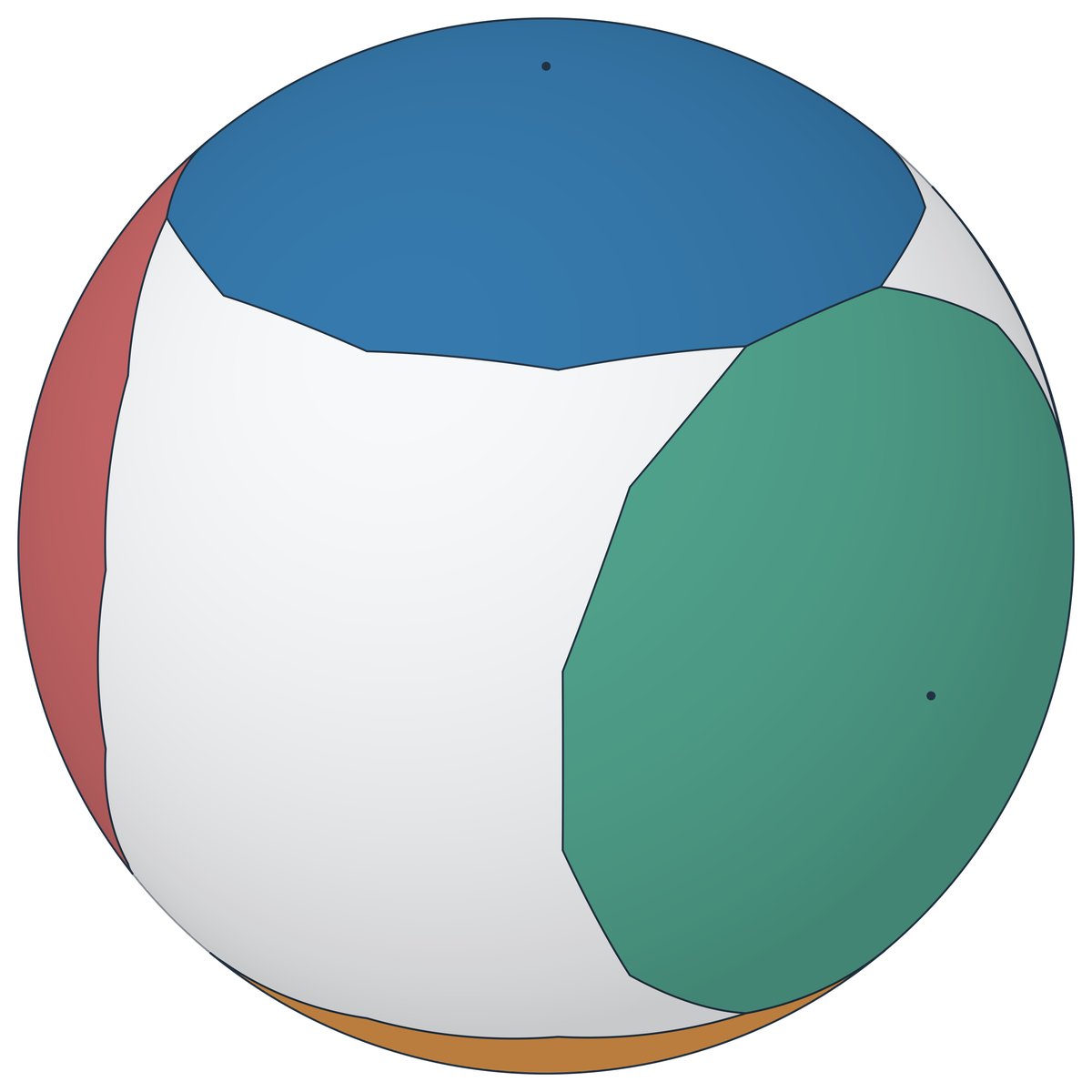} &
\includegraphics[width=0.18\textwidth]{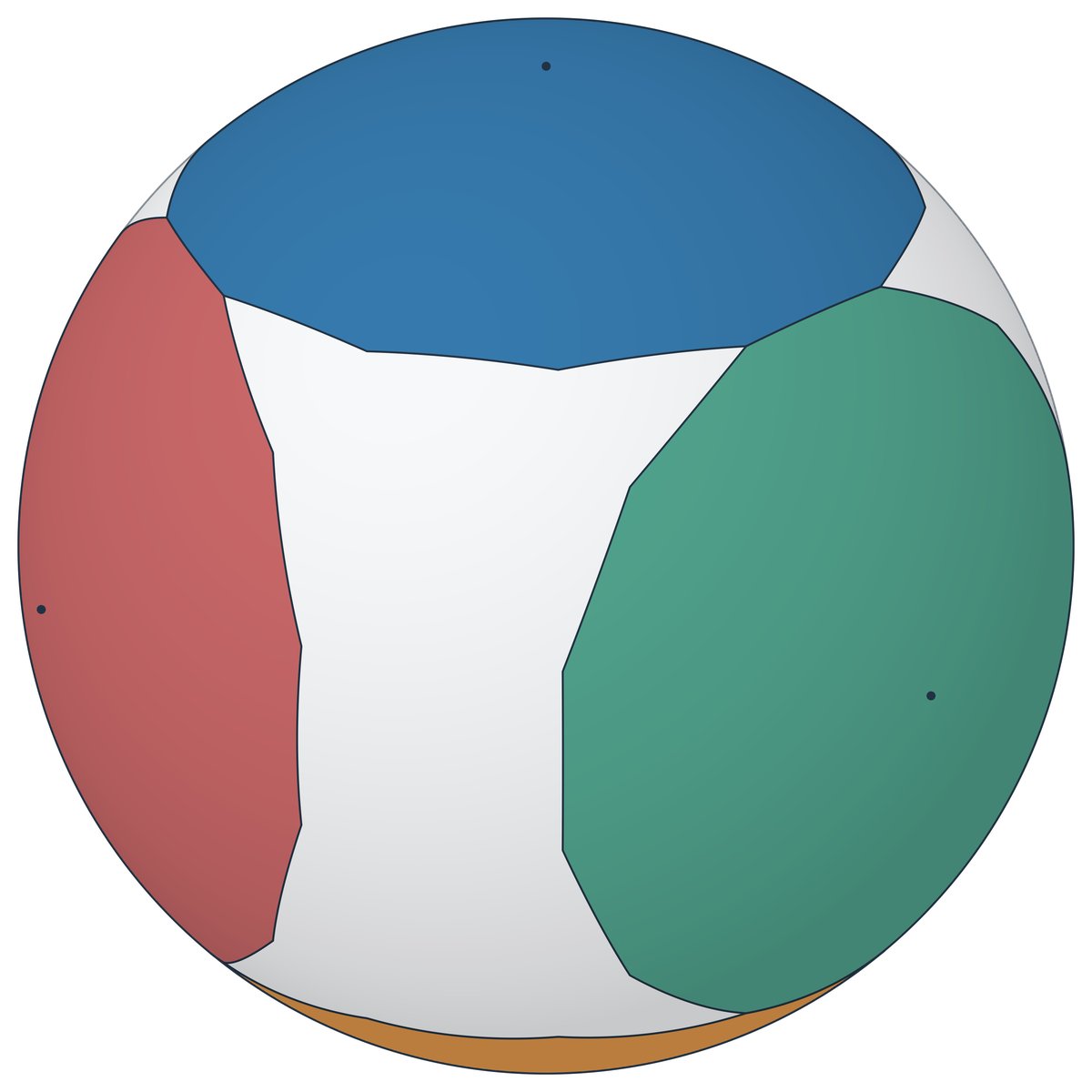}\\
(a) $8$: $2,2,4$ & (b) $8$: $2,3,3$ & (c) $12$: $3,3,6$ & (d) $12$: $3,4,5$ & (e) $12$: $4,4,4$
\end{tabular}
\caption{The non-congruent maximal packings of five regular octagons (a, b) and of five regular $12$-gons (c, d, e),
labeled by $d$ and the partition of $d$ into the three equatorial gaps, in units of $360\dg/d$
(Theorem~\ref{thm:ngon56}). Case (a) is the cube minus a face.}
\label{fig:five-classes}
\end{figure}

The full isometry group of a five-polygon maximum depends on the partition, not only on $d$. The cube type, with gaps
$90\dg,90\dg,180\dg$, has order $8$. Some representative orders, from the symmetries of the centers together with the
fact that a contacting neighbor fixes the spin of each polygon:
\begin{center}
\small
\begin{tabular}{@{}cccc@{}}
\toprule
$d$ & partition & equatorial gaps & $|G|$\\
\midrule
$6$ & $2,2,2$ & $120\dg,120\dg,120\dg$ & $12$\\
$8$ & $2,2,4$ & $90\dg,90\dg,180\dg$ & $8$\\
$8$ & $2,3,3$ & $90\dg,135\dg,135\dg$ & $4$\\
$10$ & $3,3,4$ & $108\dg,108\dg,144\dg$ & $4$\\
$12$ & $3,3,6$ & $90\dg,90\dg,180\dg$ & $8$\\
$12$ & $3,4,5$ & $90\dg,120\dg,150\dg$ & $2$\\
$12$ & $4,4,4$ & $120\dg,120\dg,120\dg$ & $12$\\
\bottomrule
\end{tabular}
\end{center}
Figure~\ref{fig:five-classes} shows the two classes for octagons and the three for $12$-gons.

\begin{theorem}[$N=11,12$]\label{thm:ngon1112}
Twelve, or eleven, congruent regular $d$-gons with pairwise disjoint interiors satisfy
$\tan R\le(\sqrt5-1)/(2\cos(\pi/d))$. If $5\mid d$, the bound is attained by $d$-gons inscribed in the faces of the regular
dodecahedron (all twelve, or eleven of them), and these are the only maximal packings, up to congruence. For
$5\nmid d$ the bound is not attained. For $d=5$ this is $R^*_5(11)=R^*_5(12)=\arctan(3-\sqrt5)$.
\end{theorem}

\begin{proof}[Proof (not Lean)]
The inscribed caps form a packing of $12$ (or $11$) circles, so $2r$ is at most the Tammes distance $\arctan2$, which
is maximal for $12$ points by Fejes T\'oth \cite{FejesToth43} and for $11$ points by \cite{Danzer86,Boroczky11}
(see \cite{CohnTable}). Then $\tan r\le\tan(\tfrac12\arctan2)=(\sqrt5-1)/2$, and $\tan R=\tan r/\cos(\pi/d)$. At
equality the centers are the vertices of a regular icosahedron (minus one vertex), by the uniqueness of these Tammes
configurations \cite{FejesToth43,Boroczky11,BHS}, and each center has at least four neighbors at distance $2r$, whose
directions are multiples of $72\dg$ apart. By tangency they are edge-midpoint directions, which needs $5\mid d$, and
then the $d$-gon is the one inscribed in the dodecahedron face, as in Theorem~\ref{thm:pent11}. The uniqueness of the
$12$-point configuration is the equality case of Fejes T\'oth's inequality. The $11$-point case rests on
B\"or\"oczky's theorem, and we do not know of a practical way to formalize it.
\end{proof}

\begin{figure}[htbp]
\centering
\includegraphics[width=0.3\textwidth]{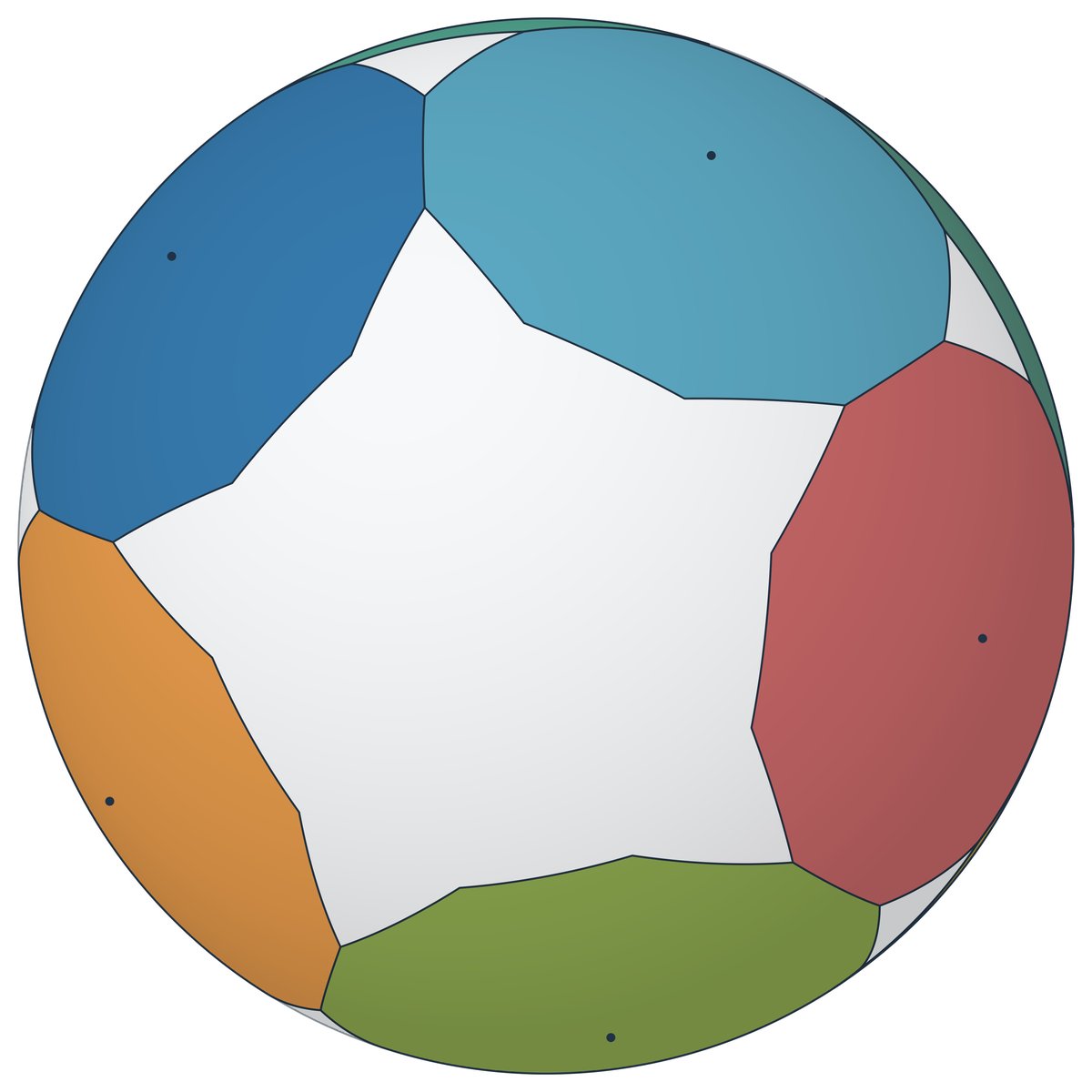}
\caption{Eleven regular decagons inscribed in eleven faces of the regular dodecahedron, a maximal packing
(Theorem~\ref{thm:ngon1112}). Twelve decagons are shown in Figure~\ref{fig:contrib}f.}
\label{fig:eleven-decagons}
\end{figure}

\subsection{Seven regular $18k$-gons and other Tammes configurations}\label{sec:tammes7}

The proofs of Theorems~\ref{thm:ngon4}, \ref{thm:ngon56}, and~\ref{thm:ngon1112} all use one principle, which we now
state in general. Let $r_N$ be the Tammes radius, the largest radius of $N$ caps with disjoint interiors, and put
\begin{equation}\label{eq:tammesd}
\tan R_N(d)=\frac{\tan r_N}{\cos(\pi/d)} .
\end{equation}
Since a regular $d$-gon contains its inscribed cap, $R^*_d(N)\le R_N(d)$.

\begin{lemma}[Contact bearings]\label{lem:bearings}
Suppose $N$ congruent regular $d$-gons with centers $c_i$ have circumradius $R_N(d)$. Then the centers form an optimal
configuration for the Tammes problem, and whenever $\operatorname{dist}(c_i,c_j)=2r_N$ the direction from $c_i$ to
$c_j$ points to an edge midpoint of polygon $i$. So at each center the directions to its contact neighbors lie in
one coset of the grid of step $2\pi/d$. Conversely, suppose an optimal Tammes configuration admits such orientations,
and every non-contacting pair of centers is more than $2R_N(d)$ apart. Then the regular $d$-gons of circumradius
$R_N(d)$ with these orientations form a packing.
\end{lemma}

\begin{proof}
The first part is Lemma~\ref{lem:tangency}. For the converse, put $r=r_N$ and let $e$ be the unit tangent at $c_i$
toward a contact neighbor $c_j$, so that $c_j=\cos2r\,c_i+\sin2r\,e$. The edge of polygon $i$ with midpoint
$\cos r\,c_i+\sin r\,e$ has inward normal
\[
\sin r\,c_i-\cos r\,e=\frac{c_i-c_j}{2\sin r},
\]
and the corresponding edge of polygon $j$ has the opposite normal. So the great circle perpendicular to $c_i-c_j$
separates the two polygons. Non-contacting pairs have disjoint circumcaps.
\end{proof}

For $N=7$ the bound is attained. The Tammes problem for seven points was solved by Sch\"utte and van der Waerden
\cite{SchutteWaerden}. The optimal configuration is unique up to isometry (see also \cite{Danzer86}). The cosine $\sigma$
of its minimum distance is the root in $(1/5,1/4)$ of $3\sigma^3-9\sigma^2-3\sigma+1=0$ \cite{CohnTable}. The new
observation is that $\sigma=\cos80\dg/(1-\cos80\dg)$, so that the equilateral contact triangles of this configuration
have angles of exactly $80\dg$.

\begin{theorem}[Seven regular $18k$-gons]\label{thm:seven}
Let $t=\cos80\dg$, $\sigma=t/(1-t)\approx0.2101383127$, and $\delta=\arccos\sigma\approx77.8695421554\dg$, the
seven-point Tammes distance, so $r_7=\delta/2$ and $\tan r_7=\sqrt{1-2\cos80\dg}$. If $18\mid d$, then
\[
\tan R^*_d(7)=\frac{\sqrt{1-2\cos80\dg}}{\cos(\pi/d)} ,
\]
and the maximal packing of seven regular $d$-gons is unique up to congruence. Its centers are the seven-point Tammes
configuration, and its full isometry group is $C_{3v}$, of order $6$. Each $d$-gon has area
$2\pi-2d\arcsin\bigl(\cos r_7\sin\frac{\pi}{d}\bigr)$. For $d=18$ this gives $R^*_{18}(7)\approx39.3642186967\dg$ and
density $\approx0.7829792129$, and for $d=36$ it gives $R^*_{36}(7)\approx39.0415966887\dg$. If $18\nmid d$, then
$R^*_d(7)<R_7(d)$.
\end{theorem}

The formula has the same shape as \eqref{eq:Rstar3} for three polygons. This theorem is not formalized in Lean. It
rests on the seven-point Tammes theorem.

\begin{figure}[htbp]
\centering
\setlength{\tabcolsep}{3pt}
\begin{tabular}{cccc}
\includegraphics[width=0.22\textwidth]{01_seven_18gons_north.jpg} &
\includegraphics[width=0.22\textwidth]{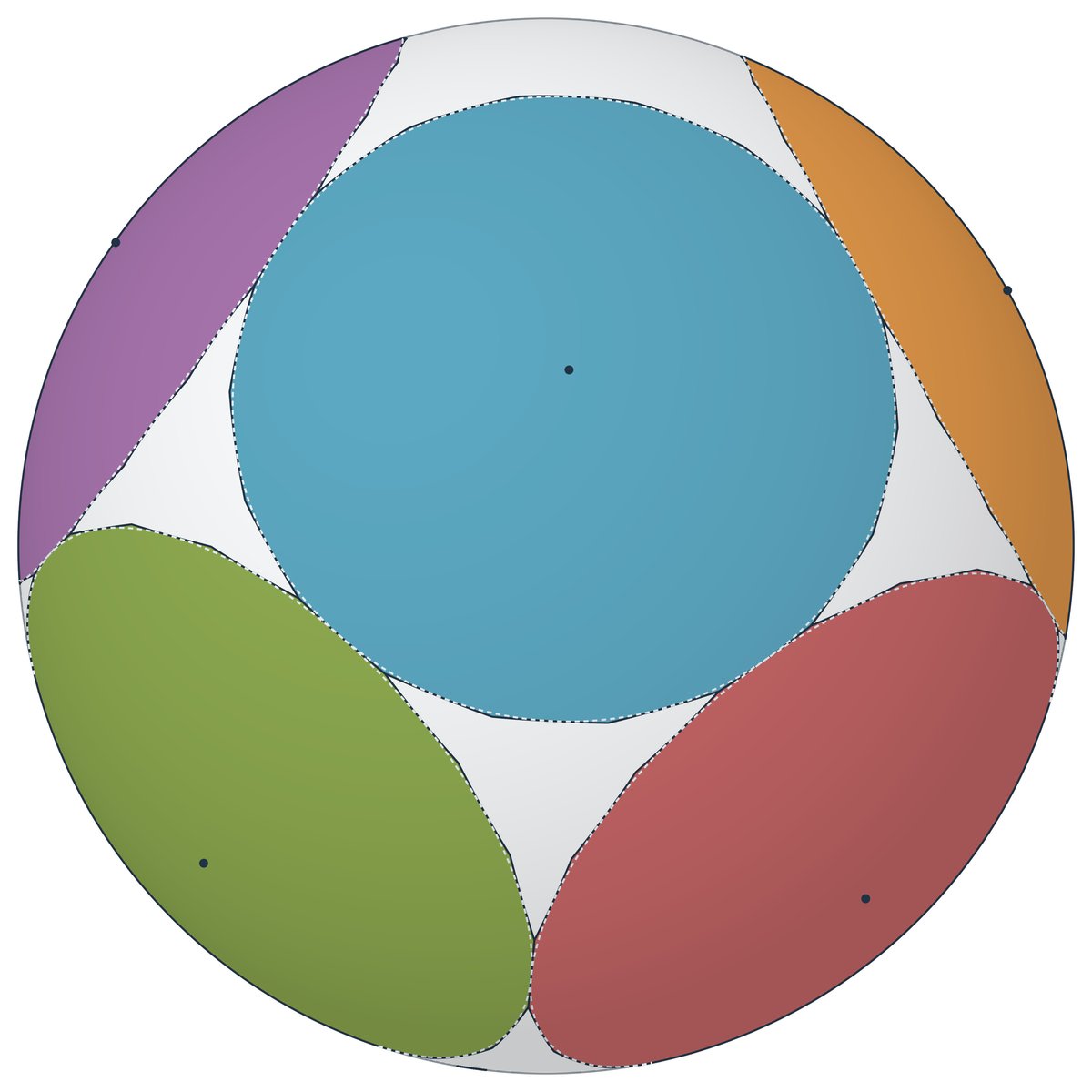} &
\includegraphics[width=0.22\textwidth]{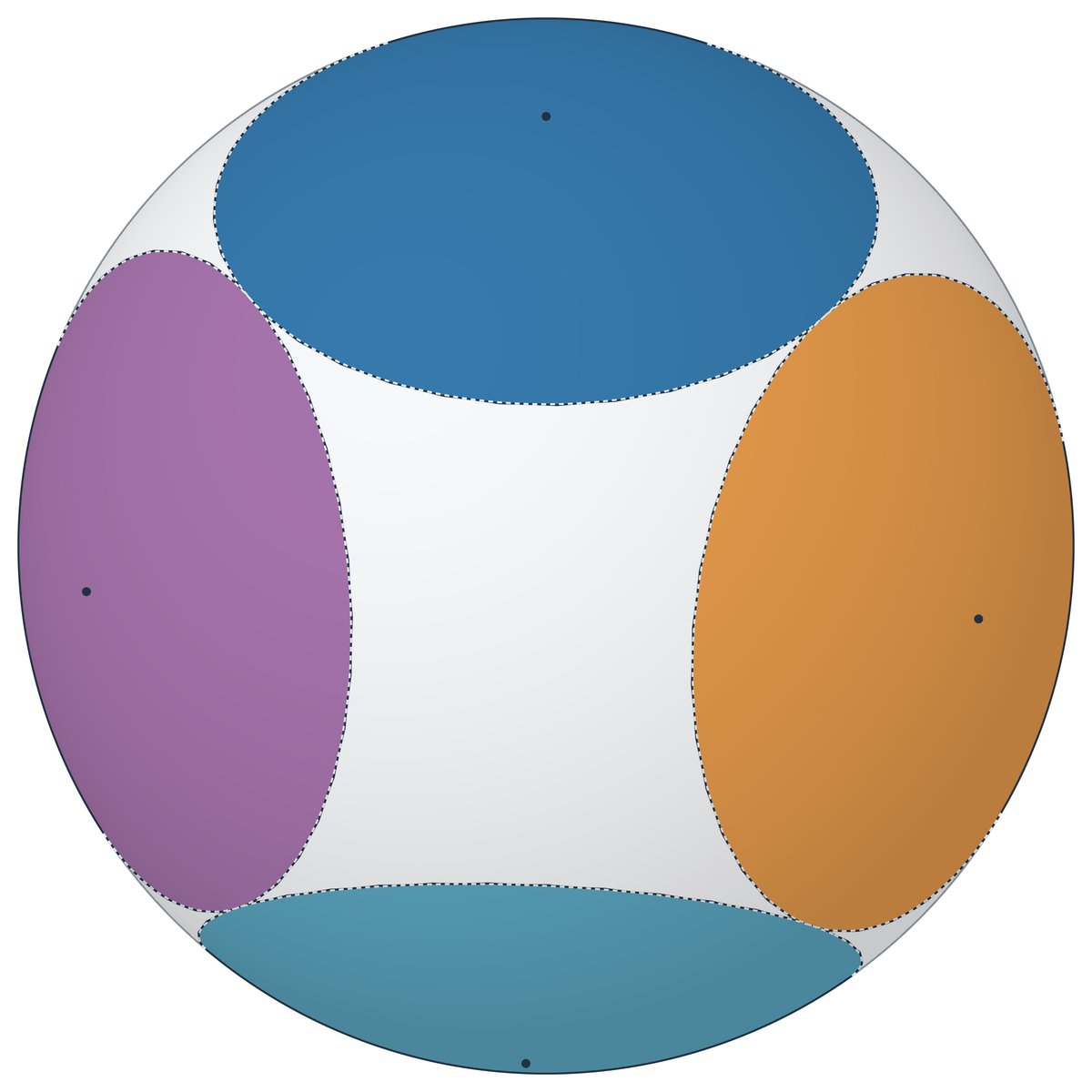} &
\includegraphics[width=0.22\textwidth]{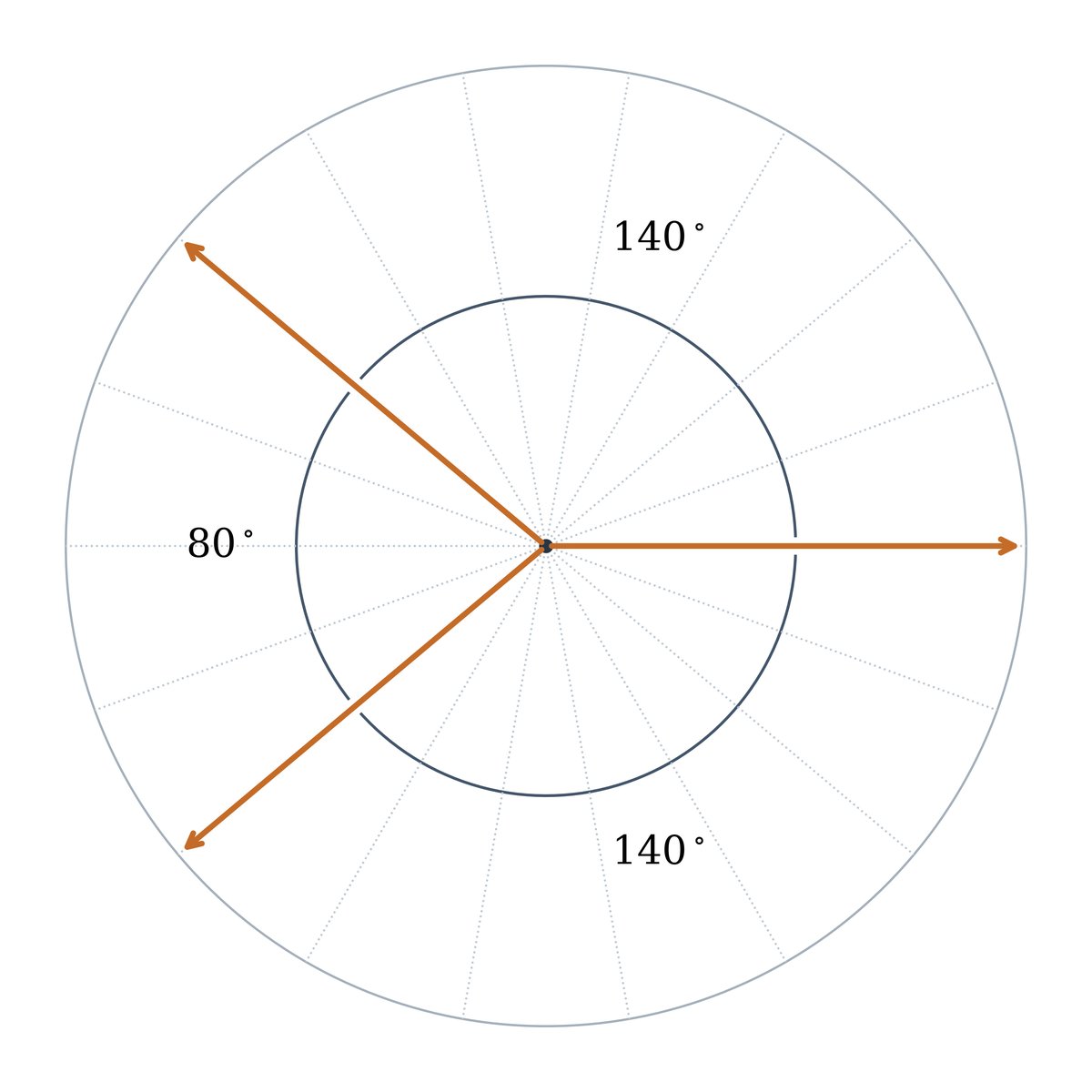}\\
(a) & (b) & (c) & (d)
\end{tabular}
\caption{(a, b) The maximal packing of seven regular 18-gons, $R^*_{18}(7)\approx39.3642\dg$, seen from two directions.
Dashed curves are the inscribed circles, which form the seven-point Tammes packing. (c) Seven regular 36-gons on the
same centers, $R^*_{36}(7)\approx39.0416\dg$. (d) The contact directions at an upper-ring center $A_j$, with gaps
$140\dg$, $80\dg$, $140\dg$, all multiples of $20\dg$ (Theorem~\ref{thm:seven}).}
\label{fig:seven}
\end{figure}

\begin{proof}
Put $h=\sqrt{(1+2\sigma)/3}=(1-5\sigma^2)/(1+3\sigma^2)$, $a=\sqrt{1-\sigma^2}$, and $b=\sqrt{1-h^2}$, and take the
north pole $p=(0,0,1)$, the upper ring $A_j=\bigl(a\cos\frac{2\pi j}{3},a\sin\frac{2\pi j}{3},\sigma\bigr)$, and the
lower ring $B_j=\bigl(b\cos(\frac{2\pi j}{3}+\frac{\pi}{3}),b\sin(\frac{2\pi j}{3}+\frac{\pi}{3}),-h\bigr)$, for
$j=0,1,2$ (indices mod $3$). The cubic for $\sigma$ and the formula for $h$ give $ab=2\sigma(1+h)$, and then
\[
p\cdot A_j=\sigma,\qquad A_j\cdot B_j=A_j\cdot B_{j-1}=\tfrac12ab-\sigma h=\sigma,\qquad B_j\cdot B_{j+1}=\sigma .
\]
So the twelve pairs $\{p,A_j\}$, $\{A_j,B_j\}$, $\{A_j,B_{j-1}\}$, $\{B_j,B_{j+1}\}$ are at distance $\delta$. Every other
pair has negative inner product: $A_j\cdot A_{j+1}=(3\sigma^2-1)/2$, $p\cdot B_j=-h$, and the remaining upper--lower
pairs give $-ab-\sigma h$. So every non-contacting pair is more than $90\dg$ apart (in fact at least $115.7\dg$). This is
the classical configuration: an equilateral triangle about one pole, and a second one, turned by $60\dg$, beneath it.

The contact graph has four triangular faces, $A_jB_jB_{j-1}$ for $j=0,1,2$ and $B_0B_1B_2$, and three rhombi
$pA_jB_jA_{j+1}$. The triangles are equilateral with side $\delta$, and their angle $\beta$ satisfies
$\cos\beta=\sigma/(1+\sigma)=\cos80\dg$, so $\beta=80\dg$. The gaps between successive contact directions are then
$120\dg,120\dg,120\dg$ at $p$; $140\dg,80\dg,140\dg$ at each $A_j$ (the two lower neighbors span one $80\dg$ angle, and
the mirror symmetry through $p$ and $A_j$ splits the remaining $280\dg$ evenly); and $80\dg,80\dg,80\dg,120\dg$ at each
$B_j$ (three incident contact triangles). All are multiples of $20\dg=360\dg/18$ (Figure~\ref{fig:seven}). Finally
$\tan^2r_7=(1-\sigma)/(1+\sigma)<2/3$, since $\sigma>1/5$, and $\cos^2(\pi/d)>3/4$ for $d\ge18$, so $\tan^2R<8/9$ and
$R<45\dg$. By Lemma~\ref{lem:bearings} the oriented $d$-gons form a packing, and the Tammes bound shows that it is
maximal. The area follows from $\cos(\theta/2)=\sin(\pi/d)\cos r_7$ and $\Area=d\theta-(d-2)\pi$.

Conversely, at equality the centers are the unique optimal seven-point configuration, by Lemma~\ref{lem:bearings}. The
$140\dg$ gap forces $140d/360=7d/18$ to be an integer, that is, $18\mid d$. Every center has at least three contact
neighbors, so its polygon's spin is fixed modulo $2\pi/d$, and the packing is unique. The isometries of the center set,
a threefold axis through $p$ and three mirrors, preserve the contact directions and hence the polygons, so
$|G|=6$. For $18\nmid d$ the bound is not attained, and the compactness argument in the proof of
Theorem~\ref{thm:ngon56} makes the inequality strict.
\end{proof}

\paragraph{Other Tammes configurations.}
The solved Tammes cases other than $N=3$ to $7$, $11$, and $12$ give nothing new. Lemma~\ref{lem:bearings} gives a
simple obstruction.

\begin{remark}[Contact-triangle obstruction]\label{prop:tammes-obstruction}
Suppose an optimal Tammes configuration with minimum distance $\delta$ contains three mutually contacting centers, and
put $s=\cos\delta$. If regular $d$-gons of circumradius $R_N(d)$ centered there form a packing, then the angle $\beta$
with $\cos\beta=s/(1+s)$ is an integer multiple of $2\pi/d$. In particular $x=2\cos\beta=2s/(1+s)$ is an algebraic
integer, and all of its conjugates are real and lie in $[-2,2]$.
\end{remark}

The angle of the equilateral contact triangle is $\beta$, by the spherical law of cosines. By
Lemma~\ref{lem:bearings} both of its sides at a vertex point to edge midpoints, so $\beta\in(2\pi/d)\mathbb{Z}$. Then
$2\cos\beta=\zeta+\zeta^{-1}$ for a root of unity $\zeta$, and every conjugate has the form $\zeta^j+\zeta^{-j}$.

\begin{figure}[htbp]
\centering
\includegraphics[width=0.3\textwidth]{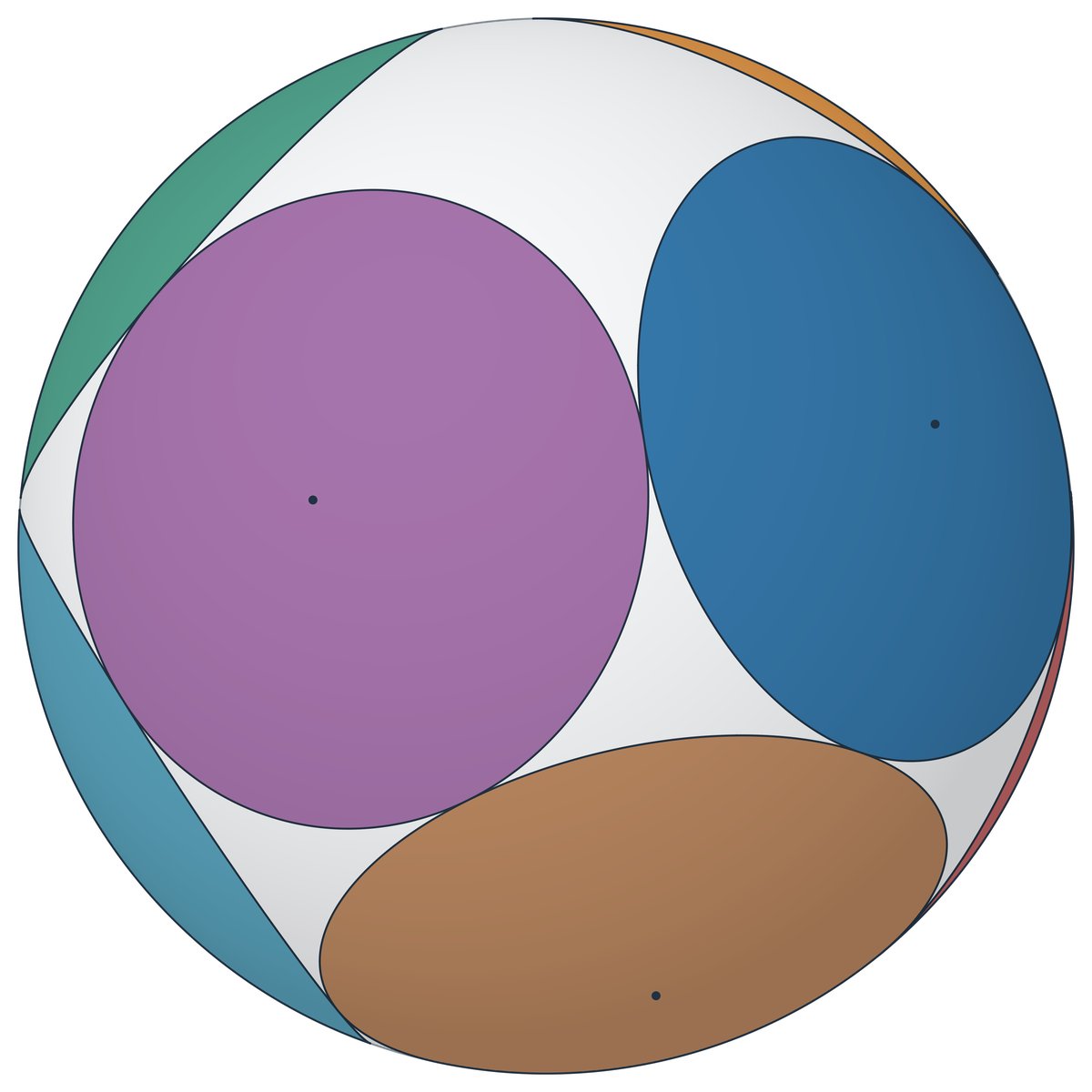}
\caption{The eight-point Tammes configuration (a square antiprism) with its maximal caps. Its equilateral contact
triangles have angle $\beta\approx78.05\dg$, which is not a rational multiple of $360\dg$, so regular polygons circumscribed about
these caps cannot be turned to attain the inscribed-cap bound (Remark~\ref{prop:tammes-obstruction}).}
\label{fig:eight-caps}
\end{figure}

From the minimal polynomials of $s$ in \cite{CohnTable}, the substitution $s=x/(2-x)$ gives the minimal polynomial of
$x=2\cos\beta$ exactly:
\begin{center}
\small
\begin{tabular}{@{}cll@{}}
\toprule
$N$ & minimal polynomial of $x=2\cos\beta$ & obstruction\\
\midrule
$7$ & $x^3-3x+1$ & none: $x=2\cos80\dg$\\
$8$ & $x^2+2x-1$ & conjugate $-1-\sqrt2<-2$\\
$9$ & $2x-1$ & not an algebraic integer\\
$10$ & $4x^3+3x^2-10x+4$ & not an algebraic integer\\
$13$ & $x^8-8x^6+88x^4-256x^3+288x^2-128x+16$ & non-real conjugates\\
$14$ & $2x^4-2x^3-3x^2+8x-4$ & not an algebraic integer\\
$15$ & $x^5-2x^3+2x^2+2x-2$ & non-real conjugates\\
$24$ & $x^3+2x^2-2$ & non-real conjugates (discriminant $-44$)\\
\bottomrule
\end{tabular}
\end{center}
Each of these standard configurations contains an equilateral contact triangle (checked numerically on their
coordinates), so for $N=8,9,10,13,14,15,24$ no regular $d$-gons centered at the standard configuration attain the
inscribed-cap bound, for any $d$. To conclude that $R^*_d(N)<R_N(d)$ for every packing, one also needs that every optimal
$N$-point configuration contains such a triangle, which holds when the optimum is unique up to isometry. We have not
checked this against the uniqueness statements in the literature, so we state the conclusion only for the standard
configurations. For $N=15$ optimality itself rests on a 2026 preprint \cite{Tammes15}, and we have not examined
$N=16$. Figure~\ref{fig:eight-caps} shows the case $N=8$.

\subsection{Seven triangles}\label{sec:n7}

\begin{figure}[htbp]
\centering
\includegraphics[width=\textwidth]{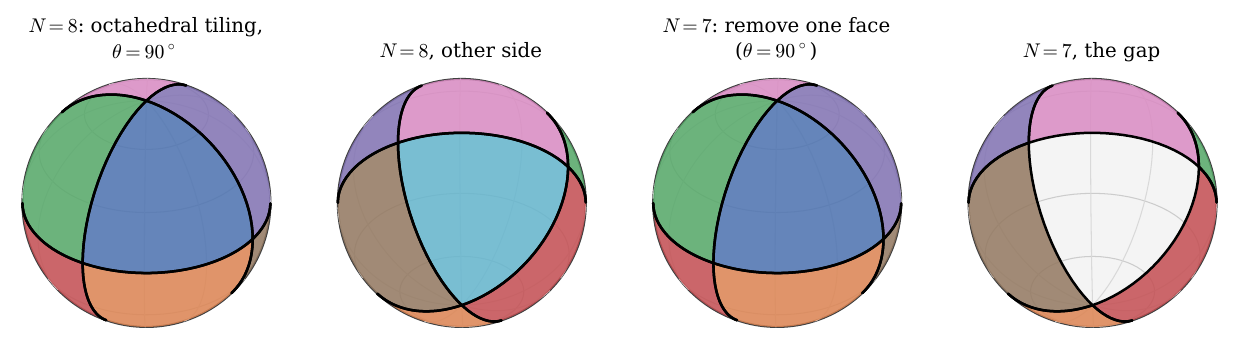}
\caption{Left: the regular octahedron ($N=8$, $\theta=90\dg$), the corner-to-corner case of Theorem~\ref{thm:n8}.
Right: one face removed, the packing for $N=7$, maximal according to the proof announced by Wu \cite{WuSeven}.}
\label{fig:n78}
\end{figure}

Removing one face from the octahedral tiling gives seven triangles with $\theta=90\dg$ (Figure~\ref{fig:n78}),
so $\theta^*(7)\ge90\dg$. The area bound gives only $\theta^*(7)\le94.29\dg$. In our earlier numerical experiments,
every random start for $N=7$ converged to a packing with $\theta=90\dg$ of this kind. No log of those runs is saved
in the repository.

\begin{theorem}[$N=7$ triangles; proof announced by Wu]\label{conj:n7}
$\theta^*(7)=90\dg$. Moreover, every maximal packing of seven triangles is, after a rotation of the sphere, four
triangles tiling one hemisphere and three triangles in the opposite hemisphere, as in the octahedron minus one face.
In every maximal packing, four triangles share a vertex and tile a hemisphere.
\end{theorem}

The maximum is not unique. Let $q$ be the pole of the incomplete hemisphere. Each of its three triangles contains $q$
(as in the proof of Lemma~\ref{lem:pole}, where now $G=I$), and none in its interior, since the others contain $q$ too.
So each has $q$ either as a vertex, taking $90\dg$ of the angle at $q$, or inside an edge, taking $180\dg$. So at most one is of the second kind, and there are two cases. Either all three have a
vertex at $q$, as in the octahedron minus one face, and they can be turned about $q$ into the empty space. Or two have
a vertex at $q$ and the third has $q$ in the relative interior of an edge, and can slide with that edge along the great
circle it shares with the other two. So uniqueness can only hold up to such
motions inside the incomplete hemisphere. This was conjectured in version~1 of this paper (arXiv:2612.01131v1, Conjecture~5.12), and Wu \cite{WuSeven} has announced a proof. The announced proof includes a Lean~4 formalization, in its own repository; it is not checked as part of this paper, and it is not a Lean theorem of this repository. Theorem~\ref{thm:hemi} is a natural ingredient: if $\theta>90\dg$, then each closed hemisphere contains at
most one whole triangle. The general bounds are not close to $90\dg$. The
inscribed-circle bound does not help: the Tammes maximum for $7$ points has minimum distance about $77.87\dg$
\cite{SchutteWaerden}, so \eqref{eq:tammes} only gives $\theta^*(7)\le95.30\dg$, weaker than the area bound
$94.29\dg$, and by Theorem~\ref{thm:seven} triangles do not attain it, since $18\nmid3$. Controlling the contacts of packings
with $\theta$ slightly above $90\dg$, for instance by a computer search of the kind used for $N=5$, in a configuration
space of dimension $18$, was the apparent obstacle before Wu's work. Our numerical searches are evidence about where local optimization converges, not an upper
bound.

\section{Optimize, Positivstellensatz, branch, and bound}\label{sec:method}

The remaining sharp results that rest on a computer search are proved by one method used repeatedly. We describe it here
for a reader who is not a specialist in computational geometry and who doubts that a computer can prove a sharp
bound. The doubt is reasonable: at a maximum the inequality to be proved becomes an equality, and a computer that
only compares floating-point numbers cannot decide an equality. The method is arranged so that the computer is
never asked to do that.

\paragraph{Step 1: optimize.}
An arrangement of $N$ triangles is described by the center and spin of each triangle, three numbers per triangle,
and modulo a rotation of the whole sphere this leaves $3N-3$ numbers. For $N=5$ there are $12$. For an arrangement
$q$ let $\theta_{\max}(q)$ be the largest angle at which the triangles, enlarged together about their fixed centers,
still do not overlap. Then $\theta^*(N)=\max_q\theta_{\max}(q)$. We maximize $\theta_{\max}$ numerically by local
optimization from hundreds of random starts. This finds candidate local maxima and other critical points, together
with their \emph{contacts}: the vertex-on-edge incidences that are tight. From the contacts one writes polynomial
equations and solves them exactly, which is how closed forms such as $\cos\theta=-1/7$ for $N=5$ are found. Nothing in
this step is a proof. It only says where to look.

\paragraph{Step 2: a collar and a Positivstellensatz certificate.}
Next we prove that no arrangement near the candidate $q^*$ does better. Near $q^*$ each tight contact gives an
inequality $g_j(x)\ge0$ that every packing must satisfy, where $x$ is the displacement from $q^*$ and $g_j(0)=0$.
Floating-point comparisons cannot settle this, because the margin at $q^*$ is exactly zero and nearby it is of
second order, comparable to rounding error. Interval arithmetic, which returns an interval guaranteed to contain
the true value of an expression over a whole box of inputs, is rigorous but does not help either: any box
containing $q^*$ contains a point with margin zero, so a test of the form ``the overlap is positive on the whole
box'' fails on every box around $q^*$, however small. The first-order (Karush--Kuhn--Tucker, KKT) conditions are not
enough: positive weights $\lambda_j$ with $\sum_j\lambda_j\nabla g_j(0)=0$ show that no motion relaxes every contact
to first order, but they say nothing about directions in which all contacts are stationary (for $N=5$ there is such
a one-dimensional ``flex''), and they give no explicit radius. What does work is an explicit algebraic identity.
For $N=5$ we found multipliers $\Lambda_j(x)$, nonnegative throughout a box of half-width $3\dg$ (at $x=0$ they are
$1,1,1,1,1,1,6,6,6,6,6,6$), such that
\[
\sum_j\Lambda_j(x)\,g_j(x)\;\le\;-\kappa\,\Delta\rho-Q(x)\qquad\text{on the box},
\]
where $\Delta\rho\ge0$ measures how much larger than $\theta^*$ the triangles are, $\kappa>0$, and $Q$ is a quadratic
form that is positive for $x\ne0$. If a packing has all $g_j(x)\ge0$, the left side is $\ge0$ and the right side is
$\le0$. Hence $\Delta\rho=0$ and $x=0$. Such a certificate is called a \emph{Positivstellensatz} certificate, after
the theorem in real algebraic geometry which says that infeasibility of a system of polynomial inequalities always
has an algebraic witness. A general witness need not have the low-degree form used here; that one of this form
exists is found by computation in each case. The point is that the certificate is checked exactly: the polynomial
identity has coefficients in $\mathbb{Q}(\sqrt3)$, and the remainder terms of the Taylor expansions are bounded by
explicit inequalities. Lean verifies its algebra.

\paragraph{Step 3: branch and bound outside the collar.}
Far from $q^*$ the situation is the opposite: there the triangles must overlap by a definite amount, so rigorous
enclosures do succeed. We cover the configuration space outside the collar by boxes. For each box a computer
evaluates conservative bounds, valid simultaneously for every arrangement in the box: for instance a lower bound on
how far two triangles' centers must be apart, compared with an upper bound on that distance, or a point shown to lie
in the interior of two triangles for every arrangement in the box. If one of these tests shows that some pair must
overlap, the whole box (a continuum of arrangements) is discarded at once. Otherwise the box is split in two and both
halves are examined. Nothing guarantees in advance that this terminates: that would presuppose that there is no
packing outside the collar, which is what is to be proved. The exclusion is established by the finite, checked
completion of the subdivision. Once it is known, compactness explains why a uniform overlap margin, and hence a
finite search, exists. Near $q^*$ the search cannot terminate, since every box around $q^*$ contains $q^*$ itself. That
is why Step~2 is needed. Each kind of
discard rests on a lemma of the form ``if the box satisfies inequality $X$, then every arrangement in it has an
overlap'', and the computer only evaluates $X$, with rounding directed toward safety. The output is a finite tree of
boxes whose leaves each carry a reason. A final step shows that every arrangement in the collar lies in the box where
the certificate of Step~2 applies. Symmetries and simple a priori bounds, such as the Tammes bound on the closest
pair of centers, shrink the space before the search starts.

\paragraph{Step 4: Lean.}
A proof assistant checks every logical step of a proof down to the axioms, using a small trusted kernel. We use
Lean~4 with the Mathlib library. Lean checks the exact packings (that the pieces are congruent and have disjoint
interiors), the algebra of the certificates, and the implication from a precisely stated reduction hypothesis (the
output of the searches) to the sharp bound and uniqueness. The goal is to check the search itself as well. This
step matters in practice: a Lean replay of the $N=5$ search leaves found a sign error in one pruning rule of the
Python program, which had discarded boxes that should have been kept (Section~\ref{sec:n5}). For $N=5$ the search is
now run inside Lean. Step~4 is the standard we aim for, not one we have reached for every result. The
following sections say exactly which statements are Lean theorems, which are Lean theorems from a named hypothesis,
and which still rest on a computer search. Table~\ref{tab:summary} summarizes this.

\paragraph{Trusting Lean Results.}
For a Lean theorem, one has to trust the Lean kernel and to check that the Lean definitions say what we claim. We
state the definitions and the theorem names so that this can be done. For a search result, one has to trust each
discard lemma, the program that applies it, and its treatment of rounding. In return, the method gives sharp
statements with no numerical tolerance: the conclusion is an exact angle and an exact configuration.

\section{Three triangles: saddles and anti-optima}\label{sec:n3}\label{sec:saddles}
\begin{figure}[htbp]
\centering
\includegraphics[width=\textwidth]{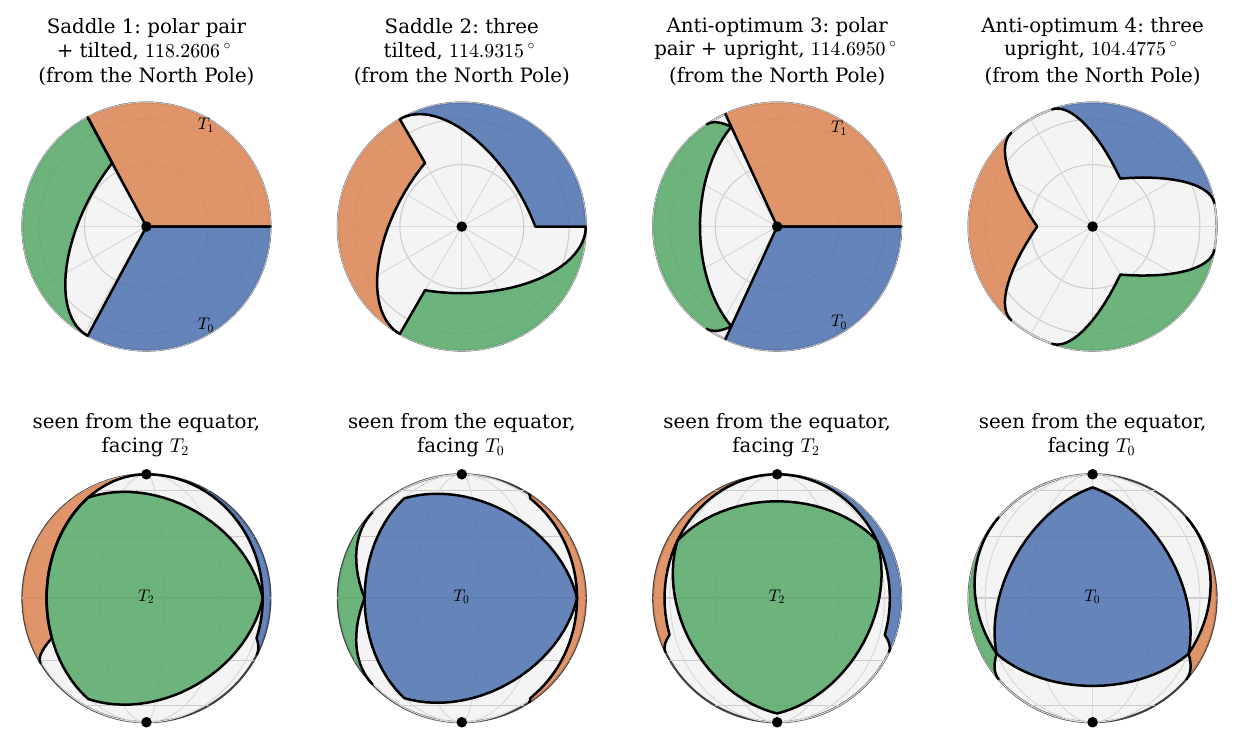}
\caption{The two saddles and two anti-optima for $N=3$. Top row: view from the North Pole. Bottom row: view from the
equator, facing an equatorial triangle.}
\label{fig:saddles}
\end{figure}

Besides the two maxima of Section~\ref{sec:three-small}, the three-triangle landscape has four other symmetric critical configurations with
closed-form angles. Recall from Section~\ref{sec:method} the contact angle $\theta_{\max}(q)$ of an arrangement $q$
(the three centers and spins, modulo a rotation of the sphere). Then:
\begin{itemize}
\item a \emph{local maximum} is an arrangement $q_0$ with $\theta_{\max}(q)\le\theta_{\max}(q_0)$ for every $q$ near
$q_0$; it is a \emph{strict} local maximum if the inequality is strict except for arrangements congruent to $q_0$;
\item a \emph{saddle} is a first-order stationary arrangement near which $\theta_{\max}$ takes values both larger and smaller than
$\theta_{\max}(q_0)$.
\item an \emph{anti-optimum} is a strict local minimum of $\theta_{\max}$ within a specified family. Here two of the
triangles are held fixed (the polar pair in the $C_s$ case, two upright equatorial triangles for the belt), and the
third triangle keeps its center fixed on the equator while its spin varies. Every change of that spin lets the
triangles grow larger before colliding, so this is the worst way to turn that triangle. It does not mean that $\theta$
itself is minimized.
\end{itemize}
A triangle with its center on the equator is \emph{tilted} if one vertex points along the equator, and
\emph{upright} if one vertex points due north or due south. Table~\ref{tab:n3crit} and Figure~\ref{fig:saddles}
show the four configurations.

\begin{table}[ht]
\centering
\caption{The critical configurations for $N=3$ \cite{ManN234}. ``Polar pair'' means two triangles sharing the
North Pole as a vertex and a meridian edge, as in Class~I.}
\label{tab:n3crit}
\small
\begin{tabular}{@{}llll@{}}
\toprule
configuration & role & $\theta$ & exact $\gamma=\cos\theta$ \\
\midrule
Class I, Class II & global maxima & $120\dg$ & $-1/2$ \\
polar pair + 1 tilted ($C_1$) & saddle & $118.26060233\dg$ & root of $4\gamma^4-8\gamma^3+4\gamma^2+2\gamma-1$ \\
3 tilted (equatorial ``turbine'', $C_{3h}$) & saddle & $114.93154690\dg$ & $-(1+\sqrt{33})/16$ \\
polar pair + 1 upright ($C_s$) & anti-optimum & $114.69498031\dg$ & root of $4\gamma^3-5\gamma^2+2\gamma+2$ \\
3 upright (equatorial belt, $C_{3v}$) & anti-optimum & $104.47751219\dg$ & $-1/4$ \\
\bottomrule
\end{tabular}
\end{table}

The quartic and cubic roots have explicit radical forms:
\begin{gather*}
\gamma_{\text{quartic}}=\frac{1-S-\sqrt{1-S^2+1/S}}{2},\qquad S=\sqrt{\frac13+\frac{A+4/A}{6}},\qquad A=\sqrt[3]{35+3\sqrt{129}},\\
\gamma_{\text{cubic}}=\frac{5-\sqrt[3]{487+36\sqrt{183}}-\sqrt[3]{487-36\sqrt{183}}}{12}.
\end{gather*}
The first saddle is the ``mountain pass'' between Class I and Class II. With the equatorial triangle held on the
equator, the tilted spin is the best one, but rolling the triangle off the equator toward either pole lets
$\theta$ increase again, toward Class I in one direction and Class II in the other. This is the tilted minimax saddle
theorem of \cite[Thm.~4.1]{ManN234}.

\paragraph{What Lean proves about the saddles.}
Lean has no function $\theta_{\max}$. The saddle theorems are therefore stated about explicit packings and their
contacts, in a form that implies the corresponding statements about $\theta_{\max}$.

\begin{theorem}[$N=3$ saddles, Lean, packing level]\label{thm:saddles}
For each of the two saddles of Table~\ref{tab:n3crit}, the configuration is an exact packing
(\code{n3Saddle1Packing}, at the unique root of the quartic in $(-1/2,0)$; \code{n3Saddle2Packing}, over
$\mathbb{Q}(\sqrt3,\sqrt{33})$), and:
\begin{enumerate}[label=(\alph*)]
\item \emph{First-order stationarity.} With positive multipliers on the active contacts (five for the $C_1$ saddle,
three for the turbine), a Farkas identity shows that every first-order motion of the three triangles that keeps the
linearized contacts feasible has nonnegative change in edge cosine, so it does not enlarge the triangles. The
linearized contacts are proved to be the derivatives of the actual contact functions along the motion.
\item \emph{Not a local maximum.} For every $\varepsilon>0$ there is a packing with strictly larger triangles whose
vertices are all within $\varepsilon$ of the saddle.
\item \emph{Not a local minimum.} Arbitrarily small turns of one triangle (an explicit family tending to the identity) already make it overlap a neighbor at the saddle angle.
\end{enumerate}
\end{theorem}

Those packing-level statements have Lean names
\code{saddle1\_farkas\_no\_first\_order\_increase}, \code{saddle2\_farkas\_no\_first\_order\_increase},
\code{saddle1\_linContact\_hasDerivAt}, \code{saddle2\_linContact\_hasDerivAt}, \code{saddle1\_not\_local\_max\_nearby},
\code{saddle2\_not\_local\_max\_nearby}, \code{saddle1\_not\_local\_min\_family}, and \code{saddle2\_not\_local\_min\_family}.
They are formalized in this repository in \code{lean/SphereTriangles/N3Saddles.lean}
(Lean $4.35.0$-rc2, no \code{sorry}, only the standard axioms).
One ingredient of (a) is not in Lean: that the listed contacts are \emph{all} the tight contacts.
That was checked by an exact SymPy computation over every vertex-edge pair. The reduced two-variable identities
behind the minimax picture are Lean theorems in \code{lean/SphereTriangles/N3Optimal.lean}
(\code{tilted\_opposite\_gradients\_and\_kkt}, \code{tilted\_first\_order\_V\_pos},
\code{tilted\_crease\_quadratic\_coeff\_neg}).

\paragraph{What Lean proves about the anti-optima.}
For the anti-optima the situation is weaker. Lean constructs the $C_{3v}$ belt as a packing
(\code{n3UprightEquatorialPacking}, at $\cos\theta=-1/4$). For the $C_s$ configuration Lean proves the closed form
(the cubic, its Cardano root, and a rational bracket: \code{antiOpt3\_cardano\_root\_identity},
\code{antiOpt3\_root\_rational\_bounds}), but it does not construct that configuration as a packing. Lean also proves
the algebraic identities used in the anti-optimality argument: the derivative identity along the equatorial slice
(\code{upright\_equatorial\_derivative\_identity}), the signs of the Hessian expressions at the origin
(\code{upright\_origin\_grad\_and\_hessian}), and the saddle identities at the critical spin
(\code{upright\_morse\_saddle\_at\_delta\_star}). What Lean does not prove is the anti-optimality property itself,
that every change of spin on the equatorial slice lets the triangles grow before they collide: the width function
used there is not a defined Lean function, and the theorems are identities about the paper's algebraic expressions,
not statements about packings. So anti-optimality is a non-Lean proof \cite{ManN234} whose algebra Lean checks.

\section{Five triangles}\label{sec:n5}

For $N=5$ the area bound gives $108\dg$ and the inscribed-circle bound gives $104.48\dg$. The truth is smaller.

\begin{definition}[The $N=5$ packing]\label{def:n5}
Let $\theta_5=\arccos(-1/7)$. The packing consists of:
\begin{itemize}
\item two \emph{polar} triangles $T_N$, $T_S$, centered at the poles, with vertices
$\bigl(\tfrac{\sqrt3}{2}\cos\tfrac{2\pi k}{3},\ \tfrac{\sqrt3}{2}\sin\tfrac{2\pi k}{3},\ \pm\tfrac12\bigr)$, $k=0,1,2$
(so $T_S$ is the mirror image of $T_N$ in the equator);
\item three \emph{equatorial} triangles $E_m=R_z(120\dg\,m)\,E_0$, $m=0,1,2$, where $R_z$ is rotation about the
$z$-axis and $E_0$ has vertices
\[
\Bigl(\tfrac{\sqrt3}{2},\tfrac12,0\Bigr),\qquad
\Bigl(\tfrac{\sqrt3}{8},-\tfrac58,\tfrac34\Bigr),\qquad
\Bigl(\tfrac{\sqrt3}{8},-\tfrac58,-\tfrac34\Bigr),
\]
and center $\bigl(\tfrac{\sqrt3}{2},-\tfrac12,0\bigr)$ on the equator.
\end{itemize}
\end{definition}

All coordinates lie in $\mathbb{Q}(\sqrt3)$. Every triangle has $\cos\theta=-1/7$, side $\cos a=-1/8$
($a\approx97.18\dg$), and circumradius exactly $60\dg$. The density is $\approx0.7961$. The symmetry group is
$C_{3h}$, generated by the rotation by $120\dg$ about the polar axis and the reflection in the equator.
Each polar triangle touches each equatorial triangle along part of an edge, so the contact graph is the complete
bipartite graph $K_{2,3}$ (6 touching pairs, 12 vertex-on-edge contacts). The equatorial triangles do not touch one
another (gaps of about $19.1\dg$), and the two polar triangles are $60\dg$ apart.

\begin{figure}[htbp]
\centering
\includegraphics[width=0.8\textwidth]{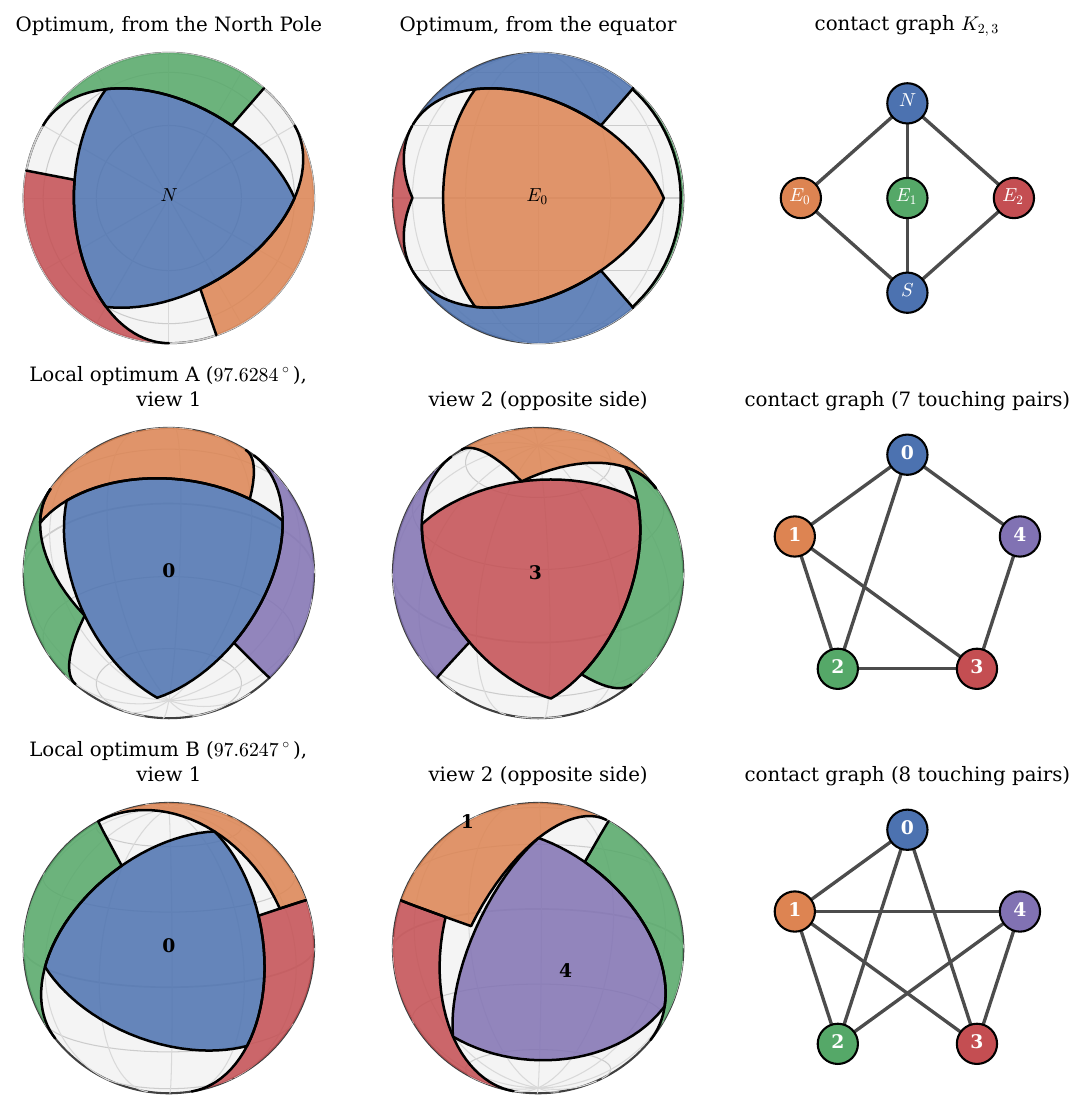}
\caption{$N=5$. Top: the packing of Definition~\ref{def:n5}, whose existence is a Lean theorem. The two polar triangles are
blue. Middle and bottom: the two asymmetric numerical local maxima, each seen from two opposite sides, with their
contact graphs (an edge joins two triangles that touch).}
\label{fig:n5}
\end{figure}

\begin{theorem}[$N=5$]\label{conj:n5}
Any packing of $5$ congruent equilateral triangles on $S^2$ has $\theta\le\theta_5=\arccos(-1/7)=2\arctan(2/\sqrt3)
\approx98.2132107017\dg$, and equality holds only for the packing of Definition~\ref{def:n5}, up to an orthogonal
transformation and relabeling (Figures~\ref{example2} and~\ref{fig:n5}).
\end{theorem}

This is a Lean theorem (Theorem~\ref{thm:n5lean}), proved as in Section~\ref{sec:method}, with the search run inside
Lean.

\begin{theorem}[$N=5$, Lean]\label{thm:n5lean}
The packing of Definition~\ref{def:n5} exists: the five triangles at $\cos a=-1/8$ have pairwise disjoint interiors
(\code{n5\_existence\_at\_optimal\_angle}, standard axioms only). No packing has $\cos a<-1/8$
(\code{n5\_no\_packing\_below}), and every packing at $\cos a=-1/8$ is congruent to this one up to an orthogonal
transformation and relabeling (\code{n5\_optimal}, in \code{lean/N5Native/Optimal.lean}). A packing with edge
cosine $q$ exists if and only if $-1/8\le q<1$ (\code{n5\_nonempty\_iff}). The last three statements also depend on
$8{,}108$ computations certified with \code{native\_decide}.
\end{theorem}

The Lean statements are about a packing \code{FiveTrianglePacking q}, five triangles with common edge cosine $q$ and
pairwise disjoint open interiors, and are phrased in the edge cosine, not in $\theta$. The constant
\code{optimalCosEdge} equals $-1/8$. The bound says that \code{FiveTrianglePacking q} is empty for every
$q<-1/8$; with existence at $-1/8$ this is the same as $\cos a\ge-1/8$, that is, $\theta\le\theta_5$.
Congruence is \code{CongruentPacking}: a map of $\mathbb{R}^3$ preserving inner products (a map in $\mathrm{O}(3)$),
a permutation of the five triangles, and a permutation of the vertices of each triangle. The verbatim Lean
statements are quoted in the $N=5$ manuscript~\cite{ManN5}. On 22 November 2026,
\code{leanchecker -v --fresh N5Native.Optimal} (Lean 4.35.0-rc2) replayed the module containing these theorems,
together with its import tree, through the Lean kernel on one machine (exit 0). It accepts each
\code{native\_decide} step as an axiom and does not re-run the compiled checks.

The proof has the steps of Section~\ref{sec:method}. A global search shows that every packing at $\cos a=-1/8$,
written in suitable coordinates, lies within $6\dg$ of the maximum; kernel-checked interval certificates take it from
there into the $2.65\dg$ cube. Finally, the certificate of Step~2 forces displacement $0$
(\code{local\_uniqueness\_from\_positivstellensatz}). Shrinking the triangles of a packing with $\cos a<-1/8$ about their
centers gives a packing at $\cos a=-1/8$ whose triangles do not touch, which the uniqueness rules out.
\code{native\_decide} asks Lean to compile a Boolean function and run it. The theorem then trusts the Lean compiler,
the C compiler and the hardware, in addition to the kernel. The statements \code{n5\_sharp\_upper\_bound} and
\code{n5\_uniqueness\_at\_optimal\_angle}, which assume a hypothesis \code{hRed : GlobalToLocalReduction}, also hold
with that hypothesis proved (\code{n5\_hRed}).

\paragraph{The local certificate.}
Near the maximum, the $12$ contacts give $12$ inequalities $g_j(x)\ge0$, where $x\in\mathbb{R}^{12}$ is the displacement
from the maximum. At the maximum there are positive KKT multipliers $\lambda=(1,1,1,1,1,1,6,6,6,6,6,6)$, but the
constraints have a one-dimensional flex, so first order is not enough. Explicit multipliers $\Lambda(x)$, positive
throughout a $3\dg$ box, make $\Lambda(x)\cdot g(x)$ strictly negative for every $x\ne0$ in the box. The quadratic identity
is exact over $\mathbb{Q}(\sqrt3)$, and the remainder terms are bounded rigorously in \code{n5\_local.py}. This certificate is
not affected by the error described next.

\paragraph{The global search, and an error found by Lean.}
An arrangement of five triangles modulo rotation is described by $12$ numbers. The search covers the space by boxes
and discards those in which some pair must overlap, leaving a collar around the maximum and its symmetric copies.
A first implementation of this search, in Python, had a sign error in one pruning rule (the upper root of a
trigonometric bound on one coordinate), which could cut a box below the true root and so discard feasible
arrangements. A Lean replay of its leaves found the error. The proof below does not use that program.

The search is now part of the Lean proof. Its root box over the four other triangle centers is split once; one half
is a single computation, and the other is cut by an explicit tree of splits into $8{,}107$ cells. For each cell a
floating-point planner proposes splits and pruning rules, and a checker using interval arithmetic on $64$-bit
integers, whose soundness is proved in Lean, accepts or rejects each proposal. The planner is not trusted. Each cell
is a \code{native\_decide} theorem, and the kernel checks that the cells cover the box. The cell computations took
about $556$ core-hours on five machines, about $25.6$ hours of wall time.

\paragraph{Two other local maxima.}
Numerical optimization from hundreds of random starts converged to only three arrangements
(Figure~\ref{fig:n5}). Besides the maximum (about $73\%$ of the runs), there are two asymmetric arrangements
(symmetry group $C_1$), each with $12$ vertex-on-edge contacts:
\begin{itemize}
\item \textbf{local maximum A}, $\theta\approx97.6283722\dg$, a ``$4+1$ band'' with $7$ touching pairs;
\item \textbf{local maximum B}, $\theta\approx97.6247189\dg$, whose contact graph is $K_5$ minus two edges
($8$ touching pairs).
\end{itemize}
These are numerical local maxima of the contact angle; we have not certified them. They are only about
$0.6\dg$ below the maximum, which is one reason the global proof needs a careful computer search.

\section{Six triangles}\label{sec:n6}

For $N=6$ the area bound is $100\dg$. The maximal packing does not have a simple closed form.

\begin{definition}[The $N=6$ packing]\label{def:n6}
Three \emph{upper} triangles $U_0,U_1,U_2$ have their centers at latitude $+31.1078\dg$ and longitudes $0\dg$,
$120\dg$, $240\dg$. Three \emph{lower} triangles $L_0,L_1,L_2$ have their centers at latitude $-31.1078\dg$ and
longitudes $67.5888\dg$, $187.5888\dg$, $307.5888\dg$. Each lower triangle is the image of an upper triangle
under a half-turn about a horizontal axis. The common angle is
\[
\theta^*_6 \approx 96.0002279457552031\dg,
\]
where $\gamma=\cos\theta^*_6\approx-0.1045324$ is the unique root in $(-1,0)$ of the irreducible degree-$12$ polynomial
\[
192\gamma^{12}+704\gamma^{11}+16\gamma^{10}-2528\gamma^9-1356\gamma^8+2694\gamma^7+2151\gamma^6-404\gamma^5-523\gamma^4+26\gamma^3+61\gamma^2-4\gamma-1.
\]
\end{definition}

This is a \emph{twisted triangular antiprism}. In an untwisted antiprism, such as the octahedron, the lower centers
would sit exactly halfway between the upper ones ($60\dg$ offset). Here they are turned an extra $7.59\dg$, and the
triangles are also turned about their own centers by an amount fixed by the contact conditions. The symmetry group
is the dihedral rotation group $D_3$ of order $6$ (a three-fold axis and three two-fold axes, but no mirror), so the
packing is chiral and its mirror image is a second, equally good packing. Each triangle touches four others: the
contact graph is the octahedron graph, with $12$ touching pairs and $18$ vertex-on-edge contacts. The density is
about $0.90001$.

\paragraph{The theorem.}
In version~1 of this paper the $D_3$ packing was only a certified local maximum, and global maximality was open.
It is now a theorem, proved in Lean modulo \code{native\_decide} \cite{ManN6}.

\begin{theorem}[$N=6$ triangles, Lean modulo \code{native\_decide}, \code{c} and \code{iv} trust models]\label{thm:n6}
$\theta^*(6)=\theta^*_6\approx96.0002279457552\dg$. More precisely:
\begin{enumerate}[label=(\alph*)]
\item the $D_3$ packing of Definition~\ref{def:n6} is a packing of six congruent equilateral triangles with interior
angle $\theta^*_6$;
\item for $60\dg<\theta<180\dg$, a packing of six congruent equilateral triangles with interior angle $\theta$ exists if
and only if $\theta\le\theta^*_6$;
\item every packing of six congruent equilateral triangles with interior angle $\theta^*_6$ is congruent to the $D_3$
packing, by an isometry of the sphere (proper or improper), a relabeling of the triangles, and a relabeling of the
vertices of each triangle.
\end{enumerate}
\end{theorem}

The Lean statements are \code{N6.n6\_main} (existence, the bound, and uniqueness), \code{N6.n6\_nonempty\_iff} (a
packing with edge cosine $q$ exists if and only if $q^*\le q<1$, where $q^*=\gamma/(1-\gamma)$ is the edge cosine at
$\theta^*_6$), and \code{N6.n6\_angle} (the angle form (b)), in the file \code{lean-n6/N6/Statement.lean}. In Lean,
$\theta^*_6$ is defined as the unique solution, in an explicit small box, of the contact equations of the $D_3$
packing together with a fold condition; existence and uniqueness of that solution is a Krawczyk test. Lean proves
$96.0002279456\dg<\theta^*_6<96.0002279459\dg$. The further digits, and the degree-$12$ polynomial of
Definition~\ref{def:n6}, come from an independent arbitrary-precision computation and are not used in the formal
proof. The Lean sources contain no \code{sorry} and no custom axioms. The theorems have been verified end to end in
Lean~4.36.0 in two trust models, the fast \code{c} model and the higher-trust \code{iv} model, both modulo
\code{native\_decide} (see the paragraph on trust models below).

The proof has the shape described in Section~\ref{sec:method}.
\begin{itemize}
\item \emph{Global step.} At an angle $\theta_t$ just below $\theta^*_6$ (a specific binary64 number within
$10^{-10}$ of it), every packing is, after a normalization, within $2.5\dg$ of a copy of the $D_3$ packing in the
positions of all six triangle centers. This is an interval branch-and-bound over a $15$-dimensional box, with
outward-rounded arithmetic. Its certificates (about $2.9$~GB, regenerated byte for byte by a script in the
repository) are replayed in Lean by $772$ of the \code{native\_decide} checks.
\item \emph{Local step.} Near the $D_3$ packing there is no other packing at $\theta^*_6$. A second interval
certificate covers a collar around the $D_3$ packing (one \code{native\_decide} check). On a small box at the center
the configuration has a first-order flex, as for $N=5$: the $18$ contact constraints have rank $14$ in a
$15$-dimensional space. There a multiplier (Positivstellensatz-type) identity with a third-order Taylor estimate and
a positive-definiteness check, checked in Lean, shows that no other packing exists.
\item \emph{Combination.} A shrinking argument carries the global step from $\theta_t$ to every
$\theta\ge\theta^*_6$, and the local step then gives (b) and (c).
\end{itemize}
The geometry, the reductions, the soundness of the checkers, the center argument, the shrinking argument, and the
assembly are ordinary kernel-checked Lean proofs. The floating-point local analysis of version~1
(\code{n6\_local.py}) and the unfinished global search \code{n6\_far.py} are superseded and are not used. The Lean
project (Lean~4.36, Mathlib, and realfp at a pinned commit) is in the repository folder \code{lean-n6/}; the
certificates, the scripts that rebuild them, and the replication instructions are in \code{n6/} and in \cite{ManN6}.

\paragraph{Trust models.}
The interval library realfp distinguishes four CPU trust models for checking certificates, called \code{kernel},
\code{lean}, \code{iv}, and \code{c} (\code{docs/TRUST\_MODELS.md} in
\url{https://github.com/schlafly1/realfp}), listed here from the highest trust to the lowest. In \code{kernel}, Lean's
kernel itself checks the certificate (\code{decide +kernel}), and nothing is trusted beyond the kernel and the three
standard axioms. In \code{lean}, a pure-Lean checker with pure-Lean arithmetic runs under \code{native\_decide}, and no
C code runs. In \code{iv}, a pure-Lean checker runs under \code{native\_decide} but calls realfp's C \code{Interval64}
scalar kernels for interval arithmetic, so no C grid checker is trusted. In \code{c}, a C grid checker and the C
interval kernels run under \code{native\_decide}. The theorem statement is the same at every tier; the tier decides
only which code checks the certificates, so a reader can choose a faster verification or a slower one with higher
trust \cite{ManN6}.

On the \code{main} branch, the theorems \code{N6.n6\_main}, \code{N6.n6\_nonempty\_iff}, and \code{N6.n6\_angle} are
checked in the \code{c} trust model, by realfp's C grid checkers and C interval kernels. For each of them,
\code{\#print axioms} lists $826$ axioms: \code{propext}, \code{Classical.choice}, \code{Quot.sound}, and $823$
axioms recording \code{native\_decide} evaluations. The build of the global campaign
(\code{RealFPGridN6NDFull}) took $69$~min on $2$ threads, about $2.3$ CPU hours. So in the \code{c} model
Theorem~\ref{thm:n6} has the same status as the theorem for five triangles: besides the Lean kernel, it trusts the
Lean compiler, the C compiler, the compiled C grid checkers and interval kernels of realfp (reached through
\code{implemented\_by}), the C math library, and the hardware.

The same statements have also been verified end to end in the higher-trust \code{iv} trust model. The \code{iv} theorems are
\code{N6.n6\_main\_pureC}, \code{N6.n6\_nonempty\_iff\_pureC}, and \code{N6.n6\_angle\_pureC}, in the file
\code{lean-n6/N6Pure/MainC.lean} (branch \code{wip-lean-n6-pure-global}, commit \code{7d8d02d}, Lean~4.36.0, realfp
\code{e1cf52c}; now merged into \code{main}). There pure-Lean checkers walk the certificates and call only realfp's C
\code{Interval64} kernels, with the portable backend \code{Interval64.Directed.backendId () = 1} (round-to-nearest
plus an exact error term). The run was split across two $20$-core aarch64 machines, \code{spark} and \code{gx10}:
the compiled outputs of
\code{gx10} were copied back to \code{spark}, where a check with \code{lake build --no-build} confirmed that no shard
was rebuilt. The whole \code{iv} verification took $16$~h $20$~min of wall time and about $420.0$ CPU hours, with
peak resident memory $3.98$~GiB. For each of the three \code{iv} theorems, \code{\#print axioms} reports $829$
axioms: the three standard axioms and $826$ \code{native\_decide} axioms; the local theorem
\code{N6.local\_L25\_pureC} reports $29$ axioms (the three standard axioms and $26$ \code{native\_decide} axioms).
There is no \code{sorryAx} and no GPU axiom, and no C grid checker is involved.

The \code{lean} trust model, with the theorems \code{N6.n6\_main\_pureLean} and its companions built so that no C
code runs, is implemented but not yet completed; it is estimated at about $3{,}860$ CPU hours. The \code{kernel}
tier remains open because the certificate trees are too large. In all models, the certificates are inputs to the
checkers, not trusted components: a wrong certificate makes a check return \code{false} and the build fail.

\section{Four squares}\label{sec:sq4}

\begin{figure}[htbp]
\centering
\includegraphics[width=0.36\textwidth]{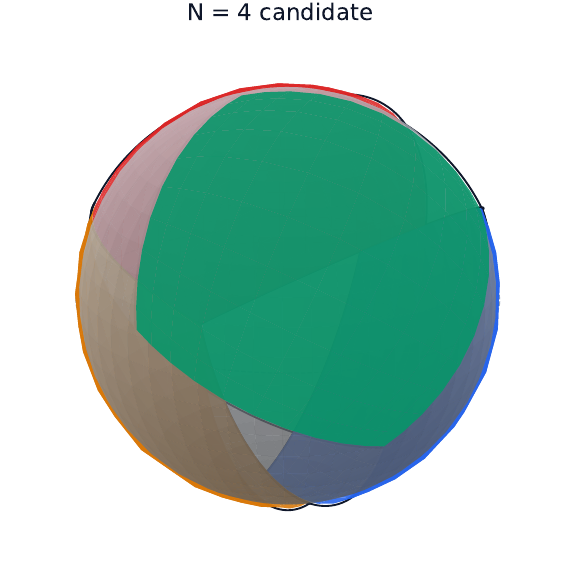}
\caption{Four squares at $R_0=\arctan\sqrt{1+\sqrt5}$, the exact $D_{2d}$ packing.
It is the unique maximal packing of four squares (Theorem~\ref{thm:sq4exact}).}
\label{fig:sqn4}
\end{figure}

For four squares the optimal radius is
\[
R_0=\arctan\sqrt{1+\sqrt5}\approx60.9306\dg,\qquad \cos^2R_0=\sqrt5-2 .
\]
Let $\tau=(\sqrt5-1)/2$. In the packing, square~$0$ has vertices $(a,b,-a)$, $(-f,-g,-e)$, $(-e,-g,-f)$, and
$(-a,b,a)$ with $a=\tau/\sqrt2$ and $b=\sqrt\tau$ (the remaining coordinates are given in \cite{ManSquares}), and squares
$1,2,3$ are its images under $\mathrm{diag}(1,-1,-1)$, $\mathrm{diag}(-1,1,-1)$, and $\mathrm{diag}(-1,-1,1)$. The vertices lie
in $\mathbb{Q}(\sqrt2,\sqrt\tau)$, the symmetry group is $D_{2d}$ of order $8$ (its rotation subgroup is the Klein four-group $D_2$), and every pair of squares meets along their
sides (two pairs share a whole side, and each of the other four pairs shares part of one), with $24$ active vertex-on-plane contacts (Figure~\ref{fig:sqn4}).

\begin{proposition}\label{prop:sq4lower}
These four squares are regular of circumradius $R_0$ and have pairwise disjoint interiors. Hence $R_0\le R^*_4(4)$.
\end{proposition}

This is checked exactly by \code{n4\_upper\_exact.py} in $\mathbb{Q}(\sqrt2,\sqrt\tau)$, deciding the signs of nonzero
quantities with a $200$-bit enclosure. It is not a Lean theorem.

\begin{computationalresult}[$N=4$ squares, interval search]\label{thm:sq4}
No packing of four congruent regular squares of circumradius
$\mathrm{fl}(R_0)+0.01=1.0734400235777521$ radians was found by the interval
branch-and-bound described below. Together with the paper lemmas that shrinking
preserves a packing and that the set of packings is closed, this is evidence for
\[
R_0\le R^*_4(4)<\mathrm{fl}(R_0)+0.01,
\]
where $\mathrm{fl}(R_0)$ is the IEEE-754 double value of $\arctan\sqrt{1+\sqrt5}$.
We do not state this Python result as a theorem. Theorem~\ref{thm:sq4exact} below proves exact optimality in Lean.
\end{computationalresult}

The search, in \code{n4\_bb\_iv.py}, accepts a kill only after an \code{mpmath.iv}
interval test. It finished in three passes ($44{,}399{,}176$, $25{,}117{,}144$,
and $2{,}793{,}246$ nodes) with no survivor on the last pass. A chain verifier
checks the partition and the nesting of survivors but does not replay the kills,
and there is no per-leaf certificate. The argument also uses non-Lean lemmas (the
motion lemma, the cap inequality, Tammes' theorem for four points, the symmetry
reductions, monotonicity, and compactness) and a trusted interval library. One
interval routine, \code{ivsmax}, subtracts the test radius in floating point
before the interval sine; no enclosure of that subtraction, and no error bound
showing that it cannot affect a discarded box, has been supplied. A one-line
outward widening has not been rerun. For this reason we stop short of a theorem,
without suggesting that the bound is false. The search is not checked in Lean. A
separate local interval collar around the candidate, of weighted radius
$\rho_w\approx0.01617$, is recorded in the repository, but
Result~\ref{thm:sq4} does not use it.

\paragraph{The exact theorem.}
In version~1 of this paper, and in the first Lean attempt, only the bound $R^*_4(4)<R_0+1/100$ was known: the Lean
bound of that attempt (\code{lean-realfp}) assumed a paper \emph{gauge lemma} and proved only that
$R_0\le R^*_4(4)<R_0+1/100$, and exact maximality was a conjecture. The exact statement is now a theorem, proved
unconditionally in Lean~4.36.0, in the library \code{lean-n4} \cite{ManSq4Cert}.

\begin{theorem}[$N=4$ squares, Lean modulo \code{native\_decide}, \code{lean} trust model]\label{thm:sq4exact}
$R^*_4(4)=R_0=\arctan\sqrt{1+\sqrt5}\approx60.9306\dg$. More precisely:
\begin{enumerate}[label=(\alph*)]
\item the $D_{2d}$ packing described above is a packing of four congruent regular spherical squares of circumradius
$R_0$;
\item no packing of four congruent regular spherical squares has circumradius $R$ with $R_0<R<\pi/2$;
\item every packing at circumradius $R_0$ is congruent to that packing: there is an orthogonal map of $\mathbb{R}^3$,
a relabeling of the four squares, and a relabeling of the four vertices of each square that carry it to the $D_{2d}$
packing.
\end{enumerate}
\end{theorem}

Uniqueness at $R_0$ includes local optimality and local uniqueness: every packing sufficiently close to the $D_{2d}$
packing has circumradius at most $R_0$, and every packing at $R_0$ near it is congruent to it. In Lean,
Theorem~\ref{thm:sq4exact} is \code{FourSqExact.n4\_exact\_unconditional}, which is \code{n4\_main} applied to
\code{FourSqExact.n4\_exact\_facts}. The $(s,t)$ form \code{four\_squares\_exact} adds that a packing at circumradius
$R_0$ has inradius parameters $(s,t)=(s(R_0),t(R_0))$. The Lean proof also proves the gauge reduction, so no paper
lemma is assumed, and the existence statement (a) is proved in Lean as part of the same theorem.

The proof has four computer certificates, joined by reductions that are proved in Lean \cite{ManSq4Cert}.
\begin{itemize}
\item \emph{Gauge and shrink.} Every packing is moved by an isometry, a relabeling, and quarter-turns of the frames
into a nine-dimensional gauge domain, with a closest pair of centers labeled $(0,1)$. A packing at circumradius
$R\ge R_0$ is also a packing at $R_0$ and at the test radius $R_d=R_0-10^{-10}$.
\item \emph{Global cover at $R_d$.} The gauge domain is split into $4096$ chunks. Each box is closed by one of five
tests: minpair, cap, a pair-table overlap, a boundary-point overlap, or the collar test, which says that the whole
box lies within body distance $0.15$ of the $D_{2d}$ packing. The global cover tree has $551{,}233{,}372$ nodes and
$2.32$~GB of certificates.
\item \emph{Local shell.} In body coordinates around the $D_{2d}$ packing at $R_0$, a weighted-leaf tree excludes
every packing with body distance $\rho$ in $[0.0212,\,0.15]$ ($77{,}745$ nodes).
\item \emph{Center ball.} Every packing at $R_0$ with $\rho\le0.0212$ is the $D_{2d}$ packing. This is proved in pure
Lean from exact data in $\mathbb{Z}[\sqrt2,\sqrt\tau]$ and $19$ rational $LDL^{\mathsf T}$ certificates checked by the
kernel.
\end{itemize}
For uniqueness, a packing at $R_0$ is shrunk to $R_d$ and gauged; the global cover puts it in the collar, and the
shell and center ball show that it is congruent to the $D_{2d}$ packing. For global optimality, a packing at
$R>R_0$ shrinks to a packing at $R_0$, which is congruent to the $D_{2d}$ packing, and that packing is tight:
enlarging it makes a shared vertex an interior point of two squares.

\paragraph{Formal verification and trust.}
We keep three levels of evidence separate.
\begin{itemize}
\item \emph{Lean, standard axioms only.} The geometry, the gauge reduction, the assembly, and the soundness of all
certificate checkers are proved with \code{propext}, \code{Classical.choice}, and \code{Quot.sound} only: $113$
audited theorems, with no \code{sorry}, no custom \code{axiom}, and no \code{native\_decide}.
\item \emph{Lean modulo \code{native\_decide}, \code{lean} trust model.} The certificate data are embedded with
\code{include\_str} and checked by the proved checkers through \code{native\_decide}. This replay is in the
\code{lean} trust model of realfp (\code{docs/TRUST\_MODELS.md} in \url{https://github.com/schlafly1/realfp}): the
checkers are written entirely in Lean~4 and use integer arithmetic only, and the library \code{lean-n4} contains no
\code{@[extern]} declaration, no C or FFI call, and no import of a realfp module. So the proof trusts Lean's kernel
and the Lean compiler, but no C code; only the \code{kernel} tier, in which Lean's kernel itself checks the
certificates, has higher trust. A parallel replay on \code{spark} (a $20$-core aarch64 machine) compiled every module
with no errors and no warnings, in $3$~h $53$~min $19$~s of wall time, with peak resident memory $3.06$~GiB. For both
\code{FourSqExact.n4\_exact\_unconditional} and \code{FourSqExact.n4\_exact\_facts}, \code{\#print axioms} reports
exactly $718$ axioms: the three standard axioms and $715$ \code{native\_decide} axioms, and no other axiom, in
particular no \code{sorryAx}.
\item \emph{Outside Lean.} The certificates were produced by C and Python interval programs (\code{n4-exact}), and
the standalone C checkers \code{n4global\_check.c} and \code{n4shell\_check.c} give a fast independent check of the
same certificates outside Lean. These checks are not Lean proofs, and the Lean theorem does not depend on them.
\end{itemize}
The Lean library is \code{lean-n4/}, and the certificate producers are in \code{n4-exact/}; see \cite{ManSq4Cert}.

\section{Packings of a hemisphere and of the projective plane}\label{sec:rp2}

\subsection{Triangles in a hemisphere}\label{sec:hemi}

We consider a related problem of packings where all the polygons lie in a hemisphere. We give a simple proof that $90\dg$ triangles in a hemisphere are maximal, realizing half of the octahedral picture.

\begin{theorem}[Hemisphere packings]\label{thm:hemi}
Pack $N$ congruent equilateral spherical triangles, with disjoint interiors, into a closed hemisphere. The
supremum of the possible interior angles $\theta$ is $180\dg$ for $N=1$ and $90\dg$ for $N=2,3,4$. For $N=2,3,4$ the
value $90\dg$ is attained.
\end{theorem}

\begin{figure}[htbp]
\centering
\includegraphics[width=0.85\textwidth]{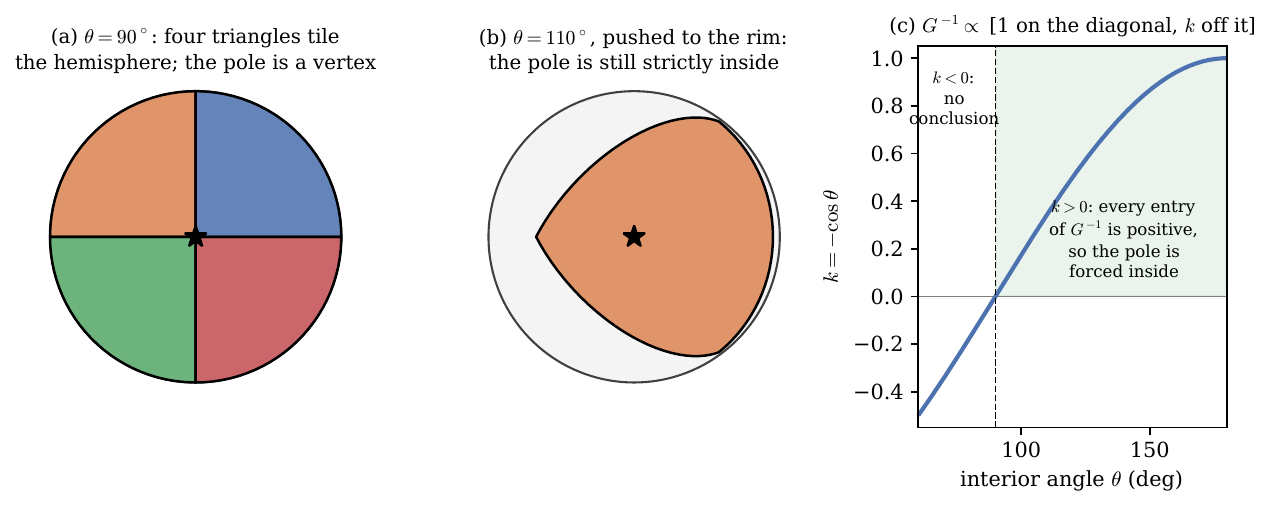}
\caption{The hemisphere seen from its pole (star). (a) At $\theta=90\dg$, four triangles tile the hemisphere and the pole
is a shared vertex. (b) A triangle with $\theta=110\dg$ pushed until it touches the rim still contains the pole
strictly inside. (c) The off-diagonal entries of $G^{-1}$ have the sign of $k=-\cos\theta$, which is positive exactly
when $\theta>90\dg$.}
\label{fig:hemi}
\end{figure}

The key is the following lemma, illustrated in Figure~\ref{fig:hemi}.

\begin{lemma}[Pole containment]\label{lem:pole}
Let $T$ be an equilateral spherical triangle with $\theta>90\dg$ contained in the closed hemisphere
$H_p=\{x\in S^2: p\cdot x\ge0\}$ with pole $p$. Then $p$ lies in the interior of $T$.
\end{lemma}

\begin{proof}
Let $v_1,v_2,v_3$ be the vertices of $T$ and put $k=-\cos\theta$, so $0<k<1$. By \eqref{eq:trig} the vertices satisfy
$v_i\cdot v_j=\cos a=\gamma/(1-\gamma)=-k/(1+k)$ for $i\ne j$. So the vertex Gram matrix $G=(v_i\cdot v_j)$ is
$(1-\sigma)I+\sigma J$ with $\sigma=-k/(1+k)$, where $J$ is the all-ones matrix, and a direct computation gives
\[
G^{-1}=\frac{1+k}{(1+2k)(1-k)}\begin{pmatrix}1&k&k\\ k&1&k\\ k&k&1\end{pmatrix}.
\]
For $\theta>90\dg$ every entry of $G^{-1}$ is strictly positive. The vertices form a basis of $\mathbb{R}^3$, so we can write
$p=\alpha_1v_1+\alpha_2v_2+\alpha_3v_3$. Taking dot products with $v_j$ gives $G\alpha=h$, where $h_j=p\cdot v_j$.
Since $T\subset H_p$, every $h_j\ge0$, and $h\ne0$ because $p\ne0$. Hence $\alpha=G^{-1}h$ has every component strictly
positive: $\alpha_i\ge\frac{(1+k)k}{(1+2k)(1-k)}\sum_j h_j>0$. A point that is a positive combination of all three
vertices lies in the interior of the cone spanned by them, so $p$ lies in the interior of $T$.
\end{proof}

At $\theta=90\dg$ we have $k=0$ and $G=I$, and the conclusion fails in the expected way: the four octants of the
northern hemisphere all have the North Pole as a vertex, on the boundary rather than in the interior.

\begin{proof}[Proof of Theorem~\ref{thm:hemi}]
For $N=1$, a triangle centered at the pole has circumradius less than $90\dg$ for every $\theta<180\dg$, so it fits.
For $N\le4$, the four octants of the hemisphere (Figure~\ref{fig:hemi}a) tile it with $\theta=90\dg$, so $90\dg$ is
attained for $N=2,3,4$. Conversely, suppose $N\ge2$ and $\theta>90\dg$. By Lemma~\ref{lem:pole}, every triangle
contains the pole in its interior, so two of them would overlap. Hence $\theta\le90\dg$. (For $N=4$ this also follows
from area: $4(3\theta-\pi)\le2\pi$.)
\end{proof}

For $N=4$ the maximal packing tiles the hemisphere. For $N=2$ and $N=3$ the maximal packings have gaps, and they are
not unique: with two or three octants sharing the pole as a vertex, there is room to rotate one octant about the pole
without meeting the others, so there is a continuous family of maximal packings that are not congruent to one
another. The pole can also lie in the relative interior of an edge of an octant (of one octant when $N=3$, of one or
both when $N=2$), which can then slide along the great circle of that edge. In particular, in any packing of the sphere with $\theta>90\dg$, every closed hemisphere contains at most one
whole triangle.

\subsection{Triangles in the Projective Plane}

The real projective plane $\RP$ is the sphere with antipodal points identified. A triangle in $\RP$ is the image of a
spherical triangle $T$ (which lies in an open hemisphere), and it lifts to the two triangles $T$ and $-T$. Packing $\RP$
is therefore the same as packing $S^2$ symmetrically.

\begin{definition}\label{def:rp2}
An \emph{$\RP$ packing} of $N$ triangles is a list $T_1,\dots,T_N$ of congruent equilateral spherical triangles such
that the $2N$ triangles $\pm T_1,\dots,\pm T_N$ have pairwise disjoint interiors. Equivalently, an antipodally symmetric
packing of $S^2$ by $2N$ triangles. (The interiors of $T$ and $-T$ are always disjoint, because $T$ lies in an open
hemisphere.) Let $\theta^*_{\RP}(N)$ be the supremum of the interior angles of such packings.
\end{definition}

In Lean this is the structure \code{RP2Packing N q} (edge cosine $q$) in \code{lean/RP2/Basic.lean}. The antipode
\code{RP2.neg} lists the vertices of $-T$ as $(-v_0,-v_2,-v_1)$, so that the orientation stays positive, and
\code{RP2Packing.lift} with \code{lift\_disjoint} gives the $2N$-triangle packing of $S^2$. The area bound
\eqref{eq:area} applied to $2N$ triangles gives
\begin{equation}\label{eq:rp2area}
\theta^*_{\RP}(N)\le 60\dg+\frac{120\dg}{N}.
\end{equation}
This is $180\dg$, $120\dg$, $100\dg$, $90\dg$ for $N=1,2,3,4$, about $73.33\dg$ ($=11\pi/27$) for $N=9$, and $72\dg$ for $N=10$.
It is sharp for $N=4$ (the octahedron) and $N=10$ (the icosahedron), whose face sets are antipodally symmetric,
but not for $N=2,3$. The regular tetrahedron is not centrally symmetric and gives no $\RP$ packing. Table~\ref{tab:rp2}
summarizes the results of this section. All Lean files are in \code{lean/RP2}.

\begin{table}[ht]
\centering
\caption{Packings of $\RP$ by $N$ congruent equilateral triangles. ``Lean'' means a Lean~4 theorem with no
\code{sorry} that depends only on Lean's standard axioms.}
\label{tab:rp2}
\small
\begin{tabular}{@{}l >{\raggedright\arraybackslash}p{2.8cm} >{\raggedright\arraybackslash}p{4.2cm} >{\raggedright\arraybackslash}p{5.3cm}@{}}
\toprule
 & value & packing & how it is known \\
\midrule
$N=1$ & $\theta^*_{\RP}=180\dg$, not attained & degenerate: a hemisphere and its antipode & Lean (\code{rp2\_n1}, \code{rp2\_n1\_degenerate}) \\
$N=2$ & $\theta^*_{\RP}=90\dg$ & two octants in adjacent quarter-lunes; shared or mixed type, each triangle free to spin & Lean: bound, classification, converse (Thms.~\ref{thm:rp2n2}, \ref{thm:rp2n2class}) \\
$N=3$ & $\theta^*_{\RP}=90\dg$ & fans, hybrids, and pinwheels; not unique & Lean: bound, pairwise characterization and converse, classification into the three types, each type attained (Thms.~\ref{thm:rp2n3}, \ref{thm:rp2n3class}); dimensions of the families numerical \\
$N=4$ & $\theta^*_{\RP}=90\dg$ & regular octahedron, unique & Lean (Thm.~\ref{thm:rp2n4}) \\
$N=9$ & conjectured $72\dg$ & icosahedron minus one antipodal pair of faces & conjecture. The area bound gives only $11\pi/27\approx73.33\dg$ \\
$N=10$ & $\theta^*_{\RP}=72\dg$ & regular icosahedron, unique & Lean: bound and attainment (Thm.~\ref{thm:rp2n10}); uniqueness (Thm.~\ref{thm:rp2n10unique}), not Lean \\
\bottomrule
\end{tabular}
\end{table}

\paragraph{One triangle.}
\begin{theorem}[$N=1$, Lean]\label{thm:rp2n1}
Every equilateral spherical triangle $T$, of any angle $\theta\in(60\dg,180\dg)$, is an $\RP$ packing by itself, so
$\theta^*_{\RP}(1)=180\dg$, and the supremum is not attained by a nondegenerate triangle. In the degenerate convention of
Section~\ref{sec:intro}, in which a hemisphere is regarded as a polygon with its vertices on the boundary circle, a
hemisphere and its antipodal hemisphere have disjoint interiors and cover every point off the
common boundary circle.
\end{theorem}

These are \code{rp2\_n1} and \code{rp2\_n1\_degenerate} in \code{N1.lean}. The first gives an explicit triangle for
each edge cosine $q\in(-1/2,1)$ and the bound $q>-1/2$ for every triangle.

\paragraph{Two triangles.}
The key step is an elementary lemma about a triangle in a lune of angle at most $90\dg$.

\begin{lemma}[Quarter-lune lemma, Lean]\label{lem:lune}
Let $u,w$ be unit vectors with $u\cdot w\le0$, and let a spherical triangle have vertices $v_0,v_1,v_2$ with
$u\cdot v_k\ge0$ and $w\cdot v_k\ge0$ for all $k$. Then $v_i\cdot v_j\ge0$ for some $i\ne j$. In particular an
equilateral triangle in a lune of angle at most $90\dg$ has edge cosine $\ge0$, that is, $\theta\le90\dg$.
\end{lemma}

\begin{proof}[Proof sketch]
If $u\cdot w=-1$, then $w=-u$ and all three vertices lie on the great circle $u^\perp$, which is impossible for a triangle.
Otherwise put $n=u\times w$. For all $x,y$,
\[
\bigl(1-(u\cdot w)^2\bigr)\,x\cdot y=(n\cdot x)(n\cdot y)+(u\cdot x)(u\cdot y)+(w\cdot x)(w\cdot y)
-(u\cdot w)\bigl[(u\cdot x)(w\cdot y)+(w\cdot x)(u\cdot y)\bigr].
\]
For two vertices, every term after the first is $\ge0$. Among the three numbers $n\cdot v_k$, two have the same sign, and
for that pair the first term is $\ge0$ too.
\end{proof}

This is \code{lune\_pair\_nonneg} in \code{N2Bound.lean}, proved from the displayed Gram identity (\code{gram\_identity}).

\begin{theorem}[$N\ge2$ bound, Lean]\label{thm:rp2n2}
Every $\RP$ packing of $N\ge2$ triangles has $\theta\le90\dg$ (edge cosine $\ge0$), and two coordinate octants that are not
antipodal attain $\theta=90\dg$. Hence $\theta^*_{\RP}(2)=\theta^*_{\RP}(3)=\theta^*_{\RP}(4)=90\dg$.
\end{theorem}

\begin{proof}[Proof sketch]
Two triangles with disjoint interiors are separated by a great circle (\code{exists\_separating\_unit\_normal}, by
Hahn--Banach). Separate $T_1$ from $T_2$ by $u^\perp$, so that $T_1$ and $-T_2$ lie in the hemisphere $u\ge0$, and then
separate $T_1$ from $-T_2$ by $w^\perp$. Then $T_1$ lies in the lune $\{u\ge0,\,w\ge0\}$ and $-T_2$ in the lune
$\{u\ge0,\,w\le0\}$. The two lunes have angles adding up to $180\dg$, so one of them has angle at most $90\dg$, and
Lemma~\ref{lem:lune} applies to the triangle in it. For $N>2$, restrict to two triangles.
\end{proof}

The Lean names are \code{rp2\_n2\_sharp\_bound} and, for $N\ge2$, \code{rp2\_cos\_nonneg\_of\_two\_le}. Equality has a
complete description. When $\theta=90\dg$, the vertices of each triangle are orthonormal, so the triangle is an octant
of some orthonormal frame.

\begin{theorem}[$N=2$ classification, Lean]\label{thm:rp2n2class}
Let $T_1,T_2$ be an $\RP$ packing with $\theta=90\dg$. Then there are orthonormal $u,w$ such that $T_1$ lies in the
quarter-lune $\{u\ge0,\,w\ge0\}$, $-T_2$ lies in the adjacent quarter-lune $\{u\ge0,\,w\le0\}$, and each of the two
triangles, in its own quarter-lune, is of one of two types:
\begin{itemize}
\item[(A)] it has a vertex at the pole $u$, and the point $\pm w$ on the boundary of its quarter-lune lies on the opposite
edge;
\item[(B)] it has a vertex at $\pm w$, and $u$ lies on the opposite edge.
\end{itemize}
Conversely, any two octant triangles with $T_1\subset\{u\ge0,\,w\ge0\}$ and $-T_2\subset\{u\ge0,\,w\le0\}$ for some
nonzero $u,w$ form an $\RP$ packing with $\theta=90\dg$.
\end{theorem}

\begin{figure}[htbp]
\centering
\includegraphics[width=0.85\textwidth]{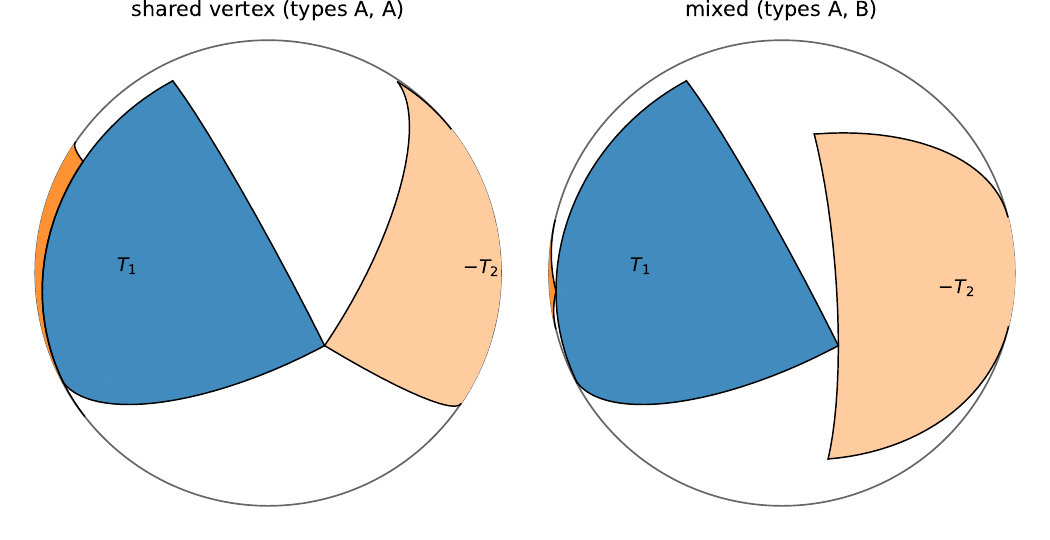}
\caption{Maximal $\RP$ packings of two triangles ($\theta=90\dg$), viewed from near the pole $u=e_z$. Each triangle is shown
with its antipode (lighter). Left: shared type, $T_1$ and $-T_2$ have the common vertex $u$. Right: mixed type, a vertex of
$-T_2$ is at $-w$ and $u$ lies on its edge, while $T_1$ has its vertex at $u$.}
\label{fig:rp2n2}
\end{figure}

The Lean statements are \code{rp2\_n2\_classification} and the converse \code{rp2\_n2\_of\_quarters} (\code{N2Class.lean}). The converse is just weak separation by $u$ and by $w$. In type (A) the octant can spin about $u$, and in type (B) the
point $u$ can slide along the opposite edge, so each triangle has one free rotation parameter, an angle in
$[0\dg,90\dg]$. There are two kinds of maximal pairs (Figure~\ref{fig:rp2n2}):
\begin{itemize}
\item \emph{shared}: both of type (A), or both of type (B). Then $T_1$ and $\pm T_2$ have a common vertex, $u$ or $\pm w$, so
the two triangles share a point of $\RP$;
\item \emph{mixed}: one of each type. A vertex of each triangle lies on an edge of the other (or of its antipode), and in
general the two triangles share no point of $\RP$ as a vertex.
\end{itemize}
For example, with $u=e_z$, $w=e_y$ and $0<a,b<90\dg$, the pair
\[
T_1=\{e_z,\,(\cos a,\sin a,0),\,(-\sin a,\cos a,0)\},\qquad -T_2=\{-e_y,\,(\cos b,0,\sin b),\,(-\sin b,0,\cos b)\}
\]
is mixed: $T_1$ is of type (A) and $-T_2$ is of type (B). At the ends of the parameter ranges the two triangles share a
projective vertex; for $a=b=0$, for instance, $T_1=\{e_z,e_x,e_y\}$ and $-T_2=\{-e_y,e_x,e_z\}$. So the closed
parameter square also contains shared configurations, and the two kinds are best defined intrinsically, by whether
the triangles have a common vertex in $\RP$, as in the classification for $N=3$ below.
Up to rotation, the maximal pairs of the shared kind form a one-parameter family, and those of the mixed kind form a two-parameter family. The mixed kind is not a
relabeling of the shared kind.

\paragraph{Three triangles.}
Removing a triangle from a maximal $\RP$ packing of three triangles leaves a maximal packing of two, so every pair
is one of the pairs of Theorem~\ref{thm:rp2n2class}. One might expect that this makes the three-triangle maxima
essentially the same as the two-triangle maxima. It does not: the three pairs may use three different frames $(u,w)$, and
they may be of different kinds. In particular, three triangles need not have a common vertex.

\begin{theorem}[$N=3$, Lean]\label{thm:rp2n3}
\leavevmode
\begin{enumerate}
\item Every $\RP$ packing of three triangles has $\theta\le90\dg$, with equality attained.
\item (Any $N$.) An $\RP$ packing with $\theta=90\dg$ is the same thing as a list of octant triangles in which every pair
$(T_i,T_j)$ is in the position of Theorem~\ref{thm:rp2n2class}, for some orthonormal $u,w$ depending on the pair.
\item (Fan.) Three of the four triangles of the octahedral packing of Theorem~\ref{thm:rp2n4} form a maximal packing in
which all three triangles share a vertex in $\RP$.
\item (Pinwheel.) Let $C(x,y,z)=(z,x,y)$, $s=\sqrt{27985}$, and
\[
f_0=\tfrac1{13}(-12,-3,4),\qquad f_1=\tfrac1s(57,-20,156),\qquad f_2=\tfrac1{13s}(-388,2100,411).
\]
Then $T_1=\{f_0,f_1,f_2\}$, $T_2=CT_1$, $T_3=C^2T_1$ is a maximal $\RP$ packing of three triangles, and no two of its
triangles share a vertex in $\RP$: $|v\cdot v'|<1$ whenever $v,v'$ are vertices of different triangles.
\end{enumerate}
\end{theorem}

\begin{figure}[htbp]
\centering
\includegraphics[width=0.85\textwidth]{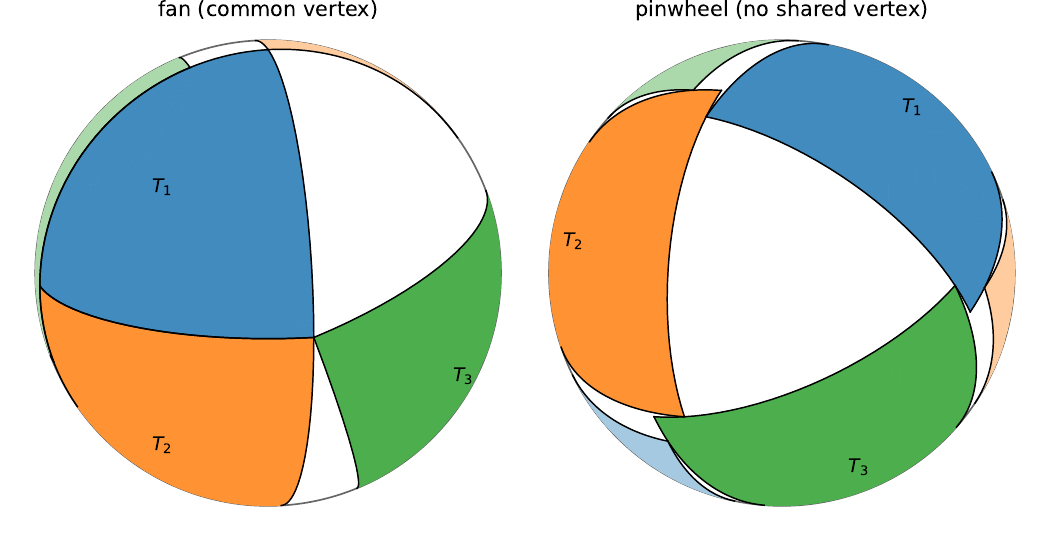}
\caption{Two maximal $\RP$ packings of three triangles ($\theta=90\dg$), each triangle with its antipode (lighter). Left: a
fan, three octants with a common vertex, one of them turned about it. Right: the exact pinwheel of
Theorem~\ref{thm:rp2n3}(4), viewed along the axis $(1,1,1)$ of its three-fold symmetry $C$. No two triangles share a
vertex.}
\label{fig:rp2n3}
\end{figure}

In Lean these are \code{rp2\_n3\_sharp\_bound} (bound, and attainment by the fan), \code{rp2\_pairwise\_classification}
with its converse \code{rp2\_of\_pairwise\_quarters} (\code{Pairwise.lean}; also \code{rp2\_n3\_pairwise}), and
\code{pinwheel}, \code{pinwheel\_no\_shared\_vertex}, \code{pinwheel\_not\_fan} (\code{N3.lean}). For the pinwheel the
vertex vectors $(-12,-3,4)$, $(57,-20,156)$, $(-388,2100,411)$ are pairwise orthogonal with determinant $4729465>0$, and
each of the $12$ disjointness conditions is certified by an integer separating normal, for example $(-4,12,3)$ for $T_1$
and $T_2$, and $(57,-20,156)$ for $T_1$ and $-T_2$. The largest value of $|v\cdot v'|$ is about $0.9899$. By part~(2),
every pair of the pinwheel is in the position of Theorem~\ref{thm:rp2n2class}. Since no vertex is shared, every pair is
of the mixed kind, each with its own frame. For example, $f_1\cdot Cf_0=0$. The three frames are permuted cyclically by
$C$, so there is no common pole (Figure~\ref{fig:rp2n3}).

\paragraph{The classification for $N=3$.}
Call two triangles \emph{shared} if they have a common vertex in $\RP$ (some vertex of one is $\pm$ a vertex of the other),
and \emph{mixed} otherwise. Sorting the three pairs by kind gives the following types:
\begin{itemize}
\item \emph{fans}: some vertex of $\RP$ is common to all three triangles (then all three pairs are shared);
\item \emph{hybrids}: exactly one pair is shared;
\item \emph{pinwheels}: all three pairs are mixed.
\end{itemize}

\begin{theorem}[$N=3$ classification, Lean]\label{thm:rp2n3class}
Every maximal $\RP$ packing of three triangles is a fan, a hybrid, or a pinwheel. The three types are mutually exclusive,
and each occurs. More precisely, in a maximal packing:
\begin{enumerate}
\item if all three pairs are shared, then the three triangles have a common vertex;
\item no packing has exactly two shared pairs: if $T_i$ shares a vertex with $T_j$ and with $T_k$, then $T_j$ and $T_k$
share a vertex.
\end{enumerate}
\end{theorem}

\begin{figure}[htbp]
\centering
\setlength{\tabcolsep}{3pt}
\begin{tabular}{ccc}
\includegraphics[width=0.27\textwidth]{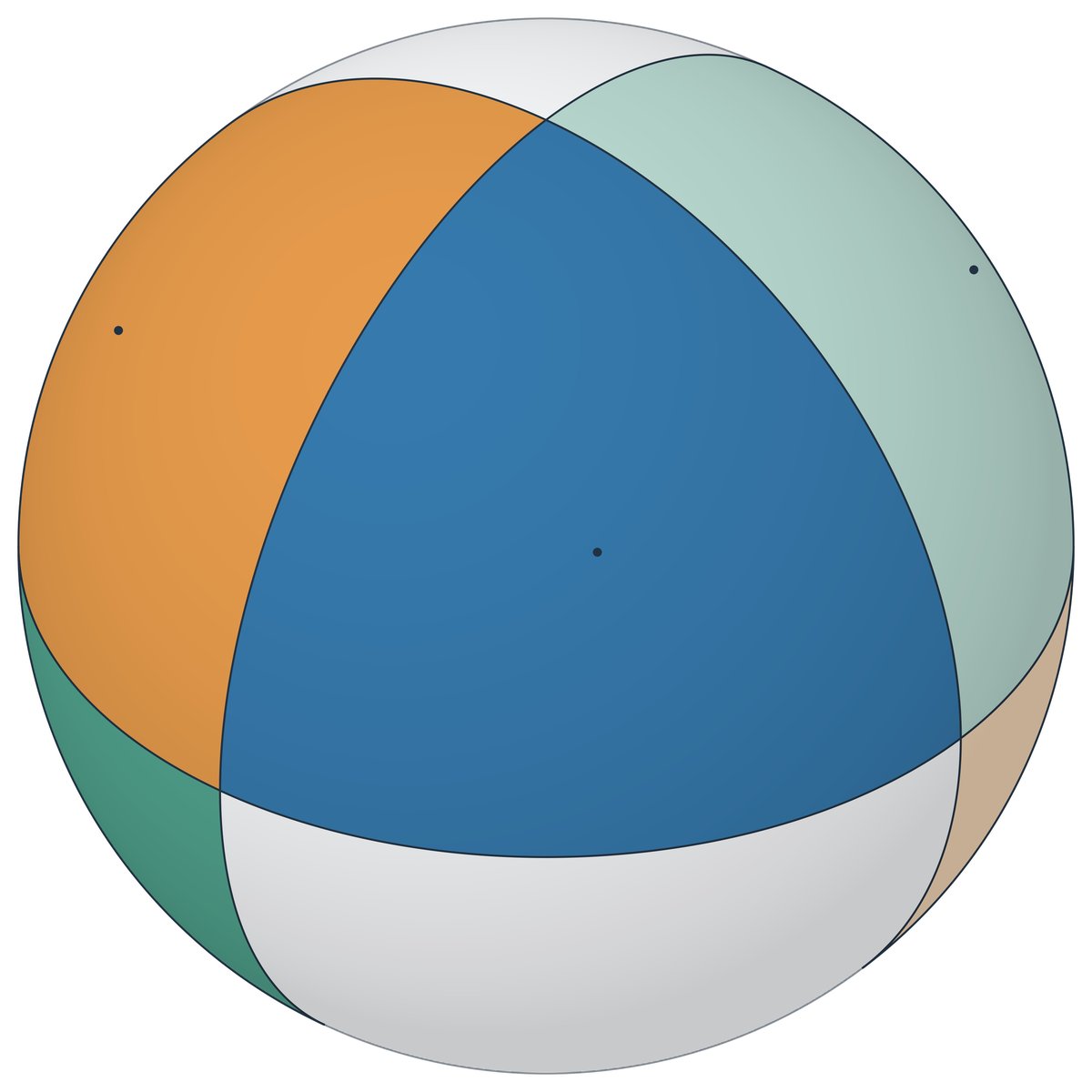} &
\includegraphics[width=0.27\textwidth]{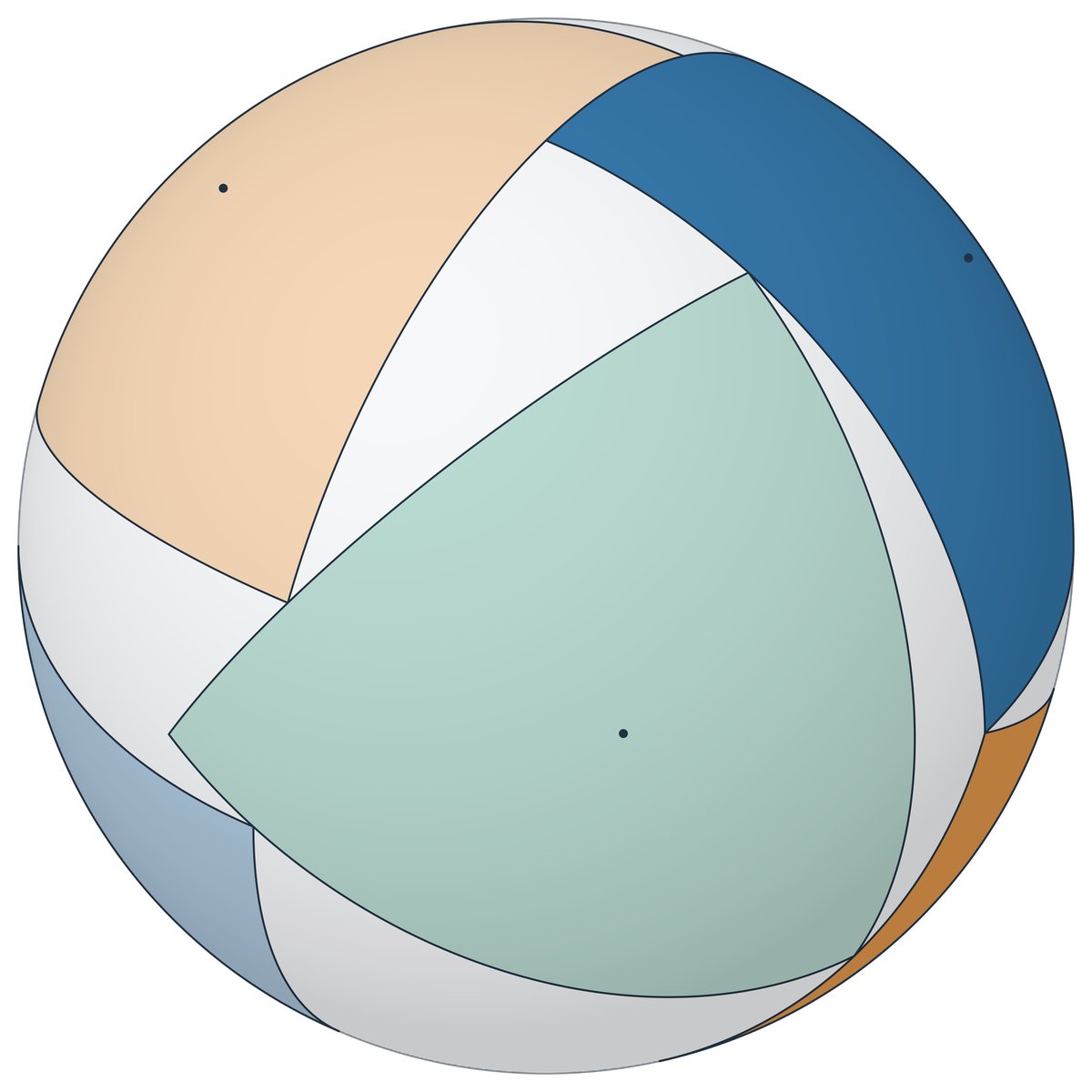} &
\includegraphics[width=0.27\textwidth]{17_projective_pinwheel.jpg}\\
(a) fan & (b) hybrid & (c) pinwheel
\end{tabular}
\caption{The three types of maximal $\RP$ packings of three triangles ($\theta=90\dg$), each drawn with its antipodal
lift on $S^2$, the antipodal copies lighter: (a) a fan, with a vertex common to all three triangles; (b) a hybrid,
with exactly one pair sharing a vertex; (c) the pinwheel of Theorem~\ref{thm:rp2n3}(4), in which no two triangles share
a vertex (Theorem~\ref{thm:rp2n3class}).}
\label{fig:rp2types}
\end{figure}

In Lean (\code{N3Class.lean}) the types are \code{IsFan}, \code{IsHybrid}, \code{IsPinwheel}, and the theorem is
\code{rp2\_n3\_classification : IsFan P $\lor$ IsHybrid P $\lor$ IsPinwheel P} for every \code{P : RP2Packing 3 0}, with
\code{rp2\_n3\_types\_exclusive}, and \code{rp2\_n3\_types\_exist} (witnesses \code{n3Fan}, \code{n3Hybrid},
\code{pinwheel}; Figure~\ref{fig:rp2types}). Parts (1) and (2) are \code{sss\_fan} and \code{no\_SSM}. The proof is short. For (1), two axes of
one octant frame are equal or orthogonal. If the three shared axes are distinct, each is orthogonal to the other two, so
the third shared axis lies in all three frames. For (2), write $p,q,r$ for the vertices of $T_i$, with $p$ shared with
$T_j$ and $q$ with $T_k$. The other two vertices of the right lift of $T_j$ form a quarter wedge in $p^\perp$, and those of
$T_k$ one in $q^\perp$. In each of the sign cases of the two wedges, an explicit point (a polynomial in the wedge
coordinates with positive coefficients) lies in the open cones of two lifts of different triangles. When a wedge points
toward $T_i$, the point is in $T_i$ and that lift. Otherwise both wedges point away, and the point is in $T_j$ and $\pm T_k$.
If $T_j$ and $T_k$ shared no vertex, this would contradict disjointness. The hybrid \code{n3Hybrid} is exact and rational:
$T_1=(e_1,e_2,e_3)$, $T_2=\bigl(e_1,\tfrac1{17}(0,-8,-15),\tfrac1{17}(0,15,-8)\bigr)$, and $T_3$ with vertices
\[
\bigl(-\tfrac{495}{1073},0,-\tfrac{952}{1073}\bigr),\quad
\bigl(-\tfrac{56}{65},\tfrac{264}{1105},\tfrac{99}{221}\bigr),\quad
\bigl(\tfrac{14784}{69745},\tfrac{1073}{1105},-\tfrac{26136}{237133}\bigr),
\]
with each of its $12$ disjointness conditions certified by a rational separating normal.

\paragraph{The families (numerical, not proved).}
The fans are explicit. Turning about the common vertex $e_1$, $T_2$ and $T_3$ are turned by angles $b,c$ such that the three
$90\dg$ wedges $[0,90\dg]$, $[b,b+90\dg]$, $[c,c+90\dg]$ about $e_1$ are disjoint, a $2$-simplex of gaps. For hybrids and
pinwheels, each mixed pair imposes one equation (a vertex of one triangle is orthogonal to a vertex of the other). Dense
sampling of these equations (about $8\times10^5$ samples over all index choices), Jacobian ranks, and perturbation tests
indicate that the hybrids form a family of dimension $2$, with the turning angle of the shared pair filling
$(90\dg,270\dg)$, and the pinwheels a family of dimension $3$. These dimensions are numerical. Only the classification above and the
existence of each type are proved. No sample of any other type was found, as the theorem requires.

\paragraph{Four triangles: the octahedron.}
\begin{theorem}[$N=4$, Lean]\label{thm:rp2n4}
$\theta^*_{\RP}(4)=90\dg$, and every maximal $\RP$ packing of four triangles is the regular octahedron: in some orthonormal
frame, every triangle is a coordinate octant.
\end{theorem}

The Lean names are \code{rp2\_n4\_sharp\_bound} and \code{rp2\_n4\_octahedron} (\code{N4.lean}). The bound is
Theorem~\ref{thm:rp2n2}. For uniqueness, the eight lifts $\pm T_i$ form a maximal packing of eight triangles on $S^2$, so by
Theorem~\ref{thm:n8} they form a twisted octahedron, with the lower octants turned by an angle $\alpha$ about the pole. The
antipode of an upper octant is one of the lower triangles, and this forces $\cos\alpha\sin\alpha=0$, so the twist is a
multiple of $90\dg$ and the packing is the regular octahedron. Unlike on $S^2$, there is no twisted family in $\RP$.

\paragraph{Ten triangles: the icosahedron.}
\begin{theorem}[$N=10$, Lean]\label{thm:rp2n10}
Any $20$ congruent equilateral spherical triangles with pairwise disjoint interiors have edge cosine at least $1/\sqrt5$,
that is, $\theta\le72\dg$. Hence every $\RP$ packing of ten triangles has $\theta\le72\dg$. Ten faces of the regular
icosahedron, one from each antipodal pair, attain this, so $\theta^*_{\RP}(10)=72\dg$.
\end{theorem}

The Lean names are \code{s2\_ico\_bound} and \code{s2\_ico\_packing} for $S^2$, and \code{rp2\_n10\_bound},
\code{icoRP2}, and \code{rp2\_n10\_sharp\_bound} for $\RP$ (\code{N10.lean}, \code{IcoData.lean}, \code{ConeVol.lean}).
The proof does not use Girard's theorem. It is the volume argument used for $N=8$ (Theorem~\ref{thm:n8}), applied to the
open cones over the triangles, cut off by the unit ball $B$.
\begin{itemize}
\item \emph{Cover.} Take the icosahedron with vertices $(0,\pm1,\pm\varphi)$, $(\pm1,\pm\varphi,0)$, $(\pm\varphi,0,\pm1)$,
and let $c_F$ be the sum of the vertices of face $F$. Each inward edge normal of $F$ equals $c_F-c_G$, where $G$ is the
neighbor of $F$ across that edge. This is an exact identity in $\mathbb{Q}(\varphi)$. So every point $x$ lies in the closed
cone of a face $F$ maximizing $c_F\cdot x$, and, up to finitely many planes, $B$ is covered by the $20$ open face cones.
Hence $\operatorname{vol}B\le20\operatorname{vol}(\mathrm{cone}(F_0)\cap B)$.
\item \emph{Comparison.} If a triangle $T$ has edge cosine $q<q_0=1/\sqrt5$, put $g=v_0+v_1+v_2$ and $u_k=v_k+\tau g$,
where $\tau>0$ solves $(1-q_0)(1+2q)(3\tau^2+2\tau)=q_0-q$. Normalized, the $u_k$ span an equilateral triangle $U$ with edge
cosine $q_0$ whose cone lies in the cone of $T$, and the cone of $T$ contains, in addition, a nonempty open set disjoint
from the cone of $U$. The linear map that sends the vertices of $F_0$ to those of $U$ preserves the Gram matrix, so it is
orthogonal and preserves volume (\code{coneMap\_vol}, \code{shrink}, \code{cone\_volume\_gt\_ref}).
\item \emph{Conclusion.} If all $20$ triangles had $q<q_0$, their disjoint cones would have total volume greater than
$20\operatorname{vol}(\mathrm{cone}(F_0)\cap B)\ge\operatorname{vol}B$, which is impossible.
\end{itemize}
Disjointness for the icosahedron itself is certified by the separating normals $c_F-c_G$.
This also gives a Lean proof of the classical bound $\theta^*(20)\le72\dg$ for $S^2$ (Section~\ref{sec:tilings}).

\begin{theorem}[uniqueness]\label{thm:rp2n10unique}
Every maximal $\RP$ packing of ten triangles is the regular icosahedron, up to rotation.
\end{theorem}

\begin{proof}
The $20$ lifts form a packing of $S^2$ by triangles with $\theta=72\dg$, so by Theorem~\ref{thm:n20} they are the faces
of a regular icosahedron. The icosahedron is centrally symmetric, so its faces fall into ten antipodal pairs, which
are the ten triangles of the $\RP$ packing.
\end{proof}

\paragraph{Nine triangles.}
Removing one antipodal pair of faces from the icosahedron gives an $\RP$ packing of nine triangles with $\theta=72\dg$.

\begin{conjecture}\label{conj:rp2n9}
$\theta^*_{\RP}(9)=72\dg$, attained by the icosahedron minus one antipodal pair of faces.
\end{conjecture}

The only upper bound we have is the area bound \eqref{eq:rp2area}, $\theta^*_{\RP}(9)\le11\pi/27\approx73.33\dg$. For $N=3$
the maximum stays at the $N=4$ value but becomes flexible, and we do not know whether the same happens for $N=9$.

\subsection{Regular polygons in the projective plane}\label{sec:rp2ngon}

Definition~\ref{def:rp2} extends to regular $d$-gons. An \emph{$\RP$ packing} of $N$ regular $d$-gons is a list
$P_1,\dots,P_N$ of congruent regular spherical $d$-gons such that the $2N$ polygons $\pm P_1,\dots,\pm P_N$ have
pairwise disjoint interiors. (Since $R<\pi/2$, each $P_i$ lies in an open hemisphere, so $P_i$ and $-P_i$ are
disjoint.) Let $R^*_{d,\RP}(N)$ be the supremum of the circumradii of such packings.

\paragraph{The line bound.}
The inscribed caps of $\pm P_1,\dots,\pm P_N$ have radius $r$ and disjoint interiors, so the lines
$\mathbb{R}c_1,\dots,\mathbb{R}c_N$ through the centers make pairwise angles at least $2r$. This is the problem of
packing lines through the origin, or points of $\RP$. Let $\mu_N$ be the smallest possible \emph{coherence}
$\max_{i<j}|c_i\cdot c_j|$ of $N$ lines in $\mathbb{R}^3$, so that $\delta_N=\arccos\mu_N$ is the largest possible
minimal angle. Then $2r\le\delta_N$, and as in \eqref{eq:tammesd}
\begin{equation}\label{eq:linebound}
\tan R^*_{d,\RP}(N)\le\frac{\tan(\delta_N/2)}{\cos(\pi/d)}=\frac{1}{\cos(\pi/d)}\sqrt{\frac{1-\mu_N}{1+\mu_N}} .
\end{equation}
Cohn, G\'omez-Serrano, Kryvonos, Liehr, and Taylor \cite{CGKLT} have determined $\mu_N$ and classified the optimal
configurations for all $N\le12$, with the proofs formalized in Lean
(\url{https://github.com/henrycohn/line-packings}). The cases $N\le9$ were known before: Fejes T\'oth
\cite{FejesToth65} for $N\le6$, Conway, Hardin, and Sloane \cite{CHS96} (optimality) and Cohn and Woo
\cite{CohnWoo12} (uniqueness) for $N=7$, Mixon and Parshall for $N=8$, and van den Berg for $N=9$ (see
\cite{CGKLT}); the cases $N=10,11,12$ are new. The optimum is unique up to isometry except for $N=9$, which has two
optimal configurations, and $N=10$, which has a two-parameter family because one line is a rattler. For $N=7$,
$\mu_7=1/\sqrt3$ and the optimal lines are the four diagonals and the three face normals of a cube
\cite[Table~1.1 and Section~1.1]{CGKLT}; in Lean this is \code{LinePackings.main3\_seven}.

Lemma~\ref{lem:tangency} is local, so it applies to any two of the $2N$ lifted polygons whose centers are $2r$
apart. The proof of the converse in Lemma~\ref{lem:bearings} uses only that every pair of centers at distance $2r$
has edge midpoints pointing toward each other and that every other pair is more than $2R$ apart, so it applies to
the $2N$ lifted polygons as well.

\begin{theorem}[Seven regular $12k$-gons in $\RP$]\label{thm:rp2seven}
Let $r^*=\tfrac12\arccos(1/\sqrt3)\approx27.3678051586\dg$, so that $\tan r^*=(\sqrt3-1)/\sqrt2$. If $12\mid d$, then
\[
\tan R^*_{d,\RP}(7)=\frac{\tan r^*}{\cos(\pi/d)}=\frac{\sqrt3-1}{\sqrt2\,\cos(\pi/d)} ,
\]
and the maximal $\RP$ packing of seven regular $d$-gons is unique up to congruence. Its centers, with their
antipodes, are the six face centers $\pm e_1,\pm e_2,\pm e_3$ and the eight vertices $(\pm1,\pm1,\pm1)/\sqrt3$ of a
cube, and the full isometry group of the lifted packing is the octahedral group $O_h$, of order $48$. Each $d$-gon has
area $2\pi-2d\arcsin\bigl(\cos r^*\sin\frac{\pi}{d}\bigr)$. For $d=12$ this gives $\tan R^*_{12,\RP}(7)=4-2\sqrt3$,
$R^*_{12,\RP}(7)\approx28.1867854320\dg$, and density $\approx0.7988093820$ (relative to the area $2\pi$ of $\RP$),
and for $d=24$ it gives $R^*_{24,\RP}(7)\approx27.5692761305\dg$. If $12\nmid d$, then $R^*_{d,\RP}(7)$ is strictly
smaller than the bound \eqref{eq:linebound}.
\end{theorem}

The theorem is not formalized in Lean. It rests on the seven-line theorem, which is a Lean theorem in \cite{CGKLT}.

\begin{proof}
\emph{Bound.} With $\mu_7=1/\sqrt3$, \eqref{eq:linebound} gives $\tan R\le\tan r^*/\cos(\pi/d)$ for every $\RP$
packing, and $\tan^2r^*=(1-\mu_7)/(1+\mu_7)=(\sqrt3-1)/(\sqrt3+1)=(\sqrt3-1)^2/2$. For $d=12$,
$\cos15\dg=(\sqrt6+\sqrt2)/4$ gives $\tan R=(\sqrt3-1)^2=4-2\sqrt3$.

\emph{Contacts.} Let $X$ be the $14$ points $\pm e_i$ and $(\pm1,\pm1,\pm1)/\sqrt3$. The inner product of two distinct,
non-antipodal points of $X$ is $\pm1/\sqrt3$ for a face center and a vertex, $0$ for two face centers, and $\pm1/3$
for two vertices. So the pairs at the minimal distance $2r^*=\arccos(1/\sqrt3)\approx54.7356\dg$ are exactly the $24$
pairs formed by a face center and a vertex of that face (the edges of the rhombic dodecahedron), and every other pair
is at least $\arccos(1/3)\approx70.5288\dg$ apart. Seen from a face center, say $e_3$, its four contact neighbors
$(\pm1,\pm1,1)/\sqrt3$ lie in the tangent directions $(\pm1,\pm1,0)/\sqrt2$, which are $90\dg$ apart. Seen from a
vertex, say $(1,1,1)/\sqrt3$, its three contact neighbors $e_1,e_2,e_3$ lie in three tangent directions $120\dg$
apart, by the threefold symmetry about that diagonal.

\emph{Attainment.} Let $12\mid d$, and give every point of $X$ the regular $d$-gon of circumradius $R$, with
$\tan R=\tan r^*/\cos(\pi/d)$, that has an edge midpoint toward one of its contact neighbors. A regular $d$-gon with
given center and circumradius is determined by one edge-midpoint direction, and its edge-midpoint directions are
$360\dg/d$ apart. Since $90\dg$ and $120\dg$ are multiples of $360\dg/d$, every contact direction at every center then
points to an edge midpoint. The polygon at $-c$ is minus the polygon at $c$, since both have an edge midpoint toward
the negatives of the neighbors of $c$, so the $14$ polygons are seven antipodal pairs. For $d\ge12$,
$\tan R\le4-2\sqrt3$, so $2R\le56.38\dg<70.52\dg$, and non-contacting pairs have disjoint circumcaps. By the converse in
Lemma~\ref{lem:bearings} the $14$ polygons have pairwise disjoint interiors, so one polygon from each antipodal pair
gives an $\RP$ packing at the bound.

\emph{Uniqueness and $12\mid d$.} Conversely, let $P_1,\dots,P_7$ be an $\RP$ packing at the bound. Its inscribed caps
have radius $r^*$, so the seven lines through the centers have coherence at most $1/\sqrt3$, hence exactly $1/\sqrt3$,
and by the classification in \cite{CGKLT} they are congruent to the seven lines above. After an isometry, the $14$
lifted centers are $X$. By Lemma~\ref{lem:tangency}, applied to each of the $24$ contact pairs, every contact direction
at every center points to an edge midpoint. At a face center two contact directions are $90\dg$ apart, so $4\mid d$; at a
vertex two are $120\dg$ apart, so $3\mid d$. Hence $12\mid d$, and each polygon is the one constructed above, so the
packing is unique. An isometry of $X$ maps contact pairs to contact pairs, hence maps each polygon to the polygon at the
image center; the isometries of $X$ form $O_h$, so $|G|=48$. If $12\nmid d$ the bound is not attained, and the
compactness argument in the proof of Theorem~\ref{thm:ngon56} makes the inequality strict.

\emph{Area.} By Section~\ref{sec:defs}, $\cos(\theta/2)=\sin(\pi/d)\cos r^*$ and $\Area=d\theta-(d-2)\pi$, which is the
stated formula; the density is $7\Area/(2\pi)$.
\end{proof}

We checked the construction numerically for $d=12,24,36,48,120$
(\code{programs/rp2\_line\_polygons/rp2\_polygons.py}, which also checks Proposition~\ref{prop:rp2fourfive}): for every pair of the $14$ lifted polygons, either
an edge of one of them lies on a great circle that separates them, or their circumcaps are disjoint; every contact
point is an edge midpoint of both polygons; random points sampled in each polygon lie in no other; and each of the
$48$ signed permutation matrices maps the vertex set to itself. For $d=6,8,18,30$ the contact directions are not all
edge-midpoint directions, as the proof requires.

The same argument applies to the other line packings whose contact directions are compatible with a regular polygon.

\begin{proposition}[Four $3k$-gons and five $5k$-gons in $\RP$]\label{prop:rp2fourfive}
\begin{enumerate}[label=(\alph*)]
\item If $3\mid d$, then $\tan R^*_{d,\RP}(4)=1/(\sqrt2\cos(\pi/d))$. The maximal packing is unique up to congruence; the
lifted centers are the eight vertices $(\pm1,\pm1,\pm1)/\sqrt3$ of a cube, and $|G|=48$. For $d=3$ it is the regular
octahedron (Theorem~\ref{thm:rp2n4}).
\item If $5\mid d$, then $\tan R^*_{d,\RP}(5)=(\sqrt5-1)/(2\cos(\pi/d))$. The maximal packing is unique up to
congruence; the lifted centers are the ten vertices of a regular icosahedron other than one antipodal pair, and the
isometry group is $D_{5d}$, of order $20$. For $d=5$ the pentagons are ten faces of the regular dodecahedron, all but one
antipodal pair, with $\tan R=3-\sqrt5$ and density $5/6$.
\end{enumerate}
If $3\nmid d$ in (a), or $5\nmid d$ in (b), the bound \eqref{eq:linebound} is not attained, and the inequality is strict.
\end{proposition}

\begin{proof}
(a) Here $\mu_4=1/3$, so $\tan(\delta_4/2)=1/\sqrt2$, and the optimal lines are the four cube diagonals, unique up to
isometry \cite{FejesToth65,CGKLT}. Each vertex of the cube has exactly three contact neighbors, the vertices with inner
product $+1/3$, in tangent directions $120\dg$ apart; the other vertices are at $\arccos(-1/3)\approx109.47\dg$. The
proof of Theorem~\ref{thm:rp2seven} applies with $3\mid d$ in place of $12\mid d$. For $d\ge6$, $\tan R\le\sqrt{2/3}$,
so $2R<78.47\dg<109.47\dg$ and non-contacting pairs have disjoint circumcaps. The case $d=3$ is the octahedron, a
tiling, which is Theorem~\ref{thm:rp2n4}.

(b) Here $\mu_5=1/\sqrt5$, so $\tan(\delta_5/2)=\sqrt{(\sqrt5-1)/(\sqrt5+1)}=(\sqrt5-1)/2$, and the optimal lines are five
of the six diagonals of the regular icosahedron, unique up to isometry \cite{FejesToth65,CGKLT}. Each of the ten
remaining vertices has four of its five icosahedral neighbors left, in tangent directions with gaps
$72\dg,72\dg,72\dg,144\dg$, so the bearing condition holds exactly when $5\mid d$. Non-contacting vertices are at least
$\arccos(-1/\sqrt5)\approx116.57\dg$ apart, while $2R\le2\arctan(3-\sqrt5)<74.76\dg$. The isometries of the ten centers
are those of the icosahedron that fix the removed antipodal pair, a group $D_{5d}$ of order $20$. For $d=5$,
$\tan R=(\sqrt5-1)/(2\cos36\dg)=3-\sqrt5$, the circumradius of a face of the dodecahedron, so the pentagons are faces of
the dodecahedron, and the density is $10\cdot(\pi/3)/(4\pi)=5/6$.
\end{proof}

\begin{remark}[Three $4k$-gons and six $5k$-gons]\label{rem:rp2fromS2}
For $N=3$ and $N=6$ the optimal lines are three orthogonal lines and the six diagonals of the icosahedron, with
$\mu_3=0$ and $\mu_6=1/\sqrt5$. Their $2N$ unit vectors are the optimal Tammes configurations for $6$ and $12$ points,
so \eqref{eq:linebound} coincides with the bound of Section~\ref{sec:tammes7} on $S^2$, and the maximal packings of six
$4k$-gons (the cube faces, Theorem~\ref{thm:ngon56}) and of twelve $5k$-gons (the dodecahedron faces,
Theorem~\ref{thm:ngon1112}) are antipodally symmetric. So $\tan R^*_{d,\RP}(3)=1/\cos(\pi/d)$ for $4\mid d$ and
$\tan R^*_{d,\RP}(6)=(\sqrt5-1)/(2\cos(\pi/d))$ for $5\mid d$, attained uniquely by one face from each antipodal pair.
For $d=4$ and $d=5$ these are tilings.
\end{remark}

\begin{remark}[Eight to twelve lines]\label{rem:rp2noeight}
For $8\le N\le12$ the bound \eqref{eq:linebound} is attained for no $d$. If it were attained, then, as in
Theorem~\ref{thm:rp2seven}, the centers would form an optimal line configuration, and at every center the angle $\phi$
between any two contact directions would be a multiple of $2\pi/d$. Then $x=2\cos\phi$ would be an algebraic integer
all of whose conjugates are real and lie in $[-2,2]$, as in Remark~\ref{prop:tammes-obstruction}. If $p\cdot q_1=p\cdot
q_2=\mu_N$ (after choosing the signs of the unit vectors $q_1,q_2$), then
$\cos\phi=(q_1\cdot q_2-\mu_N^2)/(1-\mu_N^2)$. We computed these angles from the coordinates and Gram matrices of all the
optimal configurations of \cite{CGKLT} (both configurations for $N=9$, and the nine lines other than the rattler for
$N=10$), and found the minimal polynomials of $x$ exactly with SymPy, by resultants with the minimal polynomial of
$\mu_N$; for $N=11$ we found them by an integer-relation search at $400$ digits (\code{obstruct.py} and \code{n11.py}
in \code{programs/rp2\_line\_polygons}). Every configuration has a center with two contact directions that fail the test:
\begin{center}
\small
\begin{tabular}{@{}cll@{}}
\toprule
$N$ & angle $\phi$ at one center & minimal polynomial of $x=2\cos\phi$, and the obstruction\\
\midrule
$8$ & $72.0411\dg$ & degree $9$, leading coefficient $3$ in primitive form: not an algebraic integer\\
$9$ (both) & $66.3612\dg$ & $x^3+2x^2-x-1$: conjugate $\approx-2.247<-2$\\
$10$ & $65.9879\dg$ & $2x^2-9x+6$: not an algebraic integer\\
$11$ & $89.1353\dg$ & $x^6+3x^5-5x^4-20x^3+5x^2+33x-1$: non-real conjugates\\
$12$ & $64.7368\dg$ & $8x^2-8x+1$: not an algebraic integer\\
\bottomrule
\end{tabular}
\end{center}
So the configurations that solve the line-packing problem for eight to twelve lines \cite{CGKLT} do not carry
regular polygons at the inscribed-cap bound, for any $d$, and they give no new maximal packings. For $8\le N\le12$ the
value of $R^*_{d,\RP}(N)$ is open.
\end{remark}

\section{Summary of results}\label{sec:summary}

Table~\ref{tab:summary} collects the results of this paper. For each packing it gives the extremal value, the packing itself, the order $|G|$ of its symmetry group, and how the result is known, in the sense of the kinds of claims distinguished at the end of Section~\ref{sec:intro}.

\begingroup
\footnotesize
\setlength{\tabcolsep}{4pt}\renewcommand{\arraystretch}{0.95}
\setlength{\LTcapwidth}{\textwidth}
\begin{longtable}{@{}l >{\raggedright\arraybackslash}p{3.5cm} >{\raggedright\arraybackslash}p{3.0cm} >{\raggedright\arraybackslash}p{1.5cm} >{\raggedright\arraybackslash}p{4.7cm}@{}}
\caption{Summary of results presented. For triangles, $\theta^*(N)$ is the largest possible interior
angle. For $N$ regular $d$-gons, $R^*_d(N)$ is the largest possible circumradius ($d=4$ for squares, $d=5$ for pentagons). $N=1$ and $N=2$ are degenerate (Sections~\ref{sec:intro} and~\ref{sec:defs}). ``Lean'' means a Lean~4 theorem with no \code{sorry} that depends only on Lean's standard
axioms. The column $|G|$ is the order of the full isometry group of the packing, that is, the number of isometries of
the sphere (rotations and reflections) that map the set of tiles to itself. It is infinite for the degenerate packings
by two hemispheres. Where the packing column names several packings, the orders are listed in the same order. For
$N=8$, with the twist angle normalized to $0\le\alpha\le45\dg$, the order is $48$ for $\alpha=0$ (the regular
octahedron), $16$ for $\alpha=45\dg$, and $8$ for $0<\alpha<45\dg$. For $N=19$ it is the order for the packing found,
which has no mirror symmetry. For $\RP$ the order is that of the antipodally symmetric packing of $S^2$. Values in
italics are candidates or conjectures, not theorems.
}\label{tab:summary}\\
\toprule
 & value & packing & $|G|$ & how it is known \\
\midrule
\endfirsthead
\multicolumn{5}{@{}l}{Table~\ref{tab:summary}, continued}\\
\toprule
 & value & packing & $|G|$ & how it is known \\
\midrule
\endhead
\bottomrule
\endlastfoot
triangles, $N=3$ & $\theta^*=120\dg$ & Class I and Class II & 6; 2 & Lean, unconditional (bound and classification) \\
\quad saddles & $118.2606\dg$, $114.9315\dg$ & $C_1$ pass, $C_{3h}$ turbine & 1; 6 & Lean, at the level of packings and contacts (Thm.~\ref{thm:saddles}) \\
\quad anti-optima & $114.6950\dg$, $104.4775\dg$ & $C_s$ polar pair + upright, $C_{3v}$ belt & 2; 6 & closed forms Lean; $C_{3v}$ packing Lean; anti-optimality a non-Lean proof whose algebra Lean checks \\
triangles, $N=4$ & $\theta^*=120\dg$ & regular tetrahedron, unique & 24 & Lean, unconditional \\
triangles, $N=5$ & $\theta^*=\arccos(-1/7)\approx98.2132\dg$, unique & $C_{3h}$, contact graph $K_{2,3}$ & 6 & existence Lean; bound and uniqueness Lean, modulo \code{native\_decide} (a search run inside Lean; Sec.~\ref{sec:n5}) \\
\quad local maxima & \emph{numerical: $97.6284\dg$, $97.6247\dg$} & asymmetric A, B (Sec.~\ref{sec:n5}) & 1; 1 & numerical only, not certified \\
triangles, $N=6$ & $\theta^*=\theta^*_6\approx96.0002279\dg$, unique & twisted $D_3$ antiprism & 6 & Lean, modulo \code{native\_decide}, \code{c} and \code{iv} trust models (Thm.~\ref{thm:n6}; \cite{ManN6}) \\
triangles, $N=7$ & $\theta^*=90\dg$ & octahedron minus one face & 6 & announced by Wu \cite{WuSeven}; Lean~4 formalization in Wu's repository, not checked as part of this paper \\
triangles, $N=8$ & $\theta^*=90\dg$ & twisted octahedra; not unique & 48, 16, or 8 & Lean, unconditional \\
triangles, $N=19$ & $72.0289\dg<\theta^*\le72.632\dg$; \emph{conjectured $\theta^*=\theta_s\approx72.0289377397\dg$} & exact packing; $C_3$ strict local maximum & 3 & exact packing beating $72\dg$: Lean; strict local maximum in an explicit collar: Lean (Thm.~\ref{thm:n19max}); upper bound: area; global maximality: conjecture (Conj.~\ref{conj:n19}) \\
triangles, $N=20$ & $\theta^*=72\dg$ & regular icosahedron & 120 & area bound (tiling). The bound is also Lean (\code{s2\_ico\_bound}, Thm.~\ref{thm:rp2n10}); uniqueness a non-Lean proof (Thm.~\ref{thm:n20}), not Lean \\
hemisphere, $N\le4$ & triangles: $90\dg$ for $N=2,3,4$; $180\dg$, not attained, for $N=1$ & octants; tiling for $N=4$, flexible for $N=2,3$ & varies; 8 ($N=4$) & non-Lean proof (Thm.~\ref{thm:hemi}) \\
\midrule
squares, $N=3$ & $R^*_4=\arccos(1/\sqrt7)\approx67.7923\dg$ & right prism, unique & 12 & Lean, unconditional (Thms.~\ref{thm:three-even} and~\ref{thm:sq3}) \\
squares, $N=4$ & $R^*_4(4)=R_0=\arctan\sqrt{1+\sqrt5}\approx60.9306\dg$, unique & exact $D_{2d}$ packing & 8 & Lean, modulo \code{native\_decide}, \code{lean} trust model (Thm.~\ref{thm:sq4exact}; \cite{ManSq4Cert}); earlier Python interval search for the $0.01$ bound (Result~\ref{thm:sq4}) \\
squares, $N=5$ & $R^*_4=\arccos(1/\sqrt3)\approx54.7356\dg$, same as $N=6$ & cube minus one face, unique & 8 & bound and attainment Lean, unconditional (\code{n5\_squares\_sharp}); uniqueness a non-Lean proof (Thm.~\ref{thm:sq5}) \\
squares, $N=6$ & $R^*_4=\arccos(1/\sqrt3)\approx54.7356\dg$ & cube, unique up to rotation & 48 & Lean, unconditional \\
\midrule
pentagons, $N=3$ & $R^*_5=\arctan2\approx63.4349\dg$ & icosahedral and mixed; exactly two & 6; 2 & Lean, unconditional (bound and classification; Thm.~\ref{thm:pent3}) \\
pentagons, $N=11$ & $R^*_5=\arctan(3-\sqrt5)\approx37.3774\dg$, same as $N=12$ & dodecahedron minus one face, unique & 10 & from the classical Tammes theorem for $11$ points \cite{Boroczky11} (not Lean) and a non-Lean proof (Thm.~\ref{thm:pent11}) \\
pentagons, $N=12$ & $R^*_5=\arctan(3-\sqrt5)\approx37.3774\dg$ & regular dodecahedron, unique & 120 & area bound (tiling); uniqueness classical (non-Lean); not Lean \\
\midrule
$d$-gons, $N=2$ & any $d\ge3$: $R^*_d=90\dg$ (for triangles $\theta^*=180\dg$), degenerate & two opposite hemispheres & $\infty$ & Lean, unconditional (Sec.~\ref{sec:intro}) \\
$d$-gons, $N=3$ & any $d\ge3$: $\tan R^*_d=\dfrac{\sqrt{1-2\cos(2\pi m/d)}}{\cos(\pi/d)}$, $m=\lfloor d/2\rfloor$ & lune packings: one class for even $d$ (prism), two for odd $d$ & 12 ($d$ even); 6; 2 ($d$ odd) & Lean, unconditional (bound and classification; Thms.~\ref{thm:three-even} and~\ref{thm:three-odd}, \cite{ManNGonLean}) \\
$d$-gons, $N=4$ & any $d$: $\tan R^*_d\le\sqrt2/\cos(\pi/d)$, with equality iff $3\mid d$ & $3\mid d$: tetrahedron faces, unique & 24 & bound, and for $3\mid d$ attainment and uniqueness, Lean (Thm.~\ref{thm:ngon4}); strictness for $3\nmid d$ non-Lean \\
$d$-gons, $N=5$ & any $d$: $\tan R^*_d\le1/\cos(\pi/d)$, with equality iff $d$ is even & even $d$: partitions of $d$ into three parts $\ge d/4$; cube minus a face for $4\mid d$; not unique for $d=8$ and all even $d\ge12$ & depends on the partition (Sec.~\ref{sec:ngonmany}); 8 for the cube type & bound, and attainment for $4\mid d$, Lean (Thm.~\ref{thm:ngon56}); even $d$ and the classes non-Lean \\
$d$-gons, $N=6$ & any $d$: $\tan R^*_d\le1/\cos(\pi/d)$, with equality iff $4\mid d$ & $4\mid d$: cube faces, unique & 48 & bound, and for $4\mid d$ attainment and uniqueness, Lean (Thm.~\ref{thm:ngon56}); strictness for $4\nmid d$ non-Lean \\
$d$-gons, $N=11,12$ & $5\mid d$: $\tan R^*_d=(\sqrt5-1)/(2\cos(\pi/d))$ & dodecahedron faces (minus one), unique & 10; 120 & from the Tammes theorems for $11$ and $12$ points (not Lean); (Thm.~\ref{thm:ngon1112}) \\
$d$-gons, $N=7$ & $18\mid d$: $\tan R^*_d=\sqrt{1-2\cos80\dg}/\cos(\pi/d)$; $R^*_{18}\approx39.3642\dg$, $R^*_{36}\approx39.0416\dg$; for $18\nmid d$, $R^*_d$ is strictly below this value & seven-point Tammes configuration, unique & 6 & non-Lean proof from the Tammes theorem for $7$ points \cite{SchutteWaerden} (Thm.~\ref{thm:seven}) \\
\midrule
$\RP$, $N=1$ & $\theta^*_{\RP}=180\dg$, not attained & --- & --- & Lean (Thm.~\ref{thm:rp2n1}) \\
$\RP$, $N=2$ & $\theta^*_{\RP}=90\dg$ & shared and mixed pairs of octants; not unique & varies & Lean: bound and classification (Thms.~\ref{thm:rp2n2}, \ref{thm:rp2n2class}) \\
$\RP$, $N=3$ & $\theta^*_{\RP}=90\dg$ & fans, hybrids, pinwheels; not unique & varies & Lean: bound, classification, each type attained (Thms.~\ref{thm:rp2n3}, \ref{thm:rp2n3class}); family dimensions numerical \\
$\RP$, $N=4$ & $\theta^*_{\RP}=90\dg$ & regular octahedron, unique & 48 & Lean (Thm.~\ref{thm:rp2n4}) \\
$\RP$, $N=9$ & \emph{conjectured $72\dg$} & icosahedron minus an antipodal pair of faces & 12 & conjecture (Conj.~\ref{conj:rp2n9}); area bound $\approx73.33\dg$ \\
$\RP$, $N=10$ & $\theta^*_{\RP}=72\dg$ & regular icosahedron, unique & 120 & bound and attainment Lean (Thm.~\ref{thm:rp2n10}); uniqueness non-Lean (Thm.~\ref{thm:rp2n10unique}) \\
$\RP$, $N=3$ & $d$-gons, $4\mid d$: $\tan R^*_{d,\RP}=1/\cos(\pi/d)$ & cube faces (one of each antipodal pair), unique & 48 & from six $d$-gons on $S^2$ (Thm.~\ref{thm:ngon56}; Remark~\ref{rem:rp2fromS2}) \\
$\RP$, $N=4$ & $d$-gons, $3\mid d$: $\tan R^*_{d,\RP}=1/(\sqrt2\cos(\pi/d))$ & centers at the cube vertices; octahedron for $d=3$; unique & 48 & non-Lean proof from the four-line theorem \cite{FejesToth65,CGKLT} (Prop.~\ref{prop:rp2fourfive}); $d=3$ Lean (Thm.~\ref{thm:rp2n4}) \\
$\RP$, $N=5$ & $d$-gons, $5\mid d$: $\tan R^*_{d,\RP}=(\sqrt5-1)/(2\cos(\pi/d))$; pentagons: $\tan R^*_{5,\RP}=3-\sqrt5$ & centers at ten icosahedron vertices; for $d=5$ the dodecahedron minus an antipodal pair of faces; unique & 20 & non-Lean proof from the five-line theorem \cite{FejesToth65,CGKLT} (Prop.~\ref{prop:rp2fourfive}) \\
$\RP$, $N=6$ & $d$-gons, $5\mid d$: $\tan R^*_{d,\RP}=(\sqrt5-1)/(2\cos(\pi/d))$ & dodecahedron faces (one of each antipodal pair), unique & 120 & from twelve $d$-gons on $S^2$ (Thm.~\ref{thm:ngon1112}; Remark~\ref{rem:rp2fromS2}) \\
$\RP$, $N=7$ & $d$-gons, $12\mid d$: $\tan R^*_{d,\RP}=(\sqrt3-1)/(\sqrt2\cos(\pi/d))$; $R^*_{12,\RP}\approx28.1868\dg$, $R^*_{24,\RP}\approx27.5693\dg$; for $12\nmid d$, $R^*_{d,\RP}$ is strictly below this value & centers at the cube vertices and face centers, unique & 48 & non-Lean proof from the seven-line theorem \cite{CHS96,CohnWoo12,CGKLT} (Thm.~\ref{thm:rp2seven}) \\
$\RP$, $N=8$--$12$ & $d$-gons: line bound \eqref{eq:linebound} not attained for any $d$ & --- & --- & from \cite{CGKLT} and an exact algebraic check (Remark~\ref{rem:rp2noeight}) \\
\end{longtable}
\endgroup

\section{Tools and procedures}\label{sec:tools}

The numerical optimizations and the branch-and-bound searches were written in Python, using NumPy for the searches,
\code{mpmath} interval arithmetic for rigorous enclosures, and SymPy for exact algebra in number fields such as
$\mathbb{Q}(\sqrt3)$ and $\mathbb{Q}(\sqrt2,\sqrt\tau)$. Long searches were split into shards and run in parallel on
several workstations. The recent runs record the hashes of their code and inputs. The $N=5$ global search was written
in Lean and run with \code{native\_decide}. The formal proofs use the Lean~4 proof assistant, version $4.35.0$-rc2, with the Mathlib library at the commit
pinned in the repository (\code{lean/lake-manifest.json}). The packing theorems depend only on Lean's standard axioms \code{propext},
\code{Classical.choice}, and \code{Quot.sound}, except that the $N=5$ and $N=6$ bounds and uniqueness, and the exact theorem for four squares, also depend on
\code{native\_decide} computations (Sections~\ref{sec:n5}, \ref{sec:n6}, and~\ref{sec:sq4}). The $N=6$ proof (directory
\code{lean-n6}) is a separate Lean project on Lean~4.36 that uses the interval-arithmetic library realfp
(\url{https://github.com/schlafly1/realfp}); its certificates are checked in the \code{c} and \code{iv} trust models.
The exact four-squares proof (directory \code{lean-n4}) is a separate Lean~4.36 project whose certificates are checked
in the \code{lean} trust model, by pure-Lean checkers with no C code. The trust models \code{kernel}, \code{lean},
\code{iv}, and \code{c} are defined in \code{docs/TRUST\_MODELS.md} of realfp. There is no \code{sorry} in the proof
files.

The GitHub repository \url{https://github.com/schlafly1/sphere-packing} \cite{githubFiles} contains the Lean sources, with the Lean toolchain and the
Mathlib version pinned, and the instructions for checking them (\code{VERIFY.md}): the \code{lake build}
commands, a script that prints the axioms of every main theorem, the Comparator configurations that compare the
statement files with the proofs, and, for $N=5$, a script that restores the \code{native\_decide} sources and the
commands to rebuild them, with their time and memory needs. It also contains the programs, certificates, and logs
behind the numerical and computer-assisted results, a table of Lean declarations with their axioms, and the
technical manuscripts \cite{ManN234,ManN5,ManSquares,ManNGonLean,ManN6,ManSq4Cert}. The numerical checks for the
regular polygons in $\RP$ of Section~\ref{sec:rp2ngon} are in \code{programs/rp2\_line\_polygons/}. The Lean proofs of Theorem~\ref{thm:pent3} on three pentagons
(\code{PentagonN3}), Theorems~\ref{thm:three-even} and~\ref{thm:three-odd} on three regular $d$-gons (\code{NGonN3}, described in \cite{ManNGonLean}), Theorems~\ref{thm:ngon4} and~\ref{thm:ngon56} on four, five, and six regular $d$-gons and the case $N=2$ (\code{lean/NGonN3/Many}), the results for $\RP$ in
Section~\ref{sec:rp2} (directory \code{lean/RP2}), five squares (\code{lean/SphereTriangles/SquaresN5.lean},
Theorem~\ref{thm:sq5}), nineteen triangles (\code{lean/SphereTriangles/N19.lean}, Theorem~\ref{thm:n19}; local non-maximality in \code{N19Local.lean}; the strict local maximum of Theorem~\ref{thm:n19max} in \code{lean/N19Opt}, ending in \code{Kz/Attained.lean}), and the
$N=5$ global search (\code{lean/N5Native}) are in that repository. The reduced-slice $N=3$ saddle identities of
Section~\ref{sec:saddles} are in \code{lean/SphereTriangles/N3Optimal.lean}. The packing-level saddle theorems of
that section are in \code{lean/SphereTriangles/N3Saddles.lean}. Contact completeness of the listed tight contacts
is still a SymPy check, not a Lean theorem.

Large language models were used throughout this work, including code generation, visual animation, proof formalization, computer task management, repository pull requests, and text editing.

\appendix
\section{Verification details for nineteen triangles}\label{app:n19}

\paragraph{The exact packings.}
To make part (a) exact we shrink the triangles slightly and use rational coordinates. The triangle on the axis
has vertices $(a,b,b)$, $(b,a,b)$, $(b,b,a)$ with $a=26287/27537$ and $b=5800/27537$, so $a^2+2b^2=1$ and all
three edges have cosine $2ab+b^2=q$. Six rational rotations, given by integer quaternions with entries below $10^4$,
place six more copies near the numerical packing, and the cyclic permutation of coordinates, a rotation by $120\dg$
about $(1,1,1)$, gives the other twelve. Every vertex has rational coordinates and lies exactly on the unit sphere,
and every triangle is exactly congruent to the first. For each of the $171$ pairs an integer vector $n$ has
$n\cdot v>0$ at the three vertices of one triangle and $n\cdot w<0$ at the three of the other, so the plane
$n\cdot x=0$ separates them. The smallest margin is about $8\times10^{-5}$ for a unit normal. Part (b) is the same
construction carried much closer to the polished packing: the vertices are rational with numerators of about $100$
digits, all $19$ triangles are exactly equilateral with edge cosine $q_{\mathrm{Feas}}$, and $q_{\mathrm{Feas}}$
exceeds the edge cosine of the polished packing by only about $5.3\cdot10^{-21}$.

\paragraph{The proof of Theorem~\ref{thm:n19max}.}
The proof of Theorem~\ref{thm:n19max} has four steps, each checked in Lean. (1) Nesting: increasing $u$ shrinks every
triangle toward its centroid, so it suffices to rule out packings at single sizes. An outer approximation turns
disjointness in the collar into $63$ polynomial contact constraints, which split into $2^6=64$ branches. Taylor models
and sum-of-squares certificates show that no packing has $u<u_{\mathrm{Low}}$, and, with an extra shell term, that
every packing with $u\le u^\star$ lies within $1.2\cdot10^{-9}$ of $\hat w$. (2) For each branch, a Krawczyk test in
exact interval arithmetic proves an exact KKT point (a $109$-dimensional system: $55$ coordinates and $54$
multipliers), and a growth certificate centered there gives $u-u_s\ge\mu|x-z|^2$, $\mu>0$, on the branch. (3)
Tightness transfer, by vector algebra (two distinct great circles meet only at $\pm p$), shows that each KKT point
satisfies all $63$ constraints, so the $64$ points coincide. (4) Attainment: for each of the $171$ pairs of triangles
of the candidate, a plane through the origin separates them, by $493$ interval checks together with the tight
constraints, so the candidate is a packing. The certificates are generated in Python (mpmath and python-flint) and
checked exactly in Lean. The Python side is not trusted.

\paragraph{Lean.} Part (a) is \code{SphereTriangles.N19.n19\_exists} (\code{lean/SphereTriangles/N19.lean}): there
are a real $q$ below \code{cIco}${}=1/\sqrt5$ and $19$ triangles of type \code{SphericalTriangle} (unit vertices,
positive orientation), all satisfying \code{IsEquilateralWithEdgeCos q}, with pairwise \code{DisjointInteriors}. This
is the same formulation as \code{s2\_ico\_bound}, which says that $20$ such triangles force $q\ge1/\sqrt5$. Part (b)
is \code{N19Opt.n19opt\_feasible} and \code{cFeas\_bounds} (\code{lean/N19Opt/Feasible.lean}), and
\code{N19Opt.n19opt\_beats\_ico} (\code{lean/N19Opt/Beats.lean}), which adds $q_{\mathrm{Feas}}<1/\sqrt5$ and
$2\pi/5<\arccos\bigl(q_{\mathrm{Feas}}/(1+q_{\mathrm{Feas}})\bigr)$. Part (c) is
\code{SphereTriangles.N19Local.ico19\_not\_locally\_optimal} (\code{lean/SphereTriangles/N19Local.lean}), an explicit
family over $\mathbb{Z}[\varphi]$ that moves many triangles at once. Theorem~\ref{thm:n19max} is
\code{N19Opt.Kz.collar\_strict\_max} and \code{N19Opt.Kz.collar\_isolated} (\code{lean/N19Opt/Kz/Attained.lean}). The
intermediate steps are \code{N19Opt.collar\_optimum} and \code{collar\_inf} (\code{lean/N19Opt/Collar.lean}, the
bound $u\ge u_{\mathrm{Low}}$ and the packing of part (b) in the collar), \code{N19Opt.Sh.collar\_localized}
(\code{lean/N19Opt/Sh/Strict.lean}), and \code{N19Opt.Kz.collar\_unique} (\code{lean/N19Opt/Kz/AllCerts.lean}, the
unique candidate). All of these depend only on \code{propext}, \code{Classical.choice}, and \code{Quot.sound}. The
integer identities and inequalities are checked by \code{decide +kernel}, that is, by evaluation in the Lean kernel,
with no \code{native\_decide}. The conversions of edge cosines to angles in degrees are numerical evaluations outside
Lean, and the symmetry and the value $72.0289377397\dg$ of the polished packing are numerical only. The library
\code{N19Opt} is not part of the default build: it has three families of $64$ branch modules, the heaviest needing
about $10$~GB of memory and $5$--$10$ minutes each. The data, an independent exact check in Python, and the scripts
are in \code{programs/n19\_triangles} and \code{programs/n19\_local} of the repository.

{\tt email: jhass@ucdavis.edu} \\
\hspace*{.85in}{\tt roger@darkbuzz.com}
\end{document}